\documentclass[10pt,reqno,a4paper]{amsart}
\usepackage[inner=23mm,outer=23mm,top=22mm,bottom=22mm,headheight=15pt,headsep=13pt]{geometry}
\usepackage{amsmath,amssymb,mathtools,microtype,etoolbox,xcolor,lmodern}
\definecolor{accent}{HTML}{125457}
\usepackage{tikz}
\usepackage[colorlinks=true,linkcolor=accent,citecolor=accent,urlcolor=accent,
 pdftitle={Zygmund's differentiation conjecture and directional Hilbert transforms},
 pdfauthor={Zhouyu Long},pdfsubject={Maximal averages and singular integrals on Lipschitz fields}]{hyperref}
\newtheorem{theorem}{Theorem}[section]
\newtheorem{corollary}[theorem]{Corollary}
\newtheorem{lemma}[theorem]{Lemma}
\newtheorem{proposition}[theorem]{Proposition}
\numberwithin{equation}{section}
\newcommand{\Lip}{\operatorname{Lip}}
\newcommand{\arxiv}[1]{\href{https://arxiv.org/abs/#1}{\mbox{arXiv:#1}}}
\newcommand{\R}{\mathbb R}\newcommand{\Z}{\mathbb Z}
\newcommand{\mass}{\mathfrak m}
\newcommand{\dd}{\,\mathrm d}
\newcommand{\pv}{P^{\mathrm v}}\newcommand{\V}{M_{\mathrm{v}}}
\newcommand{\essinf}{\operatorname*{ess\,inf}}
\newcommand{\Rop}{\mathcal R}\newcommand{\av}{\operatorname{av}}
\newcommand{\X}{X_x}\newcommand{\pr}{\operatorname{pr}}

\theoremstyle{remark}
\newcommand{\MM}{\mathcal M^{\mathrm{line}}}
\newcommand{\HH}{\mathcal H^{\mathrm{line}}}
\newtheorem*{remark}{Remark}
\newcommand{\ind}{\mathbf 1}
\newcommand{\supp}{\operatorname{supp}}

\newcommand{\cS}{\mathcal S}
\newcommand{\cT}{\mathcal T}
\newcommand{\cD}{\mathcal D}
\newcommand{\cA}{\mathcal A}
\newcommand{\E}{\mathbb E}
\newcommand{\M}{\mathcal N}
\newcommand{\vf}{\boldsymbol f}
\newcommand{\vg}{\boldsymbol g}

\newcommand{\dif}{\operatorname{dist}}

\allowdisplaybreaks[2]

\title[Zygmund differentiation and directional Hilbert transforms]{Zygmund's differentiation conjecture\\ and directional Hilbert transforms}
\author[Zhouyu Long]{\bfseries Zhouyu Long$^{*}$}
\thanks{$^{*}$Department of Mathematical Sciences, Tsinghua University,
Beijing 100084, China.\newline
E-mail: \href{mailto:longzy25@mails.tsinghua.edu.cn}{\nolinkurl{longzy25@mails.tsinghua.edu.cn}}}
\makeatletter
\patchcmd{\@setauthors}{\centering\footnotesize}{\centering\large}{}{}
\patchcmd{\@setauthors}{\MakeUppercase{\authors}}{\authors}{}{}
\makeatother
\date{}
\begin{document}
\begin{abstract}
We prove a strong $L^2$ maximal inequality and almost everywhere
differentiation for averages along planar Lipschitz unit vector fields.
For the same fields we bound the Hilbert transform uniformly over fixed
symmetric truncations on $L^p$, $2\le p<\infty$. Both bounds hold up to
the reciprocal of the Lipschitz constant. For directions $(1,u)$
parametrized by horizontal displacement, it suffices that the Borel
slope be uniformly Lipschitz in the vertical variable.
An ordered estimate for intersecting segments controls the number of
dense wave packet trees. For normalized Lipschitz slopes the single-band
pairing admits a gain of
$\exp[-c(1+|\log(|E|/|F|)|)^{1/3}]$ for test sets $E,F$ of finite
positive measure. Local moment bounds for adjoint trees convert
logarithmic gains into strong $L^p$ bounds for $p>2$.
Slicing and an estimate for spherical averages extend differentiation
and bounds for odd singular integrals to Lipschitz hyperplane fields
in every dimension $n\ge3$. The common uniform radius is sharp at $p=2$.
\end{abstract}
\maketitle
\setlength{\abovedisplayskip}{6pt plus 2pt minus 2pt}
\setlength{\belowdisplayskip}{6pt plus 2pt minus 2pt}
\setlength{\abovedisplayshortskip}{3pt plus 1pt}
\setlength{\belowdisplayshortskip}{5pt plus 2pt minus 1pt}

\section{Introduction}
Let $v$ be a Lipschitz unit vector field on $\R^2$. Do averages of a
function $f\in L^2_{\mathrm{loc}}(\R^2)$ over shrinking segments centered
at $x$ in direction $v(x)$ converge to $f(x)$ almost everywhere? This is
the planar $L^2$ form of Zygmund's differentiation conjecture.
Lacey and Li \cite[Conjecture~1.2]{LL} asked for a weak-type $(2,2)$
maximal estimate for $h\Lip(v)\le c$ with some absolute $c>0$.
We prove a strong $L^2$ bound up to the sharp threshold $h\Lip(v)=1$.
For the odd kernel $\dd t/t$ on the same segments, the critical radius
and the example showing sharpness are the same. For $p>2$ the two proofs are linked by a counting argument. The
weak maximal estimate controls the number of wave packet trees of
large density.

\subsection{Planar averages and singular integrals}
Let $u:\R^2\to\R$ be finite and Borel measurable, and assume the uniform
vertical Lipschitz condition
\begin{equation}\label{lip}
 |u(a,b)-u(a,d)|\le L|b-d|\qquad(a,b,d\in\R).
\end{equation}
For $x=(a,b)$, we write $e_x=(1,u(x))$ and $\X(t)=x+t e_x$, and for
$h,H>0$ we define
\[
 B_h f(x)=\frac{1}{2h}\int_{-h}^h f(\X(t))\dd t,\qquad
 \mathcal M_H f(x)=\sup_{0<h\le H} B_h |f|(x).
\]
Here the direction is frozen at the center $x$, and $h$ denotes the
horizontal half-length of the segment.

\begin{theorem}\label{graph}
Under \eqref{lip}, if $HL\le1$, then
\begin{equation}\label{result}
 \|\mathcal M_H f\|_{L^2(\R^2)}\le C\|f\|_{L^2(\R^2)}
\end{equation}
with an absolute constant $C$.
\end{theorem}

\begin{corollary}\label{unit}
Let $v:\R^2\to S^1$ be Lipschitz and suppose $H\Lip(v)\le1$. Then
\begin{equation}\label{unitmax}
 \left\|\sup_{0<h\le H}\frac1{2h}\int_{-h}^h
       |f(x+t v(x))|\dd t\right\|_2\le C\|f\|_2.
\end{equation}
Both \eqref{result} and \eqref{unitmax} hold on $L^p(\R^2)$ for
$2\le p\le\infty$. Moreover, in either setting, with $w(x)=e_x$ or $v(x)$,
every $f\in L^2_{\mathrm{loc}}(\R^2)$ satisfies
\[
 \lim_{h\downarrow0}\frac1{2h}\int_{-h}^h
 |f(x+t w(x))-f(x)|\dd t=0\quad\text{for almost every }x.
\]
For either class of fields, the threshold $1$ is sharp even for weak type
$(2,2)$.
\end{corollary}

For $w=e$ or $w=v$ and $0<r<a\le H<\infty$, we write
\[
 H^w_{r,a}f(x)=\int_{r<|t|<a} f(x-tw(x))\,\frac{\dd t}{t}.
\]
We also write $H^u_{r,a}$ for $H^e_{r,a}$ in graph coordinates.
The minus sign fixes the orientation of the Hilbert transform.
For positive averages the two orientations agree.

\begin{theorem}\label{ht:full}
Let $w=e$ under \eqref{lip} with $HL\le1$, or let $w=v$ be a
Lipschitz unit field with $H\Lip(v)\le1$. For $2\le p<\infty$,
\begin{equation}\label{ht:strong}
 \sup_{0<r<a\le H}\|H^w_{r,a} f\|_{L^p(\R^2)}
 \le C_p\|f\|_{L^p(\R^2)}.
\end{equation}
For fixed $a$ the limit as $r\downarrow0$ exists in $L^p$.
The threshold $1$ is sharp at $p=2$ even for weak type $(2,2)$.
\end{theorem}

In \eqref{ht:strong} each pair of radii is fixed before taking the norm.
In \eqref{result} and \eqref{unitmax} the radius may be chosen at each
center. We prove no pointwise maximal truncation bound for the odd
kernel. The constants in the graph estimates are independent of the
size of $u$ and of its variation in the first coordinate.

\subsection{An ordered estimate}
The weak maximal estimate has an independent proof via ordered
compositions. The adjoint acts at the larger radius, so we can keep
the longer segment fixed while varying the shorter one.
We write $B_h^*$ for the Lebesgue adjoint of $B_h$. For the radii
below, Section~\ref{cross} constructs its action on $L^1$ by duality
against bounded functions.

\begin{theorem}\label{tri}
In the graph setting with $HL\le1/100$, let $h_i=2^{-i}H$ for
$0\le i\le J$. Given nonnegative functions $f_0,\ldots,f_J\in L^1(\R^2)$,
we set
\[
 T_j f=B_{h_j}\Big(\sum_{i=0}^j B_{h_i}^*f_i\Big),\qquad
 \mathcal T f=\max_{0\le j\le J}T_j f.
\]
Then, for every $\xi>0$,
\[
 \xi|\{\mathcal T f>\xi\}|\le C\sum_{i=0}^J\|f_i\|_1
\]
with an absolute constant $C$ independent of $J$.
\end{theorem}

\begin{corollary}\label{weak}
Let $w(x)=e_x$ under \eqref{lip} with $HL\le1$, or let
$w=v:\R^2\to S^1$ with $H\Lip(v)\le1$. Then for every $f\in L^2(\R^2)$
and $\xi>0$,
\begin{equation}\label{weakmax}
 \left|\left\{x:\sup_{0<h\le H}\frac1{2h}\int_{-h}^h
 |f(x+t w(x))|\dd t>\xi\right\}\right|
 \le C\xi^{-2}\|f\|_2^2.
\end{equation}
In particular, the differentiation conclusion of Corollary~\ref{unit}
follows from Theorem~\ref{tri} independently of the strong maximal bound.
\end{corollary}

\subsection{A measurable slope depending on one coordinate}
Bateman \cite[p.~2082]{BO} asked for a maximal analogue of the
one-variable Hilbert transform estimate. Thiele \cite[Question~1]{AIM}
and Guo, Hickman, Lie and Roos \cite[Open Problem~1]{GHLR} asked for
boundedness at some finite exponent.

\begin{corollary}\label{onevar}
For every Lebesgue measurable $U:\R\to\R$ and $2\le p<\infty$,
\begin{equation}\label{allscales}
 \left\|\sup_{h>0}\frac1{2h}\int_{-h}^h
       |f(a+t,b+tU(a))|\dd t\right\|_{L^p_{a,b}(\R^2)}
 \le C^{2/p}\|f\|_{L^p(\R^2)},
\end{equation}
where $C$ is the absolute constant in \eqref{result}.
\end{corollary}

\begin{proof}
After replacing $U$ by a Borel representative, we apply \eqref{result}
with $L=0$ and let $H\uparrow\infty$. Jensen's inequality applied to
$|f|^{p/2}$ accounts for the constant. The replacement affects only
a null set of centers.
\end{proof}
This answers the questions at $p=2$. The formulation with the modulus
outside the integral is equivalent by the triangle inequality in one
direction and testing on $|f|$ in the other. In \cite[(1.14)]{GHLR}
one obtains a one-variable representative by Fubini on a horizontal slice.

\subsection{Hyperplanes in higher dimensions}
We write $G(n,m)$ for the Grassmannian of $m$-planes in $\R^n$. For
$W:\R^n\to G(n,m)$, let $L_W$ denote the Lipschitz seminorm of
$x\mapsto P_{W(x)}$ in operator norm, where $P$ denotes orthogonal
projection. Writing $\omega_m$ for the volume of the unit $m$-ball, we
define
\[
 A_r^W f(x)=\frac1{\omega_m r^m}
 \int_{W(x)\cap B(0,r)} f(x+z)\,\mathrm d\mathcal H^m(z),
 \qquad M_H^W f=\sup_{0<r\le H} A_r^W|f|.
\]
\begin{theorem}\label{hyper}
Let $n\ge3$, $m=n-1$, and let $W:\R^n\to G(n,m)$ be Lipschitz. If
$H L_W\le1$, then
\[
 \|M_H^W f\|_2\le C_n\|f\|_2.
\]
For every $L_*>0$ and $H>1/L_*$, there exists a field with $L_W=L_*$ for
which even weak type $(2,2)$ fails. Under $HL_W\le1$, the strong bound
extends to $2\le p\le\infty$, and every $f\in L^2_{\mathrm{loc}}(\R^n)$
satisfies
\[
 \lim_{r\downarrow0} A_r^W\bigl(|f-f(x)|\bigr)(x)=0
 \quad\text{for almost every }x.
\]
\end{theorem}

For $m=n-1$ write $\sigma_x$ for probability surface measure
on the unit sphere $S(W(x))$ and put
$\dd\mu(x,\omega)=\dd x\,\dd\sigma_x(\omega)$.
On this space of pairs consider the two line operators
\[
 \MM_H f(x,\omega)=\sup_{0<h\le H}\frac1{2h}
  \int_{-h}^h |f(x-t\omega)|\dd t,\qquad
 \HH_{r,a} f(x,\omega)=
  \int_{r<|t|<a} f(x-t\omega)\frac{\dd t}{t}.
\]
Here $0<r<a\le H$. Angular integration of the first operator
controls ball averages. For the second it allows the kernel to
depend measurably on the center.

\begin{corollary}\label{odd}
Let $W$ be as in Theorem~\ref{hyper} with $HL_W\le1$.
Let $2\le p<\infty$ and let $\Omega$ be jointly Borel on the
bundle of unit spheres,
odd in $\omega$, with
$K=\operatorname*{ess\,sup}_x\|\Omega(x,\cdot)\|_{L^{p'}(\sigma_x)}<\infty$,
where $p'=p/(p-1)$. Define
\[
 T_{r,a} f(x)=\int_{\substack{z\in W(x)\\ r<|z|<a}}
 \Omega(x,z/|z|)f(x-z)\,\frac{\dd\mathcal H^m(z)}{|z|^m}.
\]
Then $\sup_{0<r<a\le H}\|T_{r,a}f\|_p
\le C_{n,p}K\|f\|_p$. For each fixed $a$ the limit as $r\downarrow0$
exists in $L^p$. At $p=2$ the uniform radius is sharp even for
$\Omega(x,\omega)=\omega_1$.
\end{corollary}

The sharp radius is uniform over fields of a given seminorm.
For example, on $\R^3$ let
$W(a,b,c)=\operatorname{span}\{(\cos c,\sin c,0),e_3\}$.
The projection distance between heights $c,c'$ is $|\sin(c-c')|$, so
$L_W=1$. By enclosing each disk in a square we obtain
$\sup_{H>0}M_H^W f\le(4/\pi)M_\parallel(M_{e_3}f)$.
Here $M_{e_3}$ acts vertically and $M_\parallel$ along
$(\cos c,\sin c,0)$ at fixed $c$. Both are bounded on $L^2$ by Fubini.

Proposition~\ref{reduction} identifies the local bound for $m$-planes
of codimension $d$ with the corresponding line estimate in $\R^{d+1}$.
For example, two-planes in $\R^4$ lead to lines in $\R^3$, whereas
hyperplanes lead to planar lines. In the latter case a spherical
estimate recovers the radius lost in slicing. At the critical time
$t$, Proposition~\ref{finitebelt} also determines how much mass can
reach a ball of radius $\delta$. For $0<\delta\ll t$ the sharp order is
$t^{2/3}\delta^{n-2/3}$, even in weak $L^1$ in the center variable.

For Lipschitz plane fields of arbitrary dimension, De Pauw
\cite[Theorem~8.4]{DeP} proved a positive lower bound for the upper
density of a Borel set at almost every point of the set. For measurable
hyperplane fields, Bakas, Di Plinio, Parissis and Roncal
\cite[Theorem~7.1]{BDPR} obtained differentiation by ball averages for
$B^s_{p,1}$ data with $s>0$ and $2\le p<\infty$. Under the Lipschitz
assumption, Theorem~\ref{hyper} establishes the full limit for all locally
square-integrable functions.

\subsection{Historical background}
For a single fixed direction, Fubini's theorem and one-dimensional
differentiation suffice. Nikodym \cite{Nik} constructed a set of full
measure in the unit square that intersects a suitable line through each of
its points in that point alone, so every average of its indicator along
those lines vanishes. Even H\"older regularity of exponent strictly below
one permits Besicovitch-type obstructions to the uniform weak estimate
\cite[Chapter~2]{LL}.

\emph{Geometric conditions.}
Bourgain \cite{Bour} proved a local maximal bound for real analytic
fields. He measured angular deviation along each segment relative to
its maximum there and used power decay of the sublevel measures to sum
over angular scales. Christ, Nagel, Stein and Wainger \cite{CNSW}
developed a theory of singular and maximal Radon transforms under
curvature hypotheses. Carbery, Seeger, Wainger and Wright \cite{CSWW}
treated variable lines, including one-variable slopes satisfying
monotonicity and scale conditions. Zhang \cite[Theorem~1.2]{Zhang}
proved a local $L^2$ maximal bound for $C^1$ fields under logarithmic
sublevel decay with exponent greater than two.

No sublevel decay at zero is assumed in \eqref{lip}. For instance,
$u(a,b)=\ind_{\{a>0\}}$ agrees with its central value on a set of positive
length even on segments straddling the jump.

\emph{Rectangles and line segments.}
Lacey and Li \cite[Theorem~1.10]{LL} studied rectangles on which the
field agrees with the long direction, up to angular uncertainty, on
a fraction $\delta$ of the area. For one-variable fields Bateman
\cite{Bat09,Bat13} obtained fixed-width estimates, with logarithmic
dependence on $1/\delta$ in the $L^2$ bound of \cite[Theorem~1]{Bat13}.
These fractions can vanish in the line limit. For $U(a)=\min(|a|,1)$
on a horizontal rectangle of length $\ell<1/100$ and width $w<\ell^2$
centered at zero, $|U(a)|\le w/(2\ell)$ holds on just $w/\ell^2$ of
its area. We will sum over the densities attached to the crossings.

\emph{Hilbert transforms and the supremum over radii.}
Lacey and Li \cite{LL06} proved single-annulus estimates for the
directional Hilbert transform. For one-variable fields, Bateman \cite{BA}
obtained single-annulus bounds for $1<p<\infty$, and Bateman and Thiele
\cite{BT} proved the full bound for $3/2<p<\infty$. For such one-variable fields, vertical frequency
projections commute with the linear transform
\cite[discussion of (1.17)]{GHLR} and with each fixed average.
The pointwise supremum over radii destroys this commutation. The
variable homogeneous curves in \cite{GHLR} exclude exponent one,
the case of \eqref{allscales}.

OpenAI \cite[Theorem~1.1]{HT} proved a uniform $L^2$ estimate
for short Hilbert truncations along planar Lipschitz unit fields.
For this case the passage to the critical radius in the present paper
uses just a rank-one Jacobian calculation. Above two we use the
wave packets and phase estimates of \cite{HT}. The selection of
common major subsets is related to Bateman and Thiele \cite{BT} and
the square function argument of Di Plinio, Guo, Thiele and
Zorin-Kranich \cite{D}. For other directional problems see the survey
of Di Plinio and Parissis \cite[Section~4.9]{DP}.

The positive maximal and differentiation results appeared in the
earlier version \cite{Zpos}. We include their proofs and the ordered
estimate used to count trees in Section~\ref{ht:endpoint}. These proofs
use only positive operators and their adjoints. All references to
\cite{HT} follow the numbering of the September 25, 2026 version.

\subsection{Strategy of the proof}
For a fixed segment of horizontal half-length $h$, a crossing with
a shorter segment of half-length $k$ and slope difference $\Delta>0$
contributes a density comparable to $1/(hk\Delta)$ on the possible
short centers. At a fixed abscissa and in one dyadic band of slope
differences, these centers lie in a vertical interval
of length $O(k\Delta)$. This leaves a bound of order $1/h$ for each $k$.
A direct sum would grow linearly with the number of scales.

Section~\ref{cross} separates parallel segments and assigns each
crossing to a cell of length $k$ on the long segment.
Section~\ref{angles} tests the first scale of high angular density
on the short line. This either bounds the total length of the cells
or produces a weight with integrable reciprocal along the long line.
The length estimate is sharp even at a single radius.

In Section~\ref{weaksec} we retain half the short centers simultaneously
for all long radii. This proves Theorem~\ref{tri} and weak type $(2,2)$.
Readers interested only in differentiation may then turn to
Section~\ref{finish}. For strong type, Section~\ref{strongsec} applies
the two tests of Lemma~\ref{two} to different functions. Two applications
of the rank operator and a dyadic sum produce one majorant for all ordered
rows. Both arguments use \eqref{markedpair} for marked crossings, but
the strong estimate closes directly at the level of finite truncations.
Section~\ref{finish} treats the critical radius and the converse
reduction by vertical rescaling.

\emph{From averages to singular integrals.}
Sections~\ref{ht:geometry}--\ref{ht:moments} establish local moment
bounds for adjoint trees with constants linear in the moment order.
The applications differ in the maximal estimate they require.
Sections~\ref{ht:subsets}--\ref{ht:hard} prove Theorem~\ref{ht:main},
which reaches below two under a restricted weak estimate for some
$1<q<2$. Theorem~\ref{tri} concerns an ordered composition and leaves this
hypothesis open.

For the unconditional result, Section~\ref{ht:endpoint} applies
Corollary~\ref{weak} to a vertical maximal function to count trees
of large density. On the remaining trees we sum the nearby levels
of $f$ before estimating the form. This replaces a sum of norms by
a square sum and leads to the transfer in Theorem~\ref{ht:endpointth}.
A single-band logarithmic gain of order $m>1$ suffices for
$2\le p<4m-2$. At the precision $Q=20$ of \cite[Theorem~7.5(ii)]{HT},
the amplitude decomposition in Lemma~\ref{ht:return} already yields
$m=191/10$, hence $2\le p<372/5$.

To cover every finite $p\ge2$, Section~\ref{ht:powers} decomposes
the adjoint on the entire strip. The weak maximal estimate bounds
the weighted count of tops in $L^2$. One choice of parameters recovers
any prescribed logarithmic power. A second choice leads to the
exponential factor in the abstract. Section~\ref{ht:global} passes
from short truncations to the full radius.

\emph{Hyperplanes.}
Section~\ref{higher} applies both planar bounds on affine slices.
A great-circle comparison bounds the spherical mass reaching a small
ball. For $tL_W<1$ a covering by cubes turns this into a measure
bound with factor $(1-tL_W)^{-1}$. Its $p$-th root is integrable in
time up to the critical radius.
Angular integration of Proposition~\ref{jointth} then proves
Theorem~\ref{hyper} and Corollary~\ref{odd}.

\section{Crossings}\label{cross}
In Sections~\ref{cross}--\ref{strongsec} we assume $HL\le1/100$ and use the
dyadic radii $h_i=2^{-i}H$ ($0\le i\le J$) of Theorem~\ref{tri}. Constants in
$\lesssim$ and $\simeq$ are absolute. We use finite Borel representatives of
$L^p$ functions. Nonnegative auxiliary integrals retain their pointwise
values in $[0,\infty]$, with $0\cdot\infty=0$.

\subsection{Vertical substitution and the adjoint}
For $|s|\le4H$, we write
\[
 P_{a,s}(b)=b+s u(a,b),\qquad \Pi_{a,s}=P_{a,s}^{-1}.
\]
The difference quotients of $P_{a,s}$ lie in $[0.96,1.04]$, so $P_{a,s}$ is
strictly increasing onto $\R$. Its inverse is jointly Borel since
$\Pi_{a,s}(b)<r$ is equivalent to $b<P_{a,s}(r)$ for each rational $r$. A
Borel version of its vertical derivative is
\[
 \mathfrak j_{a,s}(b)=\limsup_{n\to\infty}
 n\big(\Pi_{a,s}(b+1/n)-\Pi_{a,s}(b)\big),
\]
which lies between $1/1.04$ and $1/0.96$ everywhere and equals $\Pi_{a,s}'$
almost everywhere on each fiber. For $0<k\le4H$ and nonnegative Borel $G$, we
define
\[
 B_k^*G(y)=\frac1{2k}\int_{-k}^k
 G\big(y_1-s,\Pi_{y_1-s,s}(y_2)\big)\mathfrak j_{y_1-s,s}(y_2)\dd s.
\]
For fixed $s$ we substitute $y_2=P_{c,s}(d)$ on the fiber at $c$, then
translate to $y_1=c+s$. By Tonelli, $\int G B_k f=\int f B_k^*G$ for
nonnegative $f$. In particular, $\|B_k^*G\|_1=\|G\|_1$. Only vertical
derivatives enter.

The same substitution controls the measure distortion of $x\mapsto\X(s)$ in
both directions and bounds $B_k$ uniformly on $L^p$ ($1\le p\le\infty$). By
Fubini, two Borel versions of a function agree for almost every parameter at
almost every center, simultaneously for all $k\le4H$. For nonnegative
functions, monotone convergence of the numerators along rational radii
increasing to any given radius makes the supremum Borel. If $h_J\le r\le H$,
the smallest $h_i\ge r$ satisfies $B_r|f|\le2B_{h_i}|f|$. Letting
$J\to\infty$ covers all $0<r\le H$.

\subsection{Ordering the radii}
For nonnegative $g_j$ with disjoint positivity sets, $g$ denotes both the
tuple and its sum. We set
\[
 g=\sum_j g_j,\qquad \cA g=\sum_j B_{h_j}^*g_j,\qquad
 D_i g=B_{h_i}\Big(\sum_{j\ge i}B_{h_j}^*g_j\Big).
\]
For another nonnegative tuple $f=(f_i)$, we allow extended values in the
integral formulas for $T_j f$ and $D_i g$. By adjointness and expansion of
the square,
\begin{align*}
 \sum_j\int g_j T_j f
 &=\sum_{i\le j}\int (B_{h_i}^*f_i)(B_{h_j}^*g_j)
 =\sum_i\int f_i D_i g,\\
 \|\cA g\|_2^2
 &\le2\sum_{i\le j}\int (B_{h_i}^*g_i)(B_{h_j}^*g_j)
 =2\sum_i\int g_iD_i g,
\end{align*}
where the inequality follows by symmetry in $(i,j)$, counting the nonnegative
diagonal twice. To estimate $D_i g$ we fix the long segment indexed by $i$.

\subsection{The crossing measure}
For $i\le j$ let $h=h_i$, $k=h_j$, $x=(a,b)$, $z=(c,d)$, $p=c-a$,
$Y=b+p u(x)$, and $\Delta=|u(z)-u(x)|$. A pair $(x,z)$ is a crossing if
$g_j(z)>0$, $\Delta>0$, and the segments centered at $x$ and $z$ meet at a
parameter $t$ with
\begin{equation}\label{hit}
 \X(t)=X_z(t-p),\qquad |t|\le h,\quad |t-p|\le k.
\end{equation}
On $\{\Delta>0\}$ the parameter $t=p+(Y-d)/(u(z)-u(x))$ is unique and Borel
measurable. With $\lambda_q=2^{-q}$ for $q\in\Z$, each crossing has a unique
index $q$ such that $\lambda_q\le\Delta<2\lambda_q$. Let
$F_x(y)=|u(\X(y))-u(x)|$. Angular scales refer to slope differences even for
unbounded $u$. For a fixed long segment $(i,x)$, we equip the crossings
$(j,z)$ with $\dd\nu=\dd z/(k\lambda_q)$ times counting measure in $j$. We
claim that almost everywhere
\begin{equation}\label{row}
 D_i g(x)\lesssim B_{2h}g(x)+\frac1h\int g_j(z)\dd\nu.
\end{equation}
In the adjoint integral we substitute $s=t-p$ at $y=\X(t)$. Writing
$b_t=\Pi_{a+p,t-p}(b+t u(x))$, we obtain
\[
 D_i g(x)=\sum_{j\ge i}\frac1{4hk}
 \iint_{|t|\le h,\ |t-p|\le k}
 g_j(a+p,b_t)\mathfrak j_{a+p,t-p}(b+t u(x))\dd t\dd p.
\]
For fixed $p$ let $\Delta_t=|u(a+p,b_t)-u(x)|$. From
$P_{a+p,t-p}(b_t)=Y+(t-p)u(x)$ we deduce
\[
 |b_t-Y|=|t-p|\Delta_t,\qquad
 |P_{a+p,t-p}(b_t)-P_{a+p,t-p}(b_{t'})|=|t-t'|\Delta_{t'}.
\]
By \eqref{lip}, $|F_x(p)-\Delta_t|\le Lk\Delta_t\le\Delta_t/100$.
If $F_x(p)=0$, then $b_t=Y$. Since $\mathfrak j$ is bounded, integration over
$|t-p|\le k$ cancels $k^{-1}$. After summation in $j$ and integration over
$|p|\le2h$, this term is at most $CB_{2h}g(x)$. Otherwise the difference
quotient bounds for $P$ imply $|b_t-b_{t'}|\simeq F_x(p)|t-t'|$. Hence
$t\mapsto d=b_t$ parametrizes the intersection heights bijectively. By the
Lipschitz bound on the inverse, the image of $\dd t$ is dominated by
$C\,\dd d/F_x(p)$. Only centers with $g_j(a+p,d)>0$ contribute. Since
$\mathfrak j$ is bounded everywhere and $F_x(p)\simeq\Delta\simeq\lambda_q$,
the nonparallel term is at most $Ch^{-1}\int g_j(z)\dd\nu$, proving
\eqref{row}.
For fixed $p,j$ each endpoint $t=\pm h$ determines at most one height, so
endpoint crossings are $\nu$-null. At most two indices $q$ occur at fixed $p$
by comparison with $F_x(p)$. Since $|d-Y|\le2k\lambda_q$ and $|p|\le2h$, the
mass of $\nu$ for each $j$ is at most $32h$. This bound ensures finiteness
but is not summable uniformly in $J$.

\subsection{Cells on the long segment}
Away from the endpoints, each crossing determines a unique half-open dyadic
descendant $J_z$ of $[-h,0)$ or $[0,h)$ of length $k$ containing $t$. These
cells have length at least $h_J$. Lemma~\ref{two} also uses their children
but requires no further averaging radii.

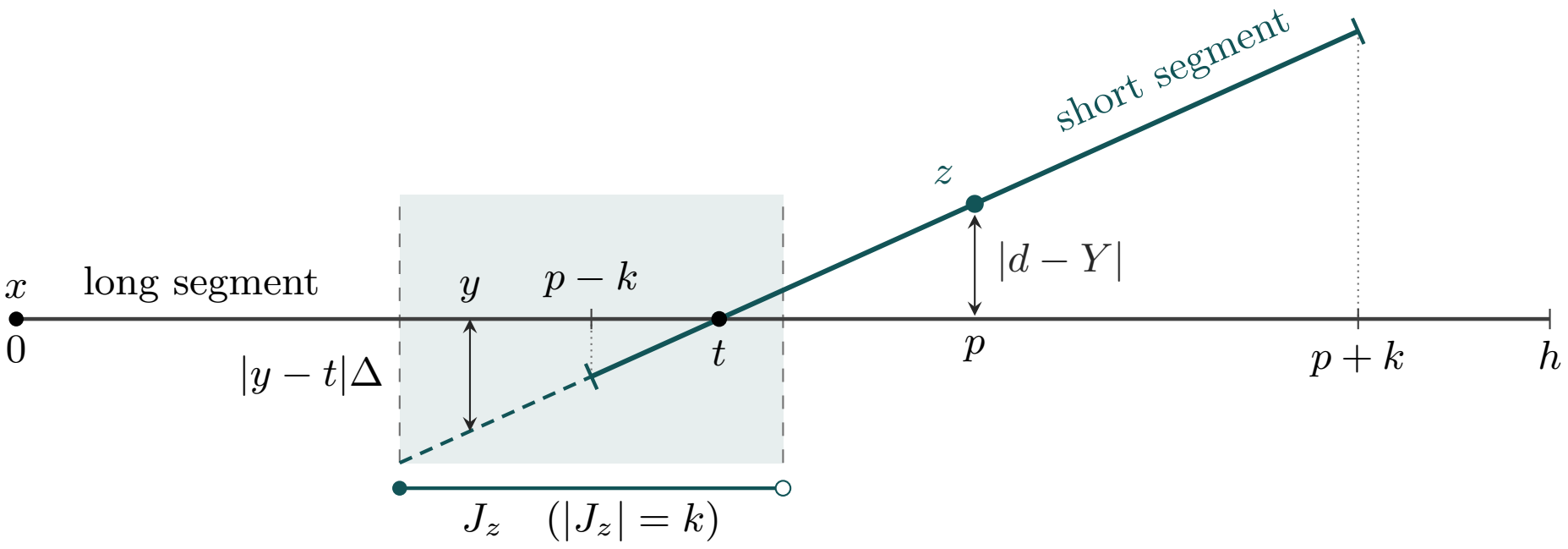
\begin{figure}[htbp]
\centering
\begin{tikzpicture}[x=1cm,y=1cm,>=stealth,font=\small,
                    every node/.style={inner sep=1.6pt}]
\fill[accent!10] (3,-1.125) rectangle (6,.972);
\draw[black!55,dashed] (3,-1.125)--(3,.972) (6,-1.125)--(6,.972);
\draw[black!55,densely dotted] (4.5,-.45)--(4.5,0) (10.5,2.25)--(10.5,0);
\draw[black!75,line width=.85pt] (0,0)--(12,0);
\foreach \pos in {4.5,10.5,12}
 \draw[black!75] (\pos,-.08)--(\pos,.08);
\draw[accent,densely dashed,thick] (3,-1.125)--(4.5,-.45);
\draw[accent,line width=1.1pt] (4.5,-.45)--(10.5,2.25);
\draw[accent,thick] (4.455,-.35)--(4.545,-.55)
 (10.455,2.35)--(10.545,2.15);
\draw[<->,black!85,shorten >=2.4pt,shorten <=.7pt] (7.5,0)--(7.5,.9)
 node[midway,right=3pt] {$|d-Y|$};
\draw[<->,black!85] (3.55,-.8775)--(3.55,0);
\node[left] at (2.94,-.44) {$|y-t|\Delta$};
\draw[accent,thick] (3,-1.323)--(6,-1.323);
\fill[accent] (3,-1.323) circle (1.65pt);
\draw[accent,fill=white] (6,-1.323) circle (1.65pt);
\node[below=1pt] at (4.5,-1.323) {$J_z\quad (|J_z|=k)$};
\fill (0,0) circle (1.65pt) node[above=3pt] {$x$};
\fill (5.5,0) circle (1.75pt) node[below=3pt] {$t$};
\fill[accent] (7.5,.9) circle (2pt) node[above left=2.8pt] {$z$};
\node[below=2pt] at (0,0) {$0$};
\node[above=2pt] at (3.55,0) {$y$};
\node[above=3pt] at (4.5,0) {$p-k$};
\node[below=2pt] at (7.5,0) {$p$};
\node[below=3pt] at (10.5,0) {$p+k$};
\node[below=3pt] at (12,0) {$h$};
\node[above=2pt] at (1.45,0) {long segment};
\node[text=accent,rotate=24.228,above=3pt] at (9.18,1.656) {short segment};
\end{tikzpicture}
\caption{A crossing at $X_x(t)$ in coordinates $(y,\eta)\mapsto X_x(y)+(0,\eta)$.
Only the positive half of the long segment is shown. At the indicated
$y\in J_z$ with $y<p-k$, the gap to the dashed extension is $|y-t|\Delta$.
At $p$ the gap is $|d-Y|=|p-t|\Delta$.}
\label{fig:cross}
\end{figure}

In Figure~\ref{fig:cross} the signed separation of the lines at abscissa
$a+y$ is $(y-t)(u(z)-u(x))$. At $p$ and $p+s$, this identity and \eqref{lip}
imply
\begin{equation}\label{cmp}
 |d-Y|\le k\Delta,\quad
 |u(X_z(s))-u(\X(p+s))|\le L(k+|s|)\Delta,\quad
 |F_x(p)-\Delta|\le Lk\Delta.
\end{equation}
The last bound follows from the case $s=0$ by the triangle inequality. Since
$1.01/0.99<2$, at most two indices occur at fixed $p$ even as $j$ varies.

\section{The first scale above a threshold}\label{angles}
For each $(j,z)$ let $r$ range over the dyadic chain $k,2k,4k,\ldots,H$, and
let $Q_r(c)=[mr,(m+1)r)$ ($m\in\Z$) be the half-open grid interval of length
$r$ containing $c$. We set
\[
 I_r=\overline{Q_r(c)}+[-4r,4r]-c,\qquad
 a_l(r)=\pr_{I_r}\{F_z\le16\lambda_l\},
\]
where $\pr_I$ is normalized Lebesgue measure on $I$. The nested intervals
$I_r$ have length $9r$ and satisfy $[-4r,4r]\subset I_r\subset[-5r,5r]$. Grid
alignment allows comparison of short segments on a common interval of the
long line.

\subsection{The role of the first scale}
For a crossing of index $q$ and a cell $K\supseteq J_z$ of length $R$, small
$a_q(k)$ strengthens a test at a nearby short center, while small $a_q(R)$
restricts the possible abscissae of $z$. If the larger density is positive,
let $\rho$ be its least dyadic majorant.

At one endpoint the density exceeds $\rho/2$. At each radius the density is
nonincreasing in the angular index, so the first radius at which it exceeds
$\rho/2$ is nondecreasing in that index. For $l\le q$ these radii lie in
$[k,R]$ regardless of radial oscillations. A sharp drop in density as the
tolerance narrows at such a radius places substantial mass in an angular
band. Bounded overlap limits the number of drops. For fixed $x,K$, the grid
intervals $Q_r(c)$ allow only finitely many $p+I_r$ with $k\le r\le R$, even
for unbounded $q$.

\subsection{Weights attached to the short segment}
For dyadic $0<\rho\le1$ we define the first scale at which $a_l$ exceeds
$\rho/2$ by
\begin{equation}\label{first}
 r_l=\min\{r:a_l(r)>\rho/2\},\qquad
 \text{and mark }l\text{ if }r_l<\infty\text{ and }
 a_{l+6}(r_l)<\rho^{11/10}/8,
\end{equation}
with $\min\varnothing=\infty$. For $\rho$ ranging over $1,1/2,1/4,\ldots$,
the test measures the narrower sublevel set at this first scale. Since
$a_l(r)$ is nonincreasing in $l$ for each $r$, we have $r_l\le r_{l+1}$.

At most six marked indices share a first scale. Indeed, if $l_1,l_2$ are
marked with $r_{l_1}=r_{l_2}=r_*$ and $l_2\ge l_1+6$, then
$a_{l_2}(r_*)\le a_{l_1+6}(r_*)<\rho^{11/10}/8$, contrary to
$a_{l_2}(r_*)>\rho/2$. Hence only finitely many indices are marked for fixed
$(j,z,\rho)$. Let $n_\rho(q)$ count the marked $l\le q$ at density $\rho$. We
take
\begin{equation}\label{wt}
 \omega_{j,q}(z)=\sum_{\rho:\,q\ \mathrm{marked}}
  \rho^{1/20} n_\rho(q)^{-64/63},
 \qquad \sum_q\omega_{j,q}(z)\lesssim1.
\end{equation}
The estimate follows by summing over distinct positive ranks at each $\rho$,
then geometrically in $\rho$. Integration and countable operations make the
tests Borel. The weights depend only on the short segment. We use the
exponent $64/63$ to interpolate between two moments.

\subsection{Estimates on a cell of the long segment}
For a fixed long segment $(i,x)$ and dyadic cell $K$ of length $R$, we
consider crossings with $J_z\subseteq K$, so $k\le R$. If at least one of
$a_q(k),a_q(R)$ is positive, we assign the unique dyadic $\rho\in(0,1]$
satisfying
\begin{equation}\label{ends}
 \rho/2<\max\{a_q(k),a_q(R)\}\le\rho.
\end{equation}
Crossings with both densities zero form a $\nu$-null family, as shown below.
For all others, \eqref{ends} implies $k\le r_q\le R$. A crossing is marked if
$q$ is marked at $(j,z,\rho)$, and unmarked otherwise. This distinction may
depend on $K$.

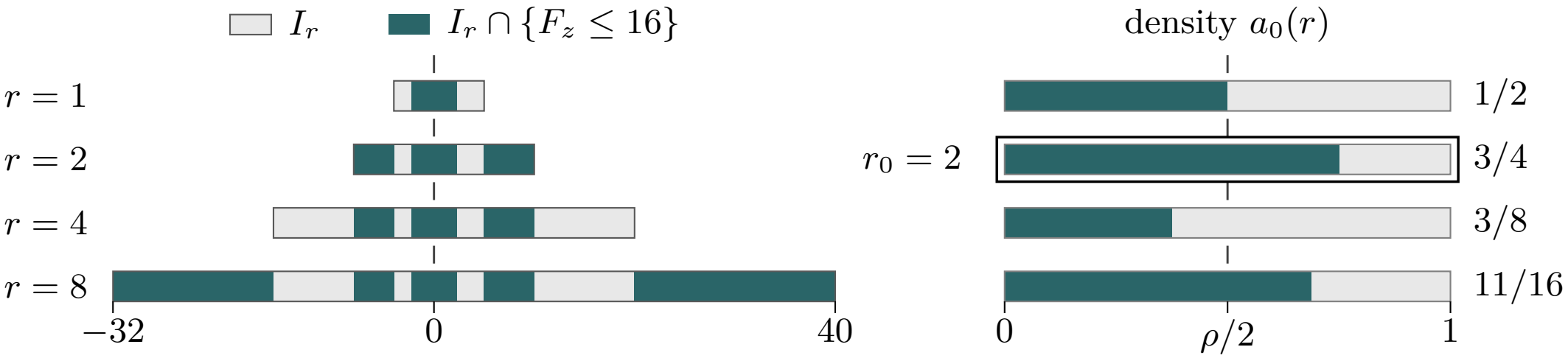
\begin{figure}[htbp]
\centering
\begin{tikzpicture}[x=1cm,y=1cm,font=\small,every node/.style={inner sep=1.4pt}]
\filldraw[draw=black!65,fill=black!9,thin] (1.05,2.31) rectangle (1.42,2.49);
\node[right] at (1.52,2.4) {$I_r$};
\fill[accent!90] (2.47,2.31) rectangle (2.84,2.49);
\node[right] at (2.94,2.4) {$I_r\cap\{F_z\le16\}$};
\node at (10,2.4) {density $a_0(r)$};
\foreach \rad/\yy/\num/\den in {1/1.76/1/2,2/1.19/3/4,4/.62/3/8,8/.05/11/16}{
 \node[left] at (-.17,\yy) {$r=\rad$};
 \begin{scope}[shift={(2.88,\yy)},x=.09cm]
  \fill[black!9] ({-4*\rad},-.135) rectangle ({5*\rad},.135);
  \begin{scope}
   \clip ({-4*\rad},-.135) rectangle ({5*\rad},.135);
   \foreach \lo/\hi in {-32/-16,-8/-4,-2.25/2.25,5/10,20/40}
    \fill[accent!90] (\lo,-.135) rectangle (\hi,.135);
  \end{scope}
  \draw[black!65,thin] ({-4*\rad},-.135) rectangle ({5*\rad},.135);
 \end{scope}
 \fill[black!9] (8,\yy-.135) rectangle (12,\yy+.135);
 \fill[accent!90] (8,\yy-.135) rectangle ({8+4*\num/\den},\yy+.135);
 \draw[black!50,thin] (8,\yy-.135) rectangle (12,\yy+.135);
 \node[right] at (12.15,\yy) {$\num/\den$};
}
\foreach \pos/\lab in {0/-32,2.88/0,6.48/40,8/0,10/{\rho/2},12/1}{
 \draw (\pos,-.085)--(\pos,-.19);
 \node[below] at (\pos,-.19) {$\lab$};
}
\foreach \pos in {2.88,10}{
 \foreach \yy in {.335,.905,1.475,2.045}
  \draw[black!75,line width=.55pt] (\pos,\yy-.08)--(\pos,\yy+.08);
}
\draw[line width=.65pt] (7.93,.99) rectangle (12.07,1.39);
\node[left] at (7.67,1.19) {$r_0=2$};
\end{tikzpicture}
\caption{First passage for $q=0$ and $\rho=1$. The dark portions of
$I_r=[-4r,5r]$ (left) have relative lengths $a_0(r)$ (right).
Since $a_0(1)=\rho/2$, the first scale with $a_0(r)>\rho/2$ is
$r_0=2$ (boxed). Marking also requires $a_6(2)<1/8$.}
\label{fig:first}
\end{figure}

For Figure~\ref{fig:first} we take $H=h=8$, $J=j=3$, $k=1$, and $g_3(z)>0$ at
$z=(0,0)$, so $I_r=[-4r,5r]$. With
$E=[-9/4,9/4]\cup(I_2\setminus I_1)\cup(I_8\setminus I_4)$, let the slope be
independent of height, equal to $1$ on $[0,9/8)$, zero on the rest of $E$,
and $100$ elsewhere. Then $\{F_z\le16\}=E$. The crossing with $x=(-1/4,0)$
and $K=[0,8)$ has $q=0$, $\rho=1$, and $r_0=2$. Since $a_6(2)=1/16$, the
index $0$ is marked. Enlarging $[0,9/8)$ to $[0,9/4)$ leaves the figure
unchanged but raises $a_6(2)$ to $1/8$, so $0$ is unmarked.

\begin{lemma}\label{geo}
For fixed dyadic $\rho$, let $L_q$ be the length of the union of cells $J_z$
for unmarked crossings at $(\rho,q)$. Then $\sum_q L_q\lesssim\rho^{-1/10}R$.
For all marked crossings in $K$, simultaneously in $\rho$ and $q$, there is a
measurable function $B_K:\R\to[0,\infty]$ satisfying
\begin{equation}\label{inv}
 \omega_{j,q}(z)^{-1}\le B_K(p),\qquad \int B_K\lesssim R.
\end{equation}
\end{lemma}
\begin{proof}
\emph{A common interval.}
Since $t\in K$ and $|p-t|\le k\le R$, we have
$c=a+p\in a+\overline K+[-R,R]$. Thus $Q_R(c)$ has at most four possible
values. Within each group the interval $P=p+I_R=\overline{Q_R(c)}+[-4R,4R]-a$
of length $9R$ is fixed. For $s\in I_R\subset[-5R,5R]$ the slope discrepancy
in \eqref{cmp} is at most $6LR\Delta\le0.06\Delta$. The triangle inequality
at the common abscissa then implies
\begin{equation}\label{triang}
 |F_z(s)-F_x(p+s)|\le 1.06\Delta,\qquad
 F_z(s)+F_x(p+s)\ge 0.94\Delta.
\end{equation}

Let $U_q=P\cap\{F_x\le4\lambda_q\}$. By \eqref{cmp},
$F_x(p)\le1.01\Delta<4\lambda_q$, so $p\in U_q$. Conversely, $p+s\in U_q$
implies $s\in I_R$ and hence $F_z(s)\le4\lambda_q+1.06\Delta<16\lambda_q$ by
\eqref{triang}. We conclude that
\[
 p\in U_q,\qquad |U_q|\le 9R\,a_q(R).
\]
If $a_q(R)=0$, all such $p$ lie in the same null set $U_q$ for fixed $(P,q)$.
Since $\nu$ has a density in $(p,d)$ for each $j$, the countable union of
these exceptions is $\nu$-null. This covers the zero case in \eqref{ends}
since $I_k\subseteq I_R$.

For fixed $(P,\rho)$ let $P_\rho=\bigcup_{q:\,|U_q|\le9\rho R}U_q$. This
union contains every $U_q$ arising at density $\rho$. By nesting,
$|P_\rho|\le9\rho R$ even for infinitely many indices.

\emph{Two covering estimates.}
Let $M$ be the uncentered maximal operator on the parameter line. For a
finite family of intervals $O$ with union $U$, assume $|O\cap B|\ge a_*|O|$
and $|O\cap D|\le b_*|O|$ with $a_*>0$. Then for $v\ge0$,
\begin{equation}\label{intervalcharge}
 |U\cap D|\le 2b_*a_*^{-1}|B|,\qquad
 \int_U v\le 2a_*^{-1}\int_B Mv.
\end{equation}
Indeed, $|O\cap D|\le b_*a_*^{-1}|O\cap B|$ and
$\int_O v\le |O|\inf_O Mv\le a_*^{-1}\int_{O\cap B} Mv$.
We sum over a minimal subcover, of multiplicity at most two since among three
intervals through a point the extreme two cover the third. The intervals
$p+I_r$ below form a finite family for fixed $P$ by grid alignment and
$h_J\le r\le R$.

\emph{Unmarked crossings.}
By \eqref{first}, points $p+s$ with $F_z(s)\le\lambda_q/4$ occupy at least a
fraction $\rho^{11/10}/8$ of $O=p+I_{r_q}$. By \eqref{triang} these points
$p+s$ lie in $U_q^*=P\cap\{\lambda_q/2\le F_x\le4\lambda_q\}$. Moreover,
$J_z\subset O$ since $|y-p|\le2k$ for $y\in J_z$. In the first bound of
\eqref{intervalcharge} we take $B=U_q^*$ and $D=P$. For each $P$ the bands
lie in $P_\rho$ with multiplicity at most four, whence
\[
 \sum_q L_q\lesssim\rho^{-11/10}\sum_P\sum_{q\text{ occurring}}|U_q^*|
 \lesssim \rho^{-11/10}\sum_P |P_\rho|\lesssim \rho^{-1/10}R.
\]

\emph{Earlier marked indices.}
For a marked crossing at $(\rho,q)$, each marked $l\le q-6$ satisfies
$r_l\le r_q\le R$, whence $O=p+I_{r_l}\subset P$. With
\[
 \mathcal B_l=P\cap\{\lambda_l/8\le F_x\le17\lambda_l\},\qquad
 E_l'=P\cap\{F_x\le\lambda_l/8\},
\]
we have $2\lambda_q\le\lambda_l/32$. Hence \eqref{triang} on $I_{r_l}$
implies $|F_z(s)-F_x(p+s)|\le1.06\Delta<3\lambda_l/64$. Also
$F_x(p)\le 1.01\Delta<\lambda_l/8$, so $p\in O\cap E_l'$. If
$p+s\in O\cap E_l'$, then
$F_z(s)<\lambda_l/8+3\lambda_l/64<\lambda_l/4=16\lambda_{l+6}$. If
$s\in I_{r_l}$ satisfies $F_z(s)\le 16\lambda_l$ and $p+s\notin E_l'$, then
$F_x(p+s)<16\lambda_l+3\lambda_l/64<17\lambda_l$, whence
$p+s\in O\cap \mathcal B_l$. By \eqref{first},
\begin{equation}\label{sizes}
 p\in O\cap E_l',\qquad
 |O\cap E_l'|\le \rho^{11/10}|O|/8,\qquad
 |O\cap \mathcal B_l|\ge\big(\rho/2-\rho^{11/10}/8\big)|O|\ge\rho|O|/4.
\end{equation}
For each $l$ let $U_l'$ be the union of \emph{all} intervals
$O=\overline{Q_r}+[-4r,4r]-a$ with $Q_r\subseteq Q_R$ a grid descendant,
$h_J\le r\le R$, satisfying both measure bounds in \eqref{sizes}. This finite
family includes all intervals just obtained. Its definition uses integration
and Borel tests alone, without projecting a set of short centers. Let
$N_{P,\rho}=\sum_l\ind_{U'_l\cap E_l'}$. Each marked $l\le q-6$ contributes at
$p$, so $n_\rho(q)\le6+N_{P,\rho}(p)$.

\emph{The inverse weights.}
In \eqref{intervalcharge} we take $B=\mathcal B_l$, $D=E_l'$ and the
proportions in \eqref{sizes}. The bands $\mathcal B_l$ have multiplicity at
most eight since $17\cdot8<2^8$ and none contains a zero of $F_x$. For any
finite subsum $N$ of $N_{P,\rho}$, we obtain
\[
 \int N\lesssim\rho^{1/10}|P|,\qquad
 \int N^2\lesssim\rho^{-1}\int_P MN
 \lesssim\rho^{-1}|P|^{1/2}\|N\|_2,
\]
by summing with $v=N$ and using the $L^2$ maximal inequality. By H\"older,
\[
 \int N^{64/63}\le\left(\int N\right)^{62/63}
                     \left(\int N^2\right)^{1/63}
 \lesssim \rho^{1/15}|P|.
\]
The same bound holds for $N_{P,\rho}$ by monotone convergence. In view of
\eqref{wt} we may take
\[
 B_K=\sum_P\sum_\rho\rho^{-1/20}\ind_{P_\rho}
            (6+N_{P,\rho})^{64/63}.
\]
Indeed, $\int B_K\lesssim R\sum_\rho\rho^{-1/20}(\rho+\rho^{1/15})
\lesssim R$. Only measurability in $p$ at fixed $(i,x,K)$ is needed.
\end{proof}

\subsection{A sharp example for the length estimate}
A single radius suffices to realize the factor $\rho^{-1/10}$ in
Lemma~\ref{geo}. Let $J=0$, $H=h=k=1$, $K=[0,1)$, $\rho=2^{-10m}$, and
$M=2^m$ for an integer $m\ge1$. We choose $M$ disjoint intervals
$S_q\subset[1/4,1/2)$ ($0\le q<M$) of length $9\rho^{11/10}/4$ each. This is
possible since $M\cdot 9\rho^{11/10}/4=9\rho/4<1/4$. We define
\[
 u(c,d)=
 \begin{cases}
 0,& c\in U=[0,45\rho/8),\\
 \lambda_q,& c\in S_q,\quad 0\le q<M,\\
 100,&\text{otherwise}.
 \end{cases}
\]
For $a\in U$ and $0<b<\lambda_{M-1}/16$ let $g_0$ be the indicator of the
union of the rectangles $S_q\times(0,\lambda_q/16)$. On the $q$th rectangle,
$\Delta=\lambda_q$ and $|t-p|=|b-d|/\lambda_q<1/16$, so $0<t<1$ and $J_z=K$.
In $c+I_1=[-4,5]$ the broad sublevel set contains $U$ and lies in
$U\cup\bigcup_l S_l$. The narrow one equals $S_q$ since all other slopes
differ from $\lambda_q$ by at least $\lambda_q/2$. Hence
\[
 5\rho/8\le a_q(1)\le7\rho/8,\qquad
 a_{q+6}(1)=\rho^{11/10}/4>\rho^{11/10}/8.
\]
All crossings are unmarked at density $\rho$, with strict inequalities at
both thresholds. Each $q$ contributes the entire cell $K$, so
$\sum_q L_q=M=\rho^{-1/10}|K|$, proving sharpness in Lemma~\ref{geo}.

\section{The ordered estimate}\label{weaksec}
\subsection{A rank-weighted adjoint}
Let $E_0,\ldots,E_J$ be disjoint Borel sets. With $k=h_j$ in terms indexed by
$j$, we set
\[
 \gamma_j(z,s)=\pr_{I_k}\{v:F_z(v)\le F_z(s)\}.
\]
Then $\pr_{I_k}\{\gamma_j(z,\cdot)\le a\}\le a$ for $0\le a\le1$. Indeed, the
event is exhausted by a sequence of nested sublevel sets of normalized
measure at most $a$. The non-strict inequality includes ties. Consequently,
\[
 \frac1{8k}\int_{-4k}^{4k}\gamma_j(z,s)^{-2/3}\dd s
 \le\frac98\av_{I_k}\gamma_j(z,s)^{-2/3}
 \le\frac98\left(1+\int_1^\infty t^{-3/2}\dd t\right)=\frac{27}8.
\]
The exponent $-1$ fails even for $u(a,b)=a$, where $\gamma_j(z,s)=2|s|/(9k)$
on $[-4k,4k]$.

Let $\pv_r$ and $\V$ denote centered vertical averages and their maximal
operator. For nonnegative Borel $b_0$ we set
\[
 W^* b_0(c_0,y)=\sum_j\frac1{8k}\int_{-4k}^{4k}
 \ind_{E_j}(z_s)b_0(z_s)\gamma_j(z_s,s)^{-1/3}
 \mathfrak j_{c_0-s,s}(y)\dd s,\qquad
 z_s=(c_0-s,\Pi_{c_0-s,s}(y)).
\]
We allow extended values by increasing truncation, with $0\cdot\infty=0$.
Vertical substitution at fixed $(c_0,s)$ and Tonelli's theorem yield, at
every $(c_0,d_0)$,
\begin{equation}\label{test}
 \Rop b_0(c_0,d_0)=\V(W^*b_0)(c_0,d_0)
 =\sup_{r>0}\frac1{2r}
 \sum_j\int_{\substack{z=(c,d)\in E_j,\ |s|\le4k\\
                    |d+s u(z)-d_0|\le r}}
 b_0(z)\gamma_j(z,s)^{-1/3}\frac{\dd z}{8k},
 \qquad s=c_0-c.
\end{equation}
For rational $r_n\downarrow r>0$, the numerators dominate that at $r$ and
$r_n/r\to1$. Rational radii thus suffice even for infinite local mass. The
test is Borel and uses the specified representative on each fiber. For
$v\ge0$ the same substitution and Cauchy--Schwarz imply
\[
 \int vW^*b_0
 =\sum_j\int_{E_j} b_0(z)\frac1{8k}
   \int_{-4k}^{4k}\gamma_j(z,s)^{-1/3}v(X_z(s))\dd s\dd z
 \lesssim\int b_0\big(\max_j B_{4h_j}(v^2)\big)^{1/2}.
\]
At $v=1$ we obtain $\|W^*b_0\|_1\lesssim\|b_0\|_1$, so $\Rop$ is of weak type
$(1,1)$ by the vertical maximal inequality.

\begin{lemma}\label{two}
Let $\mathcal C$ be a measurable family of unmarked crossings at fixed
$(i,x,K,\rho,q)$ with $z\in E_j$ for each $(j,z)\in\mathcal C$. If
$\Rop b_0(z)\le A$ throughout $\mathcal C$, then
\[
 \int_{\mathcal C} b_0(z)\dd\nu\lesssim L_q\,\rho^{1/3}A.
\]
Alternatively, if each participating $J_z$ contains $y$ with
$\Rop b_0(\X(y))\le B$, then $\int_{\mathcal C}b_0\dd\nu\lesssim L_q B$. The
smaller bound applies when both tests hold.
\end{lemma}
\begin{proof}
A cell \emph{participates} if it equals $J_z$ for some member of
$\mathcal C$. Starting with the maximal participating cells, we bisect any
cell containing a participating cell, possibly itself. The terminal children
are \emph{empty} in that they contain no participating cell. They partition
the union of participating cells since the latter have length at least $h_J$.
An empty child may still contain a crossing parameter $t$.

Let $\mathcal I$ consist of the parents of empty children, and let $D_I$ be
the union of the empty children of $I$. Then
\[
 \sum_{I\in\mathcal I}|I|\le 2\sum_I|D_I|\le 2L_q,\qquad
 \mathcal C_I=\{(j,z)\in\mathcal C:t\in D_I\}
\]
defines a partition of the crossings. For $t\in D_I$ the empty child
containing $t$ cannot contain $J_z$. Dyadic nesting forces $I\subseteq J_z$,
hence $k\ge |I|$.

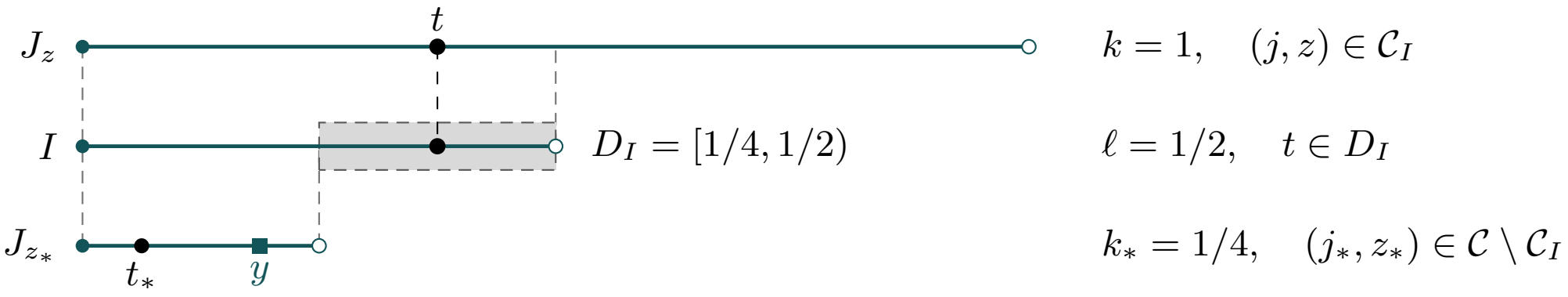
\begin{figure}[htbp]
\centering
\begin{tikzpicture}[x=1cm,y=1cm,font=\small,every node/.style={inner sep=1.7pt}]
\draw[black!55,densely dashed] (0,0)--(0,1.68)
 (2,0)--(2,.84) (4,.84)--(4,1.68);
\fill[black!15] (2,.64) rectangle (4,1.04);
\draw[black!65,densely dashed] (2,.64) rectangle (4,1.04);
\foreach \level/\len/\lab in {1.68/8/{J_z},.84/4/{I},0/2/{J_{z_*}}}{
 \draw[accent,line width=.9pt] (0,\level)--(\len,\level);
 \fill[accent] (0,\level) circle (1.65pt);
 \draw[accent,fill=white] (\len,\level) circle (1.65pt);
 \node[left=4pt] at (0,\level) {$\lab$};
}
\draw[dashed] (3,1.68)--(3,.84);
\fill (3,1.68) circle (1.95pt) node[above=2pt] {$t$};
\fill (3,.84) circle (1.95pt);
\node[right] at (4.23,.84) {$D_I=[1/4,1/2)$};
\fill (.5,0) circle (1.8pt) node[below=2pt] {$t_*$};
\fill[accent] (1.435,-.065) rectangle (1.565,.065);
\node[below=2pt,text=accent] at (1.5,0) {$y$};
\node[right] at (8.55,1.68) {$k=1,\quad (j,z)\in\mathcal C_I$};
\node[right] at (8.55,.84) {$\ell=1/2,\quad t\in D_I$};
\node[right] at (8.55,0) {$k_*=1/4,\quad (j_*,z_*)\in\mathcal C\setminus\mathcal C_I$};
\end{tikzpicture}
\caption{Only $J_z$ and $J_{z_*}$ participate. Here $I$ has one empty child,
so $D_I=[1/4,1/2)$. Descent stops there even though $t\in D_I$. The square
marks a test point $y\in J_{z_*}$.}
\label{fig:two}
\end{figure}

For $I\in\mathcal I$ let $\ell=|I|$. We choose $(j_*,z_*)\in\mathcal C$ with
$J_{z_*}\subseteq I$ and write $z_*=(c_*,d_*)$, $p_*=c_*-a$,
$\Delta_*=|u(z_*)-u(x)|$ and $k_*=h_{j_*}\le\ell$. The representative need
not belong to $\mathcal C_I$ (Figure~\ref{fig:two}). For each member of
$\mathcal C_I$ we have $|p_*-t|\le k_*+\ell\le2\ell$ and $k\ge\ell$.
Comparing the short lines with the long one at $c_*$, we find
\[
 |c_*-c|\le2\ell+k\le3k,\qquad
 |d+(c_*-c)u(z)-d_*|\le 2\ell\Delta+k_*\Delta_*\le6\ell\lambda_q.
\]
Hence $F_z(c_*-c)\le\Delta+\Delta_*+6L\ell\lambda_q<16\lambda_q$ and
$\gamma_j(z,c_*-c)\le a_q(k)\le\rho$. Under the first hypothesis, testing at
$z_*$ with radius $6\ell\lambda_q$ yields
\[
 A\ge\Rop b_0(z_*)\ge
 \frac{\rho^{-1/3}}{96\ell}\int_{\mathcal C_I} b_0\dd\nu.
\]
Under the second hypothesis, let $y\in J_{z_*}\subseteq I$ be as in the
statement. Since $|y-p|\le\ell+k\le2k$ and $|y-t|\Delta\le2\ell\lambda_q$, we
can test at $\X(y)$ with radius $2\ell\lambda_q$. Using
$\gamma_j^{-1/3}\ge1$, we obtain
\[
 B\ge\Rop b_0(\X(y))\ge\frac1{32\ell}\int_{\mathcal C_I} b_0\dd\nu.
\]
The conclusions follow by summation since $\sum_{I\in\mathcal I}|I|\le2L_q$.
\end{proof}

\subsection{A single test for marked crossings}
For the same disjoint sets $E_j$ and nonnegative Borel $b_0$, we define
\[
 V_q b_0=\sum_j\pv_{4k\lambda_q}(\ind_{E_j}b_0\omega_{j,q}),
 \qquad Vb_0=\sum_q V_q b_0.
\]
By symmetry of vertical averages and \eqref{wt}, for $v\ge0$,
\[
 \int v Vb_0\le\sum_j\int_{E_j}b_0\,\V v\sum_q\omega_{j,q}
 \lesssim\int b_0\,\V v.
\]
By taking $v=1$ and using $L^2$ duality, we obtain boundedness of $V$ on
$L^1$ and $L^2$, respectively.

For fixed $(i,x,K)$ let $\mathcal S$ be any measurable family of marked
crossings in $K$ with $z\in E_j$. We claim that
\begin{equation}\label{markedpair}
 \left(\int_{\mathcal S} b_0\dd\nu\right)^2
 \lesssim |K|\int_{\mathcal S} b_0 V_q b_0\dd\nu,
\end{equation}
where $q$ is the crossing index. At fixed $(p,q)$ let $\mathcal S_{p,q}$
denote the section in $(j,d)$, with $\dd\sigma=\dd d/(k\lambda_q)$ times
counting measure in $j$. For fixed $z_*=(a+p,d_*)$ in this section, all
members of radius $k\ge k_*$ satisfy
$|d-d_*|\le2(k+k_*)\lambda_q\le4k\lambda_q$ by \eqref{cmp}. By \eqref{inv},
the integral of $b_0$ over them against $\sigma$ is at most
$8 B_K(p)V_q b_0(z_*)$ for almost every $p$. Ordering pairs by radius, we
attach the weight to the larger radius and count ties at most twice. Hence
\[
 \left(\int_{\mathcal S_{p,q}}b_0\dd\sigma\right)^2
 \le16B_K(p)\int_{\mathcal S_{p,q}} b_0 V_q b_0\dd\sigma.
\]
Truncation and monotone convergence cover unbounded $b_0$. At most two $q$
occur at each $p$. Taking square roots, we deduce \eqref{markedpair} by
Cauchy--Schwarz in $q$ and then $p$, since $\int B_K\lesssim |K|$.

\subsection{A common selection}
\begin{lemma}\label{half}
For every Borel partition $G=\bigcup_{j=0}^J E_j$ of a set of finite
measure, there exist Borel subsets $G'_j\subseteq E_j$ with
$\sum_j|G'_j|\ge|G|/2$ such that
\begin{equation}\label{retain}
 \sup_i D_i g\lesssim1\quad\text{almost everywhere},\qquad g_j=\ind_{G'_j}.
\end{equation}
\end{lemma}
\begin{proof}
With $\Rop$ and $V$ defined using the original sets $E_j$, we take
\[
 G'_j=E_j\cap\{\Rop\ind_G+V\ind_G\le C_0\}.
\]
The weak $(1,1)$ bound for $\Rop$ and the $L^1$ bound for $V$ ensure
$\sum_j|G'_j|\ge|G|/2$ for an absolute $C_0$ independent of $i$.

For fixed $(i,x)$ in \eqref{row} only crossings with $z\in G'_j$ contribute,
and $B_{2h}g(x)$ is bounded since $g\le1$. On either root cell $K$ of length
$h$, Lemma~\ref{two} with $b_0=\ind_G$ and $A=C_0$, together with
Lemma~\ref{geo}, bounds the unmarked mass at fixed $\rho$ by
$C\rho^{1/3}\sum_q L_q\lesssim h\rho^{7/30}$. The sum over dyadic $\rho$ is
$O(h)$.

On the marked part $\mathcal S$ we have $V_q\ind_G\le V\ind_G\le C_0$, so
\eqref{markedpair} implies
$\nu(\mathcal S)^2\lesssim h C_0\,\nu(\mathcal S)$. Since the mass is finite
by Section~\ref{cross}, $\nu(\mathcal S)\lesssim h$. Equation~\eqref{row}
proves \eqref{retain}.
\end{proof}

\begin{proof}[Proof of Theorem~\ref{tri} and the local weak bound]
For Corollary~\ref{weak} we treat graphs with $HL\le1/100$. For either
$\mathcal T f$ or $M_J f=\max_{j\le J}B_{h_j}|f|$, let $G$ be a
finite-measure Borel subset of the superlevel set at $\xi>0$. We partition it
by the first index exceeding $\xi$ and take $g_j$ from Lemma~\ref{half}. For
$\mathcal T$ the ordered pairing yields
\[
 \xi|G|/2\le\sum_j\int g_jT_j f=\sum_i\int f_i D_i g
 \lesssim\sum_i\|f_i\|_1.
\]
For $M_J$ the same selection leads to
\[
 \|\cA g\|_2^2\le2\sum_i\int g_i D_i g\lesssim |G|,\qquad
 \xi|G|/2\le\int |f|\cA g\lesssim\|f\|_2|G|^{1/2}.
\]
Alternatively, Theorem~\ref{tri} alone implies the square bound for a
retained tuple. For $a_j=\ind_{E_j}$ and $g_j=a_j\ind_{\{\mathcal T a\le C_0\}}$
with $C_0$ large, $\|\cA g\|_2^2\le2\sum_j\int g_jT_j a\le2C_0|G|$. We
conclude by exhausting the level sets and, for the maximal bound, letting
$J\to\infty$ and rounding radii up to dyadic scales.
\end{proof}

\section{The strong estimate}\label{strongsec}
Let $S=\|M_J\|_{2\to2}$, finite for each $J$. For nonnegative functions with
disjoint positivity sets $E_j=\{g_j>0\}$, let $g=\sum_jg_j$. We construct
$Z\ge0$ such that
\[
 D_i g\lesssim B_{2h_i}g+B_{h_i}Z\quad\text{a.e. for every }i,
 \qquad \|Z\|_2\lesssim(1+S)^{2/5}\|g\|_2.
\]
We normalize $\|g\|_2=1$ by homogeneity. We need only that the exponent $2/5$
be less than one, since pairing with $g_i$ will bound $S^2$ by a constant
times $(1+S)^{1+2/5}$.

\subsection{A majorant for the rank test}
By Jensen's inequality, $(B_{4h_j}v^2)^{1/2}\le(B_{4h_j}|v|^3)^{1/3}$. Since
$2H$ and $4H$ are the only new radii, by the definition of $S$ we obtain
\begin{equation}\label{Lthree}
 \|(\max_j B_{4h_j}|v|^3)^{1/3}\|_6
 =\|\max_j B_{4h_j}|v|^3\|_2^{1/3}
 \lesssim(1+S)^{1/3}\|v\|_6.
\end{equation}
By the pairing estimate after \eqref{test}, duality and the vertical maximal
inequality, $\|\Rop\|_{6/5\to6/5}\lesssim(1+S)^{1/3}$. Let
\[
 b_0=g^{5/3},\qquad U=b_0+\Rop b_0,\qquad Y_0=(\Rop U)^{3/5}.
\]
Since $\|b_0\|_{6/5}=1$, we have $\|U\|_{6/5}\lesssim(1+S)^{1/3}$ and
$\|Y_0\|_2=\|\Rop U\|_{6/5}^{3/5}\lesssim(1+S)^{2/5}$. Both applications of
\eqref{test} use the same $E_j$ and the same Borel representatives on every
fiber. We test $b_0$ at short centers and $U$ on the long segments.

\subsection{A majorant for marked crossings}
With $E_j=\{g_j>0\}$ in \eqref{markedpair}, let $H_{j,q}=g_j V_q g$. By the
$L^2$ bound for $V$,
\[
 \sum_{j,q}\int H_{j,q}=\int g Vg\lesssim1.
\]
We distribute this mass over tubes about the short lines by setting
\[
 \Psi(c',d')^2=\sum_{j,q}\int_{\substack{|c'-c|\le2k\\
         |d'-d-(c'-c)u(z)|\le2k\lambda_q}}
           H_{j,q}(z)\frac{\dd z}{k^2\lambda_q},
 \qquad Z=Y_0+\Psi.
\]
Each tube has area $16k^2\lambda_q$, so
$\|\Psi\|_2^2=16\sum_{j,q}\int H_{j,q}\lesssim1$ and $\|Z\|_2\lesssim(1+S)^{2/5}$.

\subsection{A local estimate}
For a long segment $(i,x)$ let $\dd\mass=g_j(z)\dd\nu$ and $Z_x(y)=Z(\X(y))$.
Absolute continuity of $\nu$ in $z$ for each $j$ allows us to omit centers
with $U(z)=\infty$. We also omit endpoints and the null exceptions to
\eqref{ends} for all cells $K$ of length at least $h_J$.

\begin{lemma}\label{loclemma}
For each dyadic cell $K$ of either root and every $\tau>0$,
\begin{equation}\label{local}
 \mass\{J_z\subseteq K,\ \essinf_{J_z}Z_x<\tau\}\lesssim\tau|K|.
\end{equation}
\end{lemma}
\begin{proof}
Let $\mathcal F$ be the family in \eqref{local}, empty for $|K|<h_J$. Since
$\essinf_I Z_x<\tau$ means $|\{y\in I:Z_x(y)<\tau\}|>0$ in the long-segment
parameter, the condition selects entire classes with a common $J_z$, hence a
measurable family. We classify the crossings by \eqref{ends} for $K$.

\emph{Unmarked crossings.}
For fixed $(\rho,q)$ let $\mathcal C$ denote the unmarked part of
$\mathcal F$. Each selected cell contains $y$ with $Z_x(y)<\tau$, so
$\Rop U(\X(y))<\tau^{5/3}$. By the long-segment test in Lemma~\ref{two},
$\int_{\mathcal C} U\dd\nu\lesssim L_q\tau^{5/3}$. On $\{U\le s\}$ we have
$\Rop b_0\le s$. Together with $b_0\le U$, the short-center test on this
subfamily implies
\[
 \int_{\mathcal C\cap\{U\le s\}} b_0\dd\nu
 \lesssim L_q\min(\rho^{1/3}s,\tau^{5/3}).
\]
The two bounds agree at $s_*=\tau^{5/3}\rho^{-1/3}$. On
$\mathcal C_m=\mathcal C\cap\{2^{m-1}s_*<U\le 2^ms_*\}$ we obtain
\[
 \int_{\mathcal C_m}b_0\dd\nu\lesssim L_q\tau^{5/3}\min(2^m,1),
 \qquad \nu(\mathcal C_m)\lesssim L_q\rho^{1/3}2^{-m},
\]
where the second estimate uses the integral of $U$. Since $g_j=b_0^{3/5}$ on
$E_j$, H\"older's inequality implies
\[
 \mass(\mathcal C_m)\lesssim L_q\tau\rho^{2/15}
       \min(2^{m/5},2^{-2m/5}).
\]
Both tails are summable, so $\mass(\mathcal C)\lesssim L_q\tau\rho^{2/15}$.
By Lemma~\ref{geo} the unmarked mass is at most
$C\tau |K|\sum_\rho\rho^{1/30}\lesssim \tau |K|$.

\emph{Marked crossings.}
For the marked part $\mathcal S$ of $\mathcal F$,
\eqref{markedpair} with $b_0=g$ yields
\[
 \mass(\mathcal S)^2\lesssim |K|\int_{\mathcal S}H_{j,q}\dd\nu.
\]
Distributing each term uniformly over $J_z$, we obtain
\[
 \int_{\mathcal S}H_{j,q}\dd\nu=\int_K\mathcal W(y)\dd y,\qquad
 \mathcal W(y)=\int_{\mathcal S}\frac{\ind_{J_z}(y)}kH_{j,q}(z)\dd\nu
             =\sum_{I\subseteq K}a_I\ind_I(y),
\]
where $a_I$ collects the terms with $J_z=I$. For $y\in J_z$ we have
$|y-p|\le2k$ and $|y-t|\Delta\le2k\lambda_q$, so $\X(y)$ lies in the tube
defining $\Psi$. Since $\dd\nu/k=\dd z/(k^2\lambda_q)$ at each $j$ and each
crossing has a unique angular index,
$\mathcal W(y)\le\Psi(\X(y))^2\le Z_x(y)^2$.

\begin{figure}[htbp]
\centering
\begin{tikzpicture}[x=1cm,y=1cm,font=\small,every node/.style={inner sep=1.8pt}]
\draw[black!65,densely dashed] (2.5,-.24)--(2.5,1.28)
 (3.5,-.24)--(3.5,1.85);
\foreach \start/\stop/\yy/\lab in {0/8/0/K,0/4/.57/P,2/4/1.14/I,3/4/1.71/{I'}}{
 \draw[accent,line width=.9pt] (\start,\yy)--(\stop,\yy);
 \draw[accent,thick] (\start+.065,\yy+.105)--(\start,\yy+.105)
   --(\start,\yy-.105)--(\start+.065,\yy-.105)
   (\stop-.05,\yy+.105) .. controls (\stop+.017,\yy+.05)
   and (\stop+.017,\yy-.05) .. (\stop-.05,\yy-.105);
 \node[left=4pt] at (\start,\yy) {$\lab$};
 \draw[accent,thick,fill=white] (3.5,\yy) circle (2.2pt);
}
\foreach \yy in {0,.57,1.14}
 \fill (2.5,\yy) circle (2.1pt);
\node[below] at (2.5,-.22) {$y$};
\node[below,text=accent] at (3.5,-.22) {$y'$};
\node[right] at (5.05,1.49) {$y\in I\setminus I'$};
\node[right,text=accent] at (5.05,.78) {$y'\in I'$};
\node[right] at (8.75,1.49) {$\mathcal W(y)=a_K+a_P+a_I$};
\node[right,text=accent] at (8.75,.78) {$\mathcal W(y')=\mathcal W(y)+a_{I'}$};
\end{tikzpicture}
\caption{Only the four cells shown have positive coefficients. The three
terms at $y$ (dots) persist throughout $I$. At $y'$ (rings) the term
$a_{I'}$ also contributes.}
\label{fig:anc}
\end{figure}
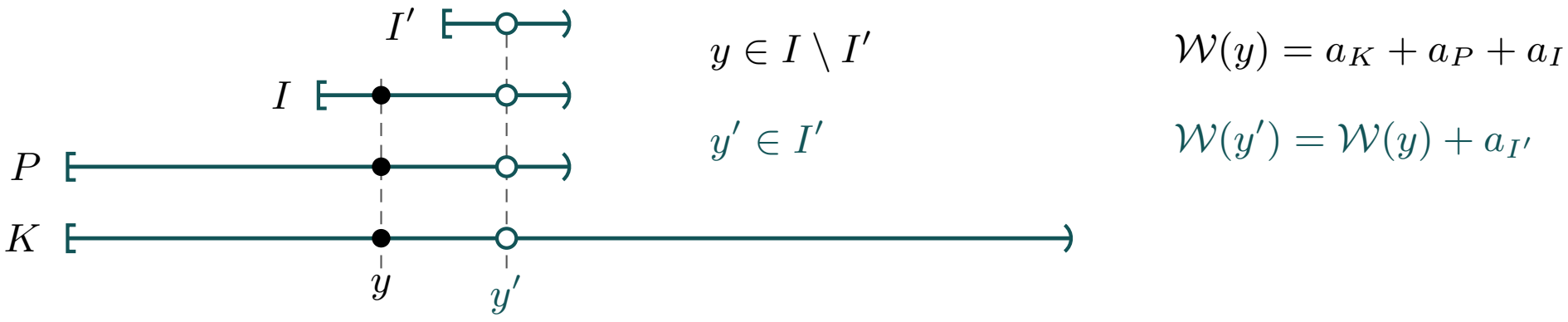

Where $\mathcal W(y)>0$, the contributing cells form a finite chain. All
terms at $y$ persist throughout its smallest cell $I$ (Figure~\ref{fig:anc}).
Since $a_I>0$, some selected crossing has $J_z=I$, whence
$\mathcal W(y)\le\essinf_I Z_x^2<\tau^2$. Thus
$\mass(\mathcal S)\lesssim\tau|K|$, proving \eqref{local}.
\end{proof}

\subsection{Summation and duality}
By the fixed-radius bound, for almost every $x$ and all $i$, $Z_x$ is
integrable on $[-h_i,h_i]$. For such $(i,x)$ let $m(I)=\essinf_I Z_x$.
Crossings with $m(J_z)=0$ have zero mass by letting $\tau\downarrow0$ in
\eqref{local} on both roots. For $\tau\in2^\Z$, the maximal dyadic cells $K$
in these roots with $m(K)\ge\tau$ are disjoint and cover all $J_z$ with
$\tau\le m(J_z)<2\tau$. By \eqref{local} at $2\tau$ on each $K$,
\[
 \mass\{\tau\le m(J_z)<2\tau\}
 \lesssim \tau\sum_K|K|
 \le \tau|\{y\in[-h_i,h_i]:Z_x(y)\ge\tau\}|.
\]
Summing over $\tau$, we obtain a total mass $\lesssim h_i B_{h_i} Z(x)$. By
\eqref{row}, $D_i g\lesssim B_{2h_i}g+B_{h_i}Z$.

Only the fixed radius $2H$ is new in $\max_i B_{2h_i}g$, so
\[
 \|\cA g\|_2^2\le 2\sum_i\int g_iD_i g
 \lesssim 1+S+S\|Z\|_2\lesssim(1+S)^{7/5}.
\]
The supremum of $\|\cA g\|_2$ over normalized tuples equals $S$. The pairing
with $f\ge0$ is bounded by $\int gM_Jf$, with equality for the partition by
the least maximizing index. Hence $S^2\lesssim(1+S)^{7/5}$ uniformly in $J$,
and $\|Z\|_2\lesssim1$ for normalized tuples.

The exponents may vary, with constants depending on them only in this
paragraph. We may use $1+\delta$ in \eqref{first}, $\varepsilon$ for $1/20$
in \eqref{wt}, and $\beta$ for $1/3$ throughout the rank argument ($W^*$,
\eqref{test} and Lemma~\ref{two}), so the rank moment has order $2\beta$. For
$0<\beta<1/2$ and $0<\varepsilon<\delta<2\beta/5$ we may use
$n_\rho(q)^{-1-\eta}$ in \eqref{wt} with
$0<\eta<(\delta-\varepsilon)/(2+\delta)$. Interpolating the first two moments
yields $\int N_{P,\rho}^{1+\eta}
\lesssim\rho^{\delta-(2+\delta)\eta}|P|$,
sufficient for \eqref{inv}. The rank moment is finite since $2\beta<1$, and
the two tests leave the summable power $\rho^{2\beta/5-\delta}$.

\section{The critical radius and differentiation}\label{finish}
For both positive averages and fixed Hilbert truncations we control the
long-time contribution at the critical radius and reduce short times to
bounded Lipschitz graphs.

\subsection{The critical radius}\label{critrad}
Let $L_0=L$ for $w(x)=e_x$ and $L_0=\Lip(v)$ for $w=v$, with $HL_0\le1$. For
$1<p<\infty$ and $|t|<H$ we claim that
\begin{equation}\label{flow}
 \Phi_t(x)=x+t w(x),\qquad
 \|f\circ\Phi_t\|_p\le(1-|t|L_0)^{-1/p}\|f\|_p.
\end{equation}
For graphs this follows by vertical substitution since the difference
quotients of $P_{a,t}$ are at least $1-|t|L$. For unit fields,
$|\Phi_t(x)-\Phi_t(y)|\ge(1-|t|L_0)|x-y|$ makes $\Phi_t$ bi-Lipschitz onto
its image. Differentiating $|v|^2=1$ implies $v^\top Dv=0$ almost everywhere,
so $\operatorname{rank}Dv\le1$. Since
$|\operatorname{tr}(ab^\top)|\le |a||b|=\|ab^\top\|_{\mathrm{op}}$,
\[
 \det(I+tDv)=1+t\operatorname{tr}Dv\ge1-|t|L_0,
\]
and the claim follows by the area formula. The rank bound makes the
singularity integrable even at $HL_0=1$.

For $A_h^w f=(2h)^{-1}\int_{-h}^h f\circ\Phi_t\dd t$, Minkowski's inequality
yields
\[
 \|A_H^w |f|\|_p\le\int_0^1(1-s)^{-1/p}\dd s\,\|f\|_p=p'\|f\|_p.
\]
This ensures absolute integrability in $t$ almost everywhere and, by testing
null sets, independence of representatives for all radii simultaneously. For
$0<c<1$, both the maximal average over $cH\le h\le H$ and the part of any
Hilbert truncation with $|t|\ge cH$ are bounded by $2c^{-1} A_H^w|f|$.

\subsection{Two graph charts}\label{charts}
By dilation we may assume $H=1$, $L_0\le1$. We consider a strong or weak
$L^p$ bound for the positive maximal operator, or a uniform strong $L^p$
bound for fixed Hilbert truncations, $1<p<\infty$. A bound up to a fixed
radius $c\le1/4$ for graphs with $|u|\le1$ and $\Lip(u)\le2$ extends to
radius one for unit fields. Indeed, on $E=\{|v_1|\ge1/\sqrt2\}$ the slope
$u=v_2/v_1$ satisfies
\[
 |u(x)-u(y)|\le 2|\det(v(x),v(y))|\le 2|v(x)-v(y)|.
\]
We truncate the McShane extension of the slope to $[-1,1]$. At centers in
$E$, with $\rho=|v_1|$, we pass to horizontal time to obtain
\[
 A_h^v f=B_{\rho h}f,\qquad
 H^v_{r,a}f=\operatorname{sgn}(v_1)H^u_{\rho r,\rho a}f.
\]
For $a\le c$ the error in replacing the latter endpoints by $r,a$ is at most
$\sum_{d\in\{r,a\}}\int_{d/\sqrt2\le |t|\le d}|f(x-te_x)|\dd t/|t|$. Each
term is uniformly bounded in norm by \eqref{flow} since $2d\le1/2$. Off $E$
we interchange coordinates. The long-time estimate covers the remaining
radii.

\subsection{Vertical rescaling}\label{compression}
Conversely, uniform bounds for unit fields imply graph bounds under
\eqref{lip} without horizontal regularity. With $H=1$ and $L\le1$, we
truncate $u$ at $\pm j$ and convolve with a smooth compactly supported
probability kernel chosen so that the $L^1$ error relative to the truncation
is $\le2^{-j}$ on $[-j,j]^2$. The resulting slopes satisfy $u_j\to u$ almost
everywhere and $\Lip_b u_j\le L$. For $\eta_j>0$ with
$\eta_j(\|u_j\|_\infty+\|\partial_a u_j\|_\infty)\le1/j$, we set
\[
 T_j(a,b)=(a,\eta_j b),\quad
 s_j=(1+\eta_j^2u_j^2)^{1/2},\qquad
 v_j(T_j x)=(1,\eta_j u_j(x))/s_j(x).
\]
Since normalization is nonexpansive on these vectors, differentiation of the
rescaled slope bounds the seminorm of $v_j$ by $(L^2+j^{-2})^{1/2}$. Every
fixed outer radius $a<1$ is therefore admissible for large $j$. Applied to
$f\circ T_j^{-1}$ at $T_jx$, the unit average of radius $h$ equals
$B^{u_j}_{h/s_j(x)}f(x)$ and the unit truncation with endpoints $r,a$ equals
$H^{u_j}_{r/s_j(x),a/s_j(x)}f(x)$. The Jacobian cancels in the norm or
level-set bound. For $f\in C_c$, the graph expressions follow almost
everywhere from $s_j\to1$ and dominated convergence, using $r>0$ for the
signed integral. Fatou's lemma transfers the bounds, first for finite maxima
in the case of averages. By \eqref{flow} and density they extend at fixed
radii. For averages we then exhaust rational radii. Absolute integrability
allows passage to the outer endpoint one from below. This requires uniformity
over fields, whereas Theorem~\ref{ht:main} assumes a bound only for the given
field.

\subsection{Differentiation}\label{diff}
Dyadic rounding (Section~\ref{cross}) and the estimates of
Sections~\ref{weaksec} and~\ref{strongsec} establish the short-time graph
bounds. The long-time estimate and the two charts complete \eqref{result},
\eqref{unitmax} and \eqref{weakmax}, with an independent weak-type proof. For
$2\le p<\infty$, Jensen's inequality and the strong estimate for $|f|^{p/2}$
yield the constant $C^{2/p}$. The $L^\infty$ bound follows by normalization.
For measurable $r(x)\in(0,H]$, the operator $Tf(x)=A_{r(x)}^w f(x)$ satisfies
$\|T^*\varphi*\eta\|_2\le C\|\varphi\|_2$ for every probability measure
$\eta$ by duality and Young's inequality.

For $x\in B(0,D)$ and $f\in L^2_{\mathrm{loc}}$ we truncate $f$ to $B(0,D+1)$.
Since $w(x)$ is finite, all sufficiently short averages at $x$ are unchanged.
We write the truncation as $\varphi+e$ with $\varphi\in C_c$. By continuity,
the limsup of $A_h^w(|f-f(x)|)(x)$ is at most
$|e(x)|+\sup_{h\le H}A_h^w|e|(x)$. Its level set at height $\xi>0$ has
measure $O(\xi^{-2}\|e\|_2^2)$ in the ball. Differentiation follows by
letting $\|e\|_2\to0$ and exhausting space.

\subsection{Sharpness}\label{exsharp}
Let $u(a,b)=b/\max(1,a)$, $\phi=\arctan u$ and $v=(\cos\phi,\sin\phi)$. The
optimal vertical Lipschitz constant of $u$ is $1$. We have
$|\nabla\phi|=1/(1+b^2)$ for $a<1$ and $|\nabla\phi|=1/\sqrt{a^2+b^2}$ for
$a>1$. The formulas for $\phi$ agree along $a=1$, so integration along
segments implies $\Lip(v)\le1$, with equality since $|\partial_b v|=1$ at
$b=0$ and $a<1$.

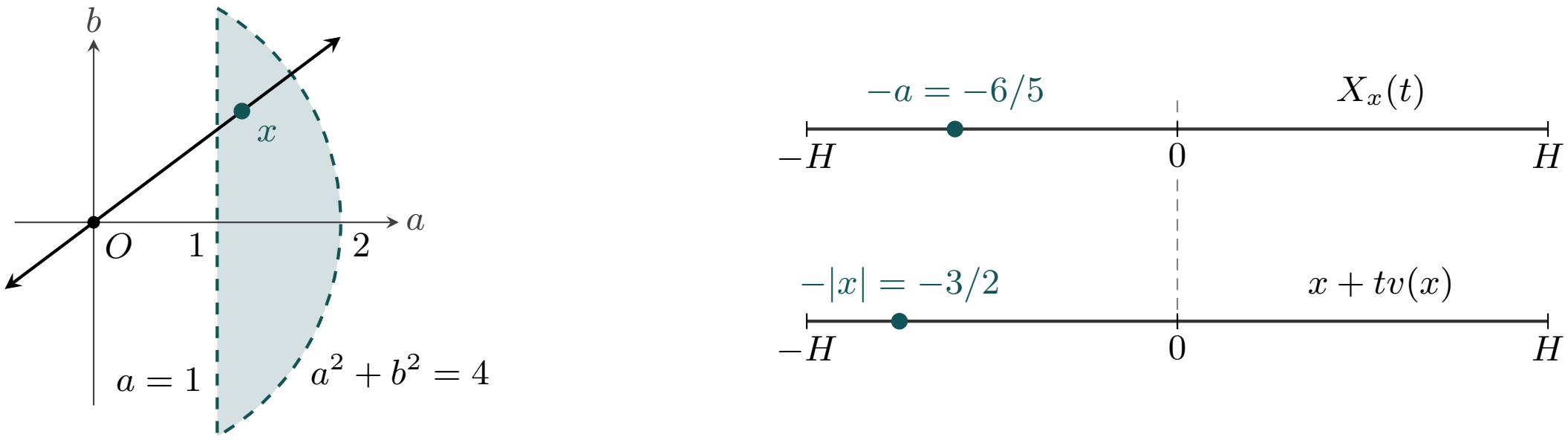
\begin{figure}[htbp]
\centering
\begin{tikzpicture}[x=1cm,y=1cm,font=\small,>=stealth,every node/.style={inner sep=1.6pt}]
\begin{scope}[x=1.1cm,y=1.1cm]
 \filldraw[accent,fill=accent!18,thick,dashed] (60:2)
  arc[start angle=60,end angle=30,radius=2]
  arc[start angle=30,end angle=0,radius=2]
  arc[start angle=0,end angle=-30,radius=2]
  arc[start angle=-30,end angle=-60,radius=2] -- cycle;
 \draw[->,black!75] (-.64,0)--(2.47,0) node[right] {$a$};
 \draw[->,black!75] (0,-1.48)--(0,1.48) node[above] {$b$};
 \draw[<->,thick] (-.72,-.54)--(2,1.5);
 \fill (0,0) circle (1.6pt) node[below right=1pt] {$O$};
 \fill[accent] (1.2,.9) circle (2.1pt) node[below right=2pt] {$x$};
 \node[below left=1.1pt] at (1,0) {$1$};
 \node[below right=1.1pt] at (2,0) {$2$};
 \node[left=2pt] at (1,-1.27) {$a=1$};
 \node[right=3pt] at (1.6,-1.2) {$a^2+b^2=4$};
\end{scope}
\begin{scope}[shift={(9.65,0)},x=1.65cm,y=1cm]
 \draw[black!50,densely dashed] (0,-1.13)--(0,1.14);
 \foreach \yy/\hit/\lab/\name in {.83/-1.2/{-a=-6/5}/{X_x(t)},-.88/-1.5/{-|x|=-3/2}/{x+tv(x)}}{
  \draw[black!80,thick] (-2,\yy)--(2,\yy);
  \foreach \xx/\tick in {-2/{-H},0/0,2/H}{
   \draw (\xx,\yy-.07)--(\xx,\yy+.07);
   \node[below,fill=white] at (\xx,\yy-.07) {$\tick$};
  }
  \fill[accent] (\hit,\yy) circle (2.1pt) node[above=3pt] {$\lab$};
  \node[above=3pt] at (1.1,\yy) {$\name$};
 }
\end{scope}
\end{tikzpicture}
\caption{For $H=2$ the shaded cap is $\{a>1,\ |x|<2\}$. At
$x=(6/5,9/10)$ both paths follow the same line. Dots on the $t$-axes
mark the times at which the paths reach $O$. For the convention
$x-tw(x)$ the signs of both times are reversed.}
\label{fig:sharp}
\end{figure}

For $H>1$ the circular cap $\{a>1,\ |x|<H\}$ has positive area. There
$\X(t)=(1+t/a)x$ and $x+tv(x)=(1+t/|x|)x$, so both segments pass through the
origin at the interior parameters $-a$ and $-|x|$, respectively
(Figure~\ref{fig:sharp}). Let $f(y)=1/(|y|\log(1/|y|))$ for $0<|y|<e^{-1}$
and $f=0$ elsewhere. For $0<r_0<e^{-1}$ we have
\[
 \|f\|_2^2=2\pi\int_0^{e^{-1}}\frac{\dd r}{r\log^2(1/r)}=2\pi,
 \qquad \int_0^{r_0}\frac{\dd r}{r\log(1/r)}=\infty.
\]
Along either line the distance to the origin is proportional to the distance
from the corresponding parameter. Both averages of radius $H$ are infinite on
the cap. No uniform weak bound holds even for smooth functions, since smooth
radial cutoffs produce $0\le f_j\uparrow f$ with $f_j\in C_c^\infty(\R^2)$
and $\|f_j\|_2\le\|f\|_2$, and monotone convergence applies.

For the orientation in \eqref{ht:strong} the parameters are $a$ and $|x|$,
both in $(1,H)$ on the cap. The negative half-line misses the support of $f$,
and $1/t$ has a positive lower bound near the intersection. The same smooth
sequence disproves weak type $(2,2)$ for both fixed truncations $H_{1/2,H}^u$
and $H_{1/2,H}^v$. Replacing $u,v,f$ by
$u(L_0\,\cdot),v(L_0\,\cdot),f(L_0\,\cdot)$ proves failure of weak type
$(2,2)$ for all $L_0>0$ and $H>1/L_0$, with inner cutoff $1/(2L_0)$ for the
singular integrals.

\section{Positive averages and the Hilbert transform}\label{ht:geometry}

We begin the proof of \eqref{ht:strong} with a conditional theorem
that also covers $p<2$. Both arguments use the same geometry and packet estimates.

\subsection{A conditional estimate}
For planar singular integrals we write $z=(x,y)$ and denote the outer
radius $H$ of the introduction by $R$, reserving $H$ for a testing set. For graphs let
$B=\sup_x\Lip_yu(x,\cdot)$. With $S_t z=(x-t,y-tu(x,y))$ for graphs
and $S_t z=z-tv(z)$ for unit fields, we define
\[
 M_R f(z)=\sup_{0<h\le R}\frac1{2h}\int_{-h}^h |f(S_tz)|\dd t,\qquad
 H_{r,R} f(z)=\int_{r<|t|<R} f(S_tz)\frac{\dd t}t.
\]
Superscripts $u,v$ distinguish the cases. In particular, $M_R^u$
is $\mathcal M_R$ of Theorem~\ref{graph}. The composition estimate \eqref{flow} applies
to $S_t=\Phi_{-t}$. We write $\mathsf{RW}(q,A)$ for
\begin{equation}\label{ht:rw}
 |\{M_R\ind_F>s\}|\le (A/s)^q |F|\qquad (s>0,\ 0<|F|<\infty),
\end{equation}
with $A\ge1$. All constants are independent of the truncation ratio.

\begin{theorem}\label{ht:main}
Let $1<q<2$ and suppose \eqref{ht:rw} holds for the field in question.
\begin{enumerate}
\item For a graph field with $BR\le1$ and $q<p<\infty$,
\begin{equation}\label{ht:mixed}
 \left(\int_\R \sup_{0<r<R}
  \|H^u_{r,R}f(x,\cdot)\|_{L^p_y}^{p}\dd x\right)^{1/p}
  \le C_{p,q} A\|f\|_p.
\end{equation}
No horizontal regularity is required.
\item For a Lipschitz unit field with $R\Lip(v)\le1$ one has
\begin{equation}\label{ht:unit}
 \sup_{0<r<R}\|H^v_{r,R} f\|_p\le C_{p,q} A\|f\|_p
 \qquad (q<p<\infty).
\end{equation}
The hypothesis in this statement concerns only $v$ itself.
\end{enumerate}
\end{theorem}

Taking the supremum in \eqref{ht:mixed} after vertical integration
allows one inner radius per vertical line. At $q=2$,
Corollary~\ref{weak} supplies \eqref{ht:rw}, but a different argument
is needed. We use Theorem~\ref{tri} for the weak $(1,1)$ bound on ordered compositions.

\subsection{The strip and its exceptional sets}
In the local graph estimates through Section~\ref{ht:powers} we take
$|u|\le1$. Let $\cD=I\times\R$ with $B|I|\le1/10$ and $U\subset\cD$
measurable. The conditional estimate requires \eqref{ht:rw} only for
$\ind_U M^u_{|I|}$, with $F$ arbitrary. For the vertical Hardy--Littlewood maximal
operator $M_y$ and $\M f=\ind_U M^u_{|I|}(M_y f)$, we have
\begin{equation}\label{ht:composed}
 |\{\M\ind_F>s\}|\lesssim_q (A/s)^q|F|.
\end{equation}
Layer cake and the equivalent weak norm defined by integration over
sets extend the restricted bound to $L^{q,1}\to L^{q,\infty}$.
Since $M_y\ind_F\le1$, the strong $L^{s_0}$ estimate for $M_y$
with $1<s_0<q$ implies $\|M_y\ind_F\|_{q,1}\lesssim_q |F|^{1/q}$.
Restricted interpolation with $L^\infty$ also yields
$\|\ind_U M^u_{|I|} f\|_p\lesssim_{p,q} A\|f\|_p$ for $p>q$.
These arguments include $q=2$.

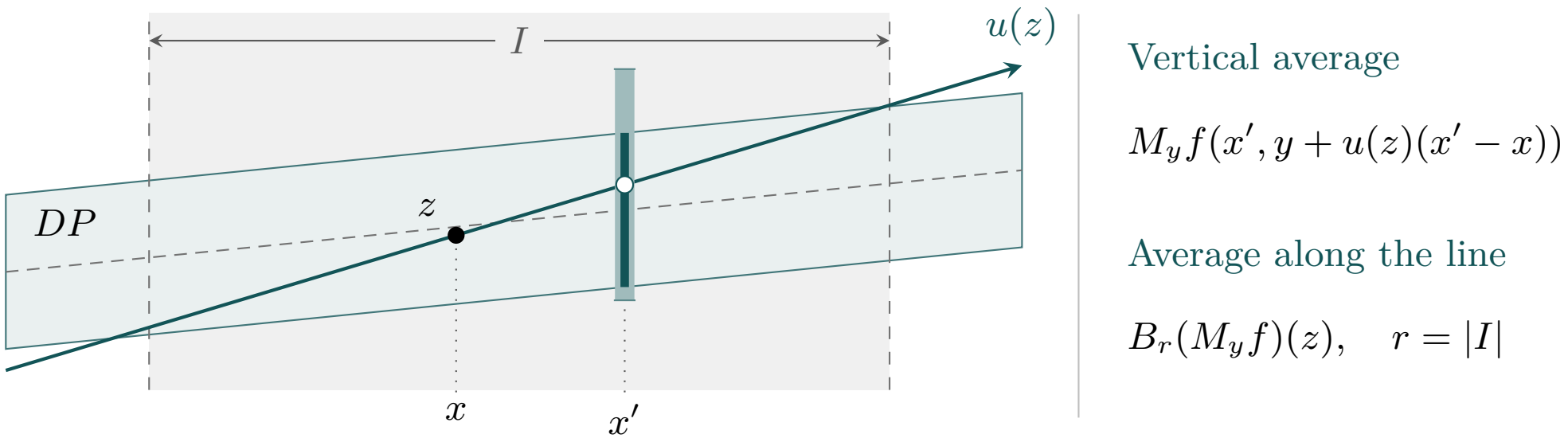
\begin{figure}[htbp]
\centering
\begin{tikzpicture}[font=\small,>=stealth]
  \fill[black!6] (1.45,.41) rectangle (7.6,3.54);
  \filldraw[fill=accent!9,draw=accent!80] (.26,.75)--(8.7,1.594)--(8.7,2.874)--(.26,2.03)--cycle;
  \draw[dashed,black!55] (1.45,.41)--(1.45,3.54) (7.6,.41)--(7.6,3.54);
  \draw[black!55,densely dashed] (.26,1.39)--(8.7,2.234);
  \draw[accent,thick,->] (.26,.572)--(8.7,3.104) node[above=1pt] {$u(z)$};
\draw[black!65,dotted] (4,.39)--(4,1.694) (5.4,.39)--(5.4,1.154);
\draw[accent!40,line width=4.6pt] (5.4,1.154)--(5.4,3.074);
\draw[accent!70] (5.31,1.154)--(5.49,1.154) (5.31,3.074)--(5.49,3.074);
\draw[accent,line width=2pt] (5.4,1.264)--(5.4,2.544);
\draw[accent,fill=white] (5.4,2.114) circle (2pt);
  \fill (4,1.694) circle(2pt) node[above left=1pt] {$z$};
  \node at (.75,1.8) {$DP$};
  \node[below] at (4,.42) {$x$};
  \node[below] at (5.4,.42) {$x'$};
  \draw[<->,black!65] (1.45,3.31)--(7.60,3.31) node[midway,fill=black!6] {$I$};
  \draw[black!25] (9.17,.18)--(9.17,3.53);
  \node[anchor=west,text=accent] at (9.45,3.15) {Vertical average};
  \node[anchor=west] at (9.45,2.46) {$M_y f(x',y+u(z)(x'-x))$};
  \node[anchor=west,text=accent] at (9.45,1.52) {Average along the line};
  \node[anchor=west] at (9.45,.83) {$B_r(M_y f)(z),\quad r=|I|$};
\end{tikzpicture}
\caption{At $x'$ the dark fiber of $DP$ lies in the pale interval centered at
$y+u(z)(x'-x)$ (open circle). Since $f$ is supported in $I\times\R$, only
$x'\in I$ contribute. Here $r=|I|<Dl_P$.}
\label{fig:witness6}
\end{figure}

A box $P$ has horizontal length $l_P$, vertical height $h_P$ and center
line of slope $t_P$. Dilations preserve its center and slope. We set
\[
 E_P=\{z\in P:|u(z)-t_P|\le C_a h_P/l_P\},
 \qquad d_G(P)=|E_P\cap G|/|P|.
\]
Here $C_a$ is sufficiently large. Sections~\ref{ht:subsets}
and~\ref{ht:powers} use the following observation.
If $D\ge1$, $z=(x,y)\in U\cap E_{DP}$ and $f$ is supported in
$\cD$, then for $r=\min(Dl_P,|I|)$,
\begin{equation}\label{ht:box6}
 \frac1{|DP|}\int_{DP}|f|
 \lesssim_{C_a} \frac r{Dl_P} B_r(M_y f)(z)\le \M f(z).
\end{equation}
Indeed, for $(x',y')\in DP\cap\cD$,
\[
 |x'-x|\le r,\qquad
 |y'-y-u(z)(x'-x)|\le Dh_P+|t_P-u(z)|Dl_P\le(1+C_a)Dh_P.
\]
Integration first in $y'$ and then in $x'$ proves \eqref{ht:box6}
(Figure~\ref{fig:witness6}), with $r/(Dl_P)$ from horizontal normalization.

The next selection is a version of the covering argument in \cite[Lemma 7]{BT}.
\begin{lemma}\label{ht:cover}
For measurable $u$ and $0<\tau<1$, the boxes with $d_G(P)>\tau$
admit an open cover of measure at most
$C_{C_a}\tau^{-1}\log(2/\tau)|G|$. This order is sharp.
\end{lemma}
\begin{proof}
We order a finite family by decreasing horizontal length, retaining
$P$ if the heights of previously selected boxes $Q$ with
$E_Q\cap E_P\ne\varnothing$ sum to at most $h_P/2$.
At a common point the slopes differ by at most $C_a(h_P/l_P+h_Q/l_Q)$.
The horizontal projection of $P$ lies in the triple of that of $Q$,
and over it the extended center lines differ by $O_{C_a}(h_P+h_Q)$.
For a rejected $P$, if some such $Q$ has $h_Q\ge h_P$, a fixed dilation
of $Q$ covers $P$. Otherwise a vertical interval of length $C h_P$
centered at any point of $P$ contains the corresponding fibers of
all these horizontally extended $Q$'s, of total length exceeding $h_P/2$. The vertical weak $(1,1)$ estimate applied to the sum of the
enlarged indicators bounds the area of the union by $C S$,
where $S=\sum_{\mathrm{kept}}|P|$.

For $N=\sum_{\mathrm{kept}}\ind_{E_P}$, each $k$-fold intersection indexed
in reverse order of selection by $P_1,\ldots,P_k$ has area at most
$l_{P_1}h_{P_k}$ by vertical slicing. Summing from $P_k$ back to
$P_1$ by the selection rule, we obtain $\int \binom{N}{k}\le2^{1-k}S$
and hence $\int (2^N-1)\le2S$. For $0<|G|<\infty$, Jensen's inequality implies
\[
 X:=\tau S/|G|\le |G|^{-1}\int_G N
          \le\log_2(1+2S/|G|).
\]
Hence $\tau 2^X\le 1+2X\lesssim2^{X/2}$ and
$S\lesssim\tau^{-1}\log(2/\tau)|G|$. Doubling each box preserves
the aperture and reduces the threshold to $\tau/4$. A countable
subcover by interiors and finite exhaustion now suffice.

For sharpness let $u=0$ and $G=[0,1]^2$. The rectangles
$[0,x]\times[0,y]$ with $x,y\ge1$, $xy<1/\tau$ have density $1/(xy)$.
Their upper right corners alone fill a region of area
$\tau^{-1}\log(1/\tau)-\tau^{-1}+1$.
\end{proof}

\section{Scalar packets and interval sums}\label{ht:scalar}
We begin with finite sums and use the Fourier convention $e^{-it\xi}$.
For $\chi\in C_c^\infty$ even and equal to one near zero, we set
\[
 \psi(s)=-i\pi\operatorname{sgn}(s)(\chi(s)-\chi(2s)),\qquad
 k_\ell(t)=\ell^{-1}\check\psi(t/\ell),\qquad
 A_\ell h(z)=\int k_\ell(t)h(S_tz)\dd t.
\]
Here and below lengths $\ell,w$ are dyadic. Let $P_w=p_0(wD_y)$ be a
smooth annular projection, split by sign of frequency. For $a\le |I|$
the operator to be estimated on each band is
\begin{equation}\label{ht:model}
 T_w f=\ind_U\sum_{w\le\ell\le a} e_{w,\ell}\, A_\ell P_w(\ind_\cD f),
 \qquad e_{w,\ell}(z)=\ind_{\{\ell\in J_w(z)\}},
\end{equation}
where the $J_w$ are arbitrary measurable intervals of lengths, possibly
empty. No spatial cutoff has yet been imposed on intermediate packets.

\subsection{Packet conventions}
We use \cite[Definition 1.13, Proposition
1.14, Lemmas 2.2--2.3]{HT} with $m=1$ and $W=w$. For $f,g$ supported in $\cD,U$, respectively,
the form of \eqref{ht:model} is an absolutely summable combination
of averages of limits of finite forms
\begin{equation}\label{ht:form}
 \Lambda_{\cS}(f,g)=\sum_{s\in\cS}v_s
   \langle e_{w,\ell_s}\, b_s(u)\Psi_s,g\rangle,\qquad
 v_s=|R_s|^{-1}\langle f,\Phi_s\rangle,
\end{equation}
with the first argument linear. The representation at each length
uses a common series index and angular grid. Multiplication by
$e_{w,\ell}$ replaces $g$ by $e_{w,\ell}g$ at that length, leaving
coefficients and lattices unchanged. The Bessel bounds still justify
exhaustion. Simultaneous dyadic dilation of space, $w$ and the lengths
accommodates any upper length bound. The finite tree estimates
require no restriction to a strip.

The box $R_s$ has center $z_s$, length $\ell_s$, height $w$, slope
$\theta_s$ and $d_s=w/\ell_s$. At each length there are boundedly many
labels per interval of size $d_s$, and per label one translated box lattice
with generators $(\ell_s,\theta_s\ell_s),(0,w)$. Both packets have uniformly
bounded Schwartz seminorms in the coordinates
\[
 X_s=(x-x_s)/\ell_s,\qquad Y_s=((y-y_s)-\theta_s(x-x_s))/w
\]
and frequency supports in $|\eta|\asymp 1/w$, $|\xi+\theta_s\eta|\le c_*/\ell_s$.
The selector is supported where $|u-\theta_s|\asymp d_s$ and has derivatives
of order $j$ bounded by $C_j d_s^{-j}$. Wave slopes and selector supports
belong, with a fixed proportional margin, to a common angular dyadic
interval $\Omega_s$ of length $C_\Omega d_s$ from one grid.
We use half-open intervals and omit zero terms. The slope
$\theta_s$ belongs to $\Omega_s$ since it is within $O(c_*d_s)$ of any
wave slope, less than the angular margin. We round length bounds $a$
down to the largest permitted dyadic length. These conventions include
the separation of constants in \cite{HT}. Negative frequencies follow by reflection.

Let $\Omega(t,l)$ denote the interval containing $t$ at angular length
$C_\Omega w/l$. A test tree of top $P$ has slope $t=t_P$, dyadic
length $l\le a$, height $w$, and $\ell_s\le l$, $z_s\in P$,
$t\in\Omega_s$ on its tiles. We write $\cT_{\mathrm{sep}}$ for the subcollection
where $|t-\theta_s|\ge c_1d_s$, with $c_*\ll c_1$ and $c_1$ below
the selector separation and angular margin constants. We define
\[
 {\mathrm{size}}=\sup_{\cT}\left(|P|^{-1}\sum_{s\in\cT_{\mathrm{sep}}}
                         |v_s|^2|R_s|\right)^{1/2}.
\]
We use the following facts, all independent of the interval selector.
\begin{itemize}
\item $\sup_s|v_s|\lesssim {\mathrm{size}}\lesssim\|f\|_\infty$
by \cite[(2.11)--(2.12)]{HT}.
\item If the size is at most $C_0\sigma$, removing trees of total top
area $\lesssim_{C_0}\sigma^{-2}\|f\|_2^2$ suffices to lower it to $\sigma$
by \cite[Lemma 2.3]{HT}.
\item For a fixed polynomial weight
$W_{P,n}=(1+X_P^2+Y_P^2)^n$ in normalized top coordinates,
\begin{equation}\label{ht:sep}
 \left\|W_{P,n}\sup_{J}
 \left|\sum_{\substack{s\in\cT_{\mathrm{sep}}\\\ell_s\in J}}c_s\Psi_s\right|
 \right\|_2
 \lesssim_n\left(\sum_{s\in\cT_{\mathrm{sep}}}|c_s|^2 |R_s|\right)^{1/2}
\end{equation}
by \cite[Lemma 2.2]{HT}. Here $J$ ranges over intervals. In sheared
horizontal frequency the separated waves lie in annuli of radius
$\asymp1/\ell_s$. A partition into a fixed number of lacunary sequences
reduces interval suprema to maximal smooth low-pass operators.
\end{itemize}

\subsection{Density and a tree with a moving interval}
Let $N_0>4$ be a sufficiently large integer. For $|g|\le\ind_E$ we set
\[
 D_E(s)=\sup_{\substack{\ell_s\le l\le a,\ l\ {\mathrm{dyadic}}\\
 t\in\Omega_s,\ z_s\in P}}
 \frac{1}{|P|}\int_{E\cap\{u\in\Omega(t,l)\}}
 (1+|X_P|+|Y_P|)^{-N_0}.
\]
Here $P$ has length $l$, height $w$ and slope $t$. Zero density makes
the term vanish. Constants may absorb the fixed upper bound for $D_E$.

\begin{lemma}\label{ht:tree}
On a test tree with $D_E(s)\le\delta$ and size at most $\sigma$,
\[
 |\Lambda_\cT(f,g)|\lesssim\sigma\delta |P|.
\]
\end{lemma}
\begin{proof}
We adapt \cite[Lemma 2.5]{HT} to the extra truncation. In coordinates
$X=x,Y=y-tx$ centered at the top, let $J$ range over maximal dyadic
intervals such that $3J$ contains no $x_s$ with $\ell_s\le h=|J|$.
The parent of $J$ supplies a tile $s_J$ with $\ell_{s_J}\le2h$
and $\dif(x_{s_J},J)\lesssim h$.
For $\ell_s\le C_0h$, density at $R_s$ and Schwartz decay bound the
contribution over $J\times\R$ by the sum of
\[
 C_N\sigma\delta |R_s|(1+\dif(x_s,J)/\ell_s)^{-N}.
\]
For $\ell_s\le h$ the distance is at least $h$, so the lattice sum
at each length is $O(\sigma\delta h w(\ell_s/h)^{N-1})$. Only boundedly
many lengths remain up to $C_0h$, each contributing $O_{C_0}(\sigma\delta hw)$.
By the parent condition, intervals with $h\le l_P$ have total length
$O(l_P)$. For $h>l_P$ there are $O(1)$ intervals per length and the
sum converges geometrically for $N>3$.

For the longer packets let $l'\asymp h$ be dyadic and large enough
to span $J$ and $x_{s_J}$, with $2h\le l'<C_0h$ for $C_0$ large.
On $Q_{J,k}=J\times[(k-1/2)w,(k+1/2)w]$, angular nesting confines
the long sum paired with $g$ to $Q_{J,k}\cap E\cap\{u\in\Omega(t,l')\}$.
Testing $D_E(s_J)$ at slope $t$ and length $l'$ bounds the measure
$\mu_{J,k}$ of this set by $C\delta(1+|k|)^{N_0} hw$.
We retain this restriction throughout the comparison.

Let $d=|u-t|$. Nonseparated selectors require $d\asymp d_s$, allowing
only boundedly many lengths. For separated tiles we replace $b_s(u)$
by $\ind_{\{d_s\ge d\}}b_s(t)$, retaining $e_{w,\ell_s}$. The error
is $O(d/d_s)$ for $d_s\ge d$, vanishes for $d_s\ll d$ and is $O(1)$
at the boundedly many lengths with $d_s<d\lesssim d_s$. At $d=0$ the
replacement is exact. Lattice summation and transverse decay bound
the errors and the nonseparated sum by $C_N\sigma(1+|k|)^{-N}$.
The remaining lengths lie in $J_w(z)\cap(C_0h,w/d]$, with $w/0=\infty$.

Let $m_{J,k}$ be the supremum of the modulus of the separated sum
with coefficients $v_s b_s(t)$ over the cell and all \emph{fixed}
intervals in $(C_0h,\infty)$. This includes each pointwise choice.
For fixed intervals the sheared frequencies are bounded by $C/h,C/w$,
even after multiplication by $W_{P,n}$. Decomposing the smooth
reproducing kernel into dilates of an $h\times w$ box bounds the
weighted cell supremum by a constant times the infimum on the cell
of the strong maximal function of the weighted maximal interval sum. For $4n\ge 2N_0+4$, disjointness, \eqref{ht:sep} and the $L^2$
strong maximal theorem imply
\[
 \sum_{J,k}m_{J,k}^2 (1+|k|)^{2N_0+4}hw\lesssim \sigma^2 |P|.
\]
Only cells with long packets occur. Since $\sum_J h\lesssim l_P$
over these intervals, Cauchy--Schwarz yields
\[
 \sum_{J,k} m_{J,k}\mu_{J,k}
 \lesssim\delta\,\sigma|P|^{1/2}
 \Big(\sum_{J,k}(1+|k|)^{-4}hw\Big)^{1/2}
 \lesssim\sigma\delta |P|.
\]
The pointwise error has the same summable bound. Only fixed interval
sums were used for frequency reproduction.
\end{proof}

\section{Selection by spatial annuli}\label{ht:annuli}
\begin{lemma}\label{ht:select}
The tiles with $D_E(s)>\delta$ can be partitioned into groups indexed by
$K=1,2,4,\ldots$ and tops $P$ of height $w$. For each fixed $K$ there are
disjoint sets
\begin{equation}\label{ht:wit}
 V_P\subset E\cap KP\cap\{|u-t_P|\le C_\Omega w/l_P\},\qquad
 |V_P|\gtrsim \delta K^{N_0-1}|P|.
\end{equation}
Assigned tiles satisfy $\ell_s\le l_P$, $t_P\in\Omega_s$ and
$z_s\in C K P$. The whole selection partitions into ordinary test trees
of total top area $\lesssim\delta^{-1}|E|$.
\end{lemma}
\begin{proof}
For each tile let $P'$ be an admissible box in the definition of
$D_E(s)$ with weighted average greater than $\delta$. For some dyadic $K$,
\[
 |E\cap KP'\cap\{u\in\Omega(t_{P'},l_{P'})\}|
 \ge c\delta K^{N_0-1}|P'|.
\]
Otherwise summation over successive annuli would bound the integral by
$C c\delta |P'|\sum_K K^{-1}$. For fixed $K$ we consider boxes in
decreasing order of length, assigning $P'$ to an earlier selected box
$P$ if both their $K$-dilates and their angular intervals intersect.
Otherwise we select $P'$ itself. The sets $V_P$ on the left above
are pairwise disjoint for selected boxes. For each assigned tile,
angular nesting implies $t_P\in\Omega_s$ and $|t_{P'}-t_P|\lesssim w/l_{P'}$.
Since the dilates meet, $z_s\in C K P$. A partition into $O(K^2)$
translates of $P$ produces test trees of total top area at most
\[
 C\sum_K K^2 \delta^{-1} K^{1-N_0}|E|
 \lesssim\delta^{-1}|E|.
\]
No disjointness across different $K$ is needed.
\end{proof}

\begin{corollary}\label{ht:weak}
If $D_E(s)\le\gamma$ on an arbitrary subcollection and $|g|\le\ind_E$,
then
\begin{equation}\label{ht:weakbound}
 |\Lambda(f,g)|\lesssim\gamma^{1/2}\|f\|_2 |E|^{1/2}.
\end{equation}
\end{corollary}
\begin{proof}
For dyadic $h$ in decreasing order we remove tiles of density
$>h$ by Lemma~\ref{ht:select}, then use size selection to reduce the
size to at most $\sigma_h=\sqrt h\,\|f\|_2/\sqrt{|E|}$. At the start
of this step the bounds are $\min(\gamma,2h)$ and $\sqrt2\sigma_h$.
Both removals together have total top area $O(|E|/h)$.
After division by $\|f\|_2 |E|^{1/2}$, Lemma~\ref{ht:tree} bounds the sum by
\[
 C\sum_{h\in2^\Z}\min(\gamma,2h)h^{-1/2}\lesssim\sqrt\gamma.
\]
For a finite family the remainder has zero form. This is the scalar
summation in \cite[(2.27)]{HT} with the annular area bound retained.
\end{proof}

\section{Local moments of adjoint trees}\label{ht:moments}
For tiles with $\delta<D_E(s)\le2\delta$ assigned to $P$ at dilation
$K$, we write
\[
 Z_P=\sum_{s\mapsto P}a_s\Phi_s,\qquad
 a_s=|R_s|^{-1}\langle g,e_{w,\ell_s} b_s(u)\Psi_s\rangle.
\]
The individual density test bounds each $|a_s|$ by $C\delta$.
The point of the next lemma is that the moment bound is independent
of the number of lengths in $Z_P$.
Let $D_j=C_1 K 2^j$ for $j\ge0$, with $C_1$ a large fixed constant,
$B_0=D_0P$, and $B_j=D_jP\setminus D_{j-1}P$ for $j>0$.

\begin{lemma}\label{ht:mom}
For every $2\le b<\infty$ and fixed $N$,
\begin{equation}\label{ht:moment}
 \left(\frac1{|D_jP|}\int_{B_j}|Z_P|^b\right)^{1/b}
 \lesssim_N b\delta\,2^{-Nj}.
\end{equation}
\end{lemma}
\begin{proof}
In coordinates $(X,Y)=(x,y-t_Px)$ let $W=W_{KP,n}$, $2n\ge N$.
We write $\Phi_s(X,Y)$ for $\Phi_s(X,Y+t_PX)$, and similarly for
the weights. For any horizontal interval $J$ of dyadic length $h\le l_P$
and any height $Y_0$, we claim
\begin{equation}\label{ht:short}
 \int_J\left|\sum_{\ell_s\le h,\ s\mapsto P}
 a_s(W\Phi_s)(X,Y_0)\right|\dd X\lesssim_n\delta h.
\end{equation}
Let $\kappa_w=w^{-1}\kappa(\cdot/w)$ be a real even Schwartz kernel
reproducing $|\eta|\le C/w$, hence each $W\Phi_s$ since polynomial
multiplication preserves Fourier support. We group the centers by
the half-open boxes $Q_{ij}=(J+ih)\times(Y_0+jw+[-w/2,w/2))$.
Within one group let $V=W_{Q_{ij},3}$, $\Xi_s=VW\Phi_s$ and, for
$|\varphi|\le1$,
\[
 h_0(X,Y)=\ind_J(X)\varphi(X)\kappa_w(Y-Y_0)/V(X,Y).
\]
Schwartz decay implies $\|h_0\|_\infty\lesssim w^{-1}(1+|i|+|j|)^{-6}$.
The factor $V$ cancels in the pairing, and the real even kernel
reproduces the conjugate of $W\Phi_s$ at height $Y_0$. With both
sums over this group we obtain
\[
 \int_J \varphi(X)\overline{\sum_s a_s(W\Phi_s)(X,Y_0)}\,\dd X
 =\sum_s\overline{a_s}\langle h_0,\Xi_s\rangle.
\]
Since the first argument is linear, $\overline{a_s}$ contains
$\langle e_{w,\ell_s} b_s(u)\Psi_s,g\rangle$. Thus the right side is
\eqref{ht:form} with $f,\Phi_s$ replaced by $h_0,\Xi_s$.
Since $z_s\in Q_{ij}\cap CKP$, $\ell_s\le h$ and $|t_P-\theta_s|\ell_s\lesssim w$,
both polynomials have uniformly bounded coefficients in packet coordinates,
so the $\Xi_s$ satisfy the same packet conditions.
On a separated subtree of top $R$ let
$c_s=\langle h_0,\Xi_s\rangle/|R_s|$ and $B=\sum_s|c_s|^2|R_s|$.
By weighted separated synthesis,
\[
 B\le\|h_0\|_\infty\|W_{R,1}^{-1}\|_2
       \left\|W_{R,1}\sum_s c_s\Xi_s\right\|_2
 \lesssim_n\|h_0\|_\infty\sqrt{|R|B}.
\]
Hence the size is $O_n(\|h_0\|_\infty)$ without restricting $h_0$ to a strip.
Lemma~\ref{ht:tree} for the tree of top $Q_{ij}$ and slope
$t_P$ bounds the pairing by $C_n\delta hw\|h_0\|_\infty$.
Summation in $i,j$ followed by duality proves \eqref{ht:short}.

At fixed $Y$, $\partial_X X_s=1/\ell_s$ and
$|\partial_X Y_s|=|t_P-\theta_s|/w\lesssim1/\ell_s$.
Since $t_P\in\Omega_s$, only boundedly many labels occur at length $\ell$.
For each label the differentiated Schwartz envelopes, including the
polynomial weight, sum over the lattice to $O_n(1/\ell)$. As
$|a_s|\lesssim\delta$, the longer sum oscillates on $J$ by at most
$C_n\delta\sum_{\ell>h}h/\ell\lesssim_n\delta$.
We subtract the value of the longer sum at the midpoint of $J$ and
apply \eqref{ht:short} to the shorter sum. The dyadic BMO norm of
$WZ_P$ is therefore at most $C_n\delta$ on
any interval of length $l_P$ with its own bisections. At $h=l_P$,
\eqref{ht:short} also controls the mean. By John--Nirenberg the
$L^b$ average on each such interval is at most $C_n b\delta$.
These intervals cover the horizontal projection of $D_jP$ with total
length $O(D_j l_P)$. Integration in $Y$ and the bound
$W\gtrsim_n 2^{2nj}$ on $B_j$ prove \eqref{ht:moment}.
\end{proof}

\section{A common density estimate}\label{ht:subsets}
We assume \eqref{ht:composed} for $1<q\le2$. Let
$F\subset H'\subset H\subset\cD$ and $E\subset G'\subset G\subset U$
have finite positive measure and satisfy
\begin{equation}\label{ht:good}
 \M\ind_H\le\lambda\ \text{on }G',\qquad
 d_G(Q)\le\tau\ \text{if }Q\cap H'\ne\varnothing,\qquad 0<\lambda,\tau\le1.
\end{equation}
Either condition is automatic at parameter one. We write $\Lambda_\delta$ for
the terms of \eqref{ht:form} with $\delta<D_E(s)\le2\delta$.

\begin{lemma}\label{ht:master}
Let $b\ge2$, $r_b=1-1/b$,
$Y=(A/\lambda)^q|F|/|E|$ and
$\mathcal K_b(Y)=Y^{-1/2}\min(1,Y^{r_b/q})$.
For $|f|\le\ind_F$, $|g|\le\ind_E$ and $M>0$,
\begin{equation}\label{ht:masterineq}
 \frac{|\Lambda_\delta(f,g)|}{\sqrt{|F||E|}}
 \lesssim_{M,q}\min\left\{\sqrt\delta,\
 b(1+\delta/\tau)^{-M} A^{q/2}\lambda^{r_b-q/2} \mathcal K_b(Y)\right\}.
\end{equation}
In particular $\mathcal K_b(Y)\le Y^{\beta-1/2}$ for $0\le q\beta\le r_b$.
\end{lemma}
\begin{proof}
The first bound follows from \eqref{ht:weakbound}. For fixed $K,j$
in Lemma~\ref{ht:mom} let $a_P=|F\cap D_jP|/|D_jP|$ and
$d=\delta K^{N_0-1}$. By \eqref{ht:wit}, $V_P\subset U\cap E_{D_jP}$,
so \eqref{ht:box6} implies $a_P\lesssim\M\ind_F(z)\le\lambda$
for $z\in V_P$. By disjointness at fixed $K$ and \eqref{ht:wit},
\[
 d\sum_P |P|a_P^{r_b}
 \lesssim\int_E(\M\ind_F)^{r_b}
 \lesssim_q |E|\lambda^{r_b}\min(1,Y^{r_b/q}).
\]
On $E$, $\M\ind_F\le\lambda$, while \eqref{ht:composed} bounds its
decreasing rearrangement by $C_q A(|F|/t)^{1/q}$. Integration of the
$r_b$-th power up to $|E|$ introduces a factor
$(1-r_b/q)^{-1}\le q/(q-1)$.
When $a_P>0$, $D_jP$ meets $H'$, so \eqref{ht:good} and
$V_P\subset G\cap E_{D_jP}$ for $C_a\ge C_\Omega$ imply
$\tau\gtrsim d/D_j^2\gtrsim\delta 2^{-2j}$.
By H\"older and \eqref{ht:moment} the contribution is at most
$C_N b\delta 2^{-Nj}D_j^2\sum_P |P|a_P^{r_b}$.
Summing $K^{3-N_0}2^{-(N-2)j}$ over $2^{2j}\gtrsim\delta/\tau$
with $N>2+2M$ proves the second bound.
\end{proof}

\section{Common major subsets and summation}\label{ht:summation}
For $1<q<2$ and $q<p<\infty$ we can remove at most half of one of $H,G$,
leaving the other unchanged, so that simultaneously for all $w$ and
all choices in \eqref{ht:model},
\begin{equation}\label{ht:major}
 \|\ind_{G'}T_w\ind_{H'}\|_{2\to2}
 \lesssim_{p,q} A (|G|/|H|)^{1/2-1/p}.
\end{equation}
We choose $b$ with $r_b>\max(q/2,q/p)$ and set $\alpha=r_b/q-1/2$.
Since $0<\alpha<1/2$, $\mathcal K_b$ decays on both sides of $Y=1$,
with $\mathcal K_b(Y)\le 2^{-\alpha|\log_2 Y|}$. For $0<\theta<1$ we
take the geometric mean in \eqref{ht:masterineq} with weight $\theta$
on $\sqrt\delta$. Summing below and above $\tau$ with
$M(1-\theta)>\theta/2$, we obtain
\[
 \frac{|\Lambda(f,g)|}{\sqrt{|F||E|}}
 \lesssim_{b,q,\theta}
 \tau^{\theta/2}(A^{q/2}\lambda^{r_b-q/2})^{1-\theta}
 2^{-\alpha(1-\theta)|\log_2 Y|}.
\]
The last factor is maximal at $|F|/|E|=(\lambda/A)^q$.
If the measure factor in \eqref{ht:major} is at least one,
$\lambda=\tau=1$ suffices without deletion. Two cases remain.
\begin{itemize}
\item For $p<2$ let $\rho=|H|/|G|<1$, $\tau=1$. We remove from $G$
the set where $\M\ind_H>\lambda=\min(1,C_q A\rho^{1/q})$, of measure
at most $|G|/2$ by \eqref{ht:composed}. For $\theta$ small enough that
$(1-\theta)\alpha>1/p-1/2$, the prefactor is
$O_{p,q}(A^{r_b(1-\theta)}\rho^{\alpha(1-\theta)})$.
\item For $p>2$ let $\sigma=|G|/|H|<1$, $\lambda=1$ and
$\tau=\min(1,C_0\sigma\log(2/\sigma))$. If $\tau<1$ we remove from
$H$ the cover of Lemma~\ref{ht:cover}, of measure at most
$C|H|/C_0\le |H|/2$ since $\tau\ge\sigma$ and $C_0$ is large.
Taking $\theta/2>1/2-1/p$ absorbs the logarithm.
\end{itemize}

After summing the representation for restricted functions, we decompose
arbitrary $f,g$ supported on $H',G'$ into disjoint levels
$f=\sum_i2^i f_i$, $|f_i|\le\ind_{F_i}$, $F_i=\{2^{i-1}<|f|\le2^i\}$,
and similarly for $g$. Within each group $2^k\le|F_i|<2^{k+1}$,
geometric summation yields
\[
 \sum_{i\in k}2^i\sqrt{|F_i|}\lesssim
 U_k:=\left(\sum_{i\in k}4^i |F_i|\right)^{1/2},
 \qquad \sum_k U_k^2\le4\|f\|_2^2.
\]
Let $V_l$ denote the analogous quantities for $g$. With
$s=q\log_2(A/\lambda)$ one has $|\log_2Y-(k-l+s)|\le1$.
Hence the last factor is $O(2^{-\alpha(1-\theta)|k-l+s|})$,
summable in $k-l$ uniformly in $s$. Young's inequality and density prove
\eqref{ht:major}.

For $|\vf|_{\ell^2}\le\ind_H$, $|\vg|_{\ell^2}\le\ind_G$,
\eqref{ht:major} and Cauchy--Schwarz over coordinates bound the pairing
on $H',G'$ by $C_{p,q}A|H|^{1/p}|G|^{1/p'}$. Iteration on the single
remaining pair reduces this bound by a factor at most
$2^{-\min(1/p,1/p')}$ per step. For finite families and scales,
elementary $L^2$ bounds control the remainder after $j$ steps by
$C_{\mathrm{fin}}2^{-j/2}\sqrt{|H||G|}$. To interpolate we choose
$q<p_0<p<p_1$ and decompose both vector norms into amplitude levels
grouped by measures $2^k,2^l$ as above. Relative to
$A|F|^{1/p}|E|^{1/p'}$, the better of the two bounds at $p_0,p_1$
gains a factor $O(2^{-c|k-l|})$ with
$c=\min(1/p_0-1/p,1/p-1/p_1)>0$. Geometric summation within each
group now uses the powers $p,p'$ in place of $2$. By Young's
inequality and H\"older,
\begin{equation}\label{ht:vector}
 \|(T_w f_w)_w\|_{L^p(\ell^2)}
 \lesssim_{p,q} A\|(f_w)_w\|_{L^p(\ell^2)},\qquad q<p<\infty.
\end{equation}
As in \cite[Theorem 2.27]{D}, the deletion precedes the amplitude
decomposition and is common to every frequency.

\section{From bands to hard truncations}\label{ht:hard}
\subsection{Local analysis}
Let $0<a\le |I|$ and $0<r(x)<a$, initially with finitely many values.
For $\mathcal H=\ind_\cD H^u_{r(x),a}\ind_\cD$ with this common cutoff,
we claim the diagonal estimate
\begin{equation}\label{ht:diag}
 \|(\ind_U \mathcal H P_w f_w)_w\|_{L^p(\ell^2)}
 \lesssim_{p,q} A\|(f_w)_w\|_{L^p(\ell^2)}.
\end{equation}
For $r<a$ the difference between
$\ind_{\{r<|t|<a\}}/t$ and $\sum_{r\le\ell\le a} k_\ell(t)$ is bounded by
\[
 C(\kappa_r(t)+\kappa_a(t)),\qquad
 \kappa_d(t)=d^{-1}(1+|t|/d)^{-2}.
\]
Away from zero the full sum is $1/t$. For $r<|t|<a$ the omitted
small and large scales contribute at most $Cr/|t|^2$ and $C/a$,
respectively. The retained sum is $O(1/r)$ inside $r$ and $O(a/|t|^2)$
outside $a$, even for comparable endpoints.
Only $|t|\le|I|$ contributes. With $F_w=P_w\ind_\cD f_w$, Minkowski's
inequality and vertical substitution bound the $L^p_y(\ell^2)$ norm
of the error at each $x$ by
\[
 C_p\int(\kappa_{r(x)}(t)+\kappa_a(t))
    \|(F_w)_w(x-t,\cdot)\|_{L^p_y(\ell^2)}\dd t
 \lesssim_p M_x\big(\|(F_w)_w\|_{L^p_y(\ell^2)}\big)(x).
\]
The horizontal maximal inequality and the vector-valued vertical maximal
inequality for the projections control this error on the whole strip.

For $\ell<w$ we replace $u$ by zero. Differentiating the vertical
kernel bounds the pointwise error by
\[
 C\int |k_\ell(t)|\frac{|t|}{w}(1+|t|/w)^2
 M_y(\ind_\cD f_w)(x-t,y)\dd t
 \lesssim (\ell/w) M_x M_y(\ind_\cD f_w)(x,y).
\]
These bounds sum geometrically. The horizontal sum telescopes to a
difference of two smooth low-pass projections of $H_xP_w\ind_\cD f_w$, where
$H_x$ is the horizontal Hilbert transform. Even for moving endpoints
its modulus is bounded by $C M_x(H_xP_w\ind_\cD f_w)$. These terms are controlled
by the vector-valued Hardy--Littlewood and Hilbert transform inequalities. The remaining lengths form \eqref{ht:model}, so \eqref{ht:vector}
proves \eqref{ht:diag}.

\subsection{The commutator and the testing region}
Let $P_w$ be real with $\sum P_w^2=1$ off zero frequency and $Q_w$
a smooth enlargement equal to one on its frequency support.
For signs $\varepsilon_w$ and finite index sets let
$P_\varepsilon=\sum_w\varepsilon_w P_w$. Its one-dimensional multiplier
seminorms are bounded uniformly. On each fiber let
$C_t h(x,y)=h(x,y-tu(x,y))$. By \cite[Lemma 1.7 and (1.14)]{HT},
\[
 \|[P_\varepsilon,C_t]\|_{2\to2}\lesssim B|t|,\qquad |t|\le |I|.
\]
Differentiation of $C_s P_\varepsilon C_s^{-1}$ produces
$C_s[b_s,P_\varepsilon]\partial_y C_s^{-1}$, where
$b_s=-u(x,\cdot)\circ(\mathrm{id}-su(x,\cdot))^{-1}$ has Lipschitz
constant at most $B/(1-B|s|)$. Integration and approximation on
each fiber yield the stated bound. A change of variables and the
multiplier theorem imply uniform $L^d$ bounds for $1<d<\infty$.
Interpolation then bounds the $L^p$ norm by $C_p(B|t|)^{\alpha_p}$
for some $\alpha_p>0$. Since the cutoff depends only on $x$, all
other factors commute with $P_\varepsilon$. Integrating against
$\dd t/|t|$, we obtain $\|[P_\varepsilon,\mathcal H]\|_{p\to p}\lesssim_p1$.
Consequently
\begin{equation}\label{ht:random}
 \sum_w P_w^2\mathcal H-\sum_w P_w\mathcal H P_w
 =\E_\varepsilon P_\varepsilon[P_\varepsilon,\mathcal H]
\end{equation}
is bounded on $L^p$ uniformly in finite sums.

Let $V\subset U$ be the testing set. We allow $U=V=\cD$ and otherwise
require $V$ and $\cD\setminus U$ to be separated on each vertical
fiber by at least $d_*\gtrsim a$. Testing the diagonal in
\eqref{ht:random} against $g$ supported in $V$, we use $P_wQ_w=P_w$
to pair $(\mathcal H P_w Q_wf)_w$ with $(P_wg)_w$.
The errors and short scales satisfy \eqref{ht:diag} on the whole
strip, while \eqref{ht:vector} controls the remaining lengths on $U$.
The two Littlewood--Paley inequalities then bound both pairings.

On $\cD\setminus U$ the remaining terms have $w\le\ell\le a$.
Each is uniformly bounded on $L^p$ by \eqref{flow} and
$\|k_\ell\|_1\lesssim1$, since only $|t|\le|I|$ contributes.
Integration of the kernel of $P_w$ beyond the gap shows that
$\|\ind_{\cD\setminus U}P_wg\|_{p'}\lesssim (w/d_*)\|g\|_{p'}$.
The total operator norm is therefore bounded by a constant times
$\sum_{w\le a}(1+\log(a/w))w/d_*\lesssim1$.
For a fixed positive minimum cutoff, \eqref{flow} bounds $\mathcal H$
with a cutoff-dependent constant, so $\sum_w P_w^2\mathcal H f$
converges to $\mathcal H f$ in $L^p$. This proves
\begin{equation}\label{ht:local}
 \|\ind_V \mathcal H f\|_p\lesssim_{p,q} A\|f\|_p.
\end{equation}
We never commute $\ind_U$ or $\ind_V$ through a projection.

\subsection{Globalization}
For graphs with $|u|\le1$ we partition the horizontal line into
intervals of length $a=R/100$ and use their concentric triples as $I$.
The triples have bounded overlap and contain all abscissas needed
for the shorter transforms. The tail is bounded by $200 M_R^u f$
for every inner cutoff. We apply \eqref{ht:local} with $U=V=\cD$,
allowing an empty short transform. For any finite list of inner
radii a measurable choice of maximizer at each $x$ realizes the
maximum of the $L_y^p$ norms.

It suffices to exhaust the rational radii. With
$F_p(x)=\|f(x,\cdot)\|_{L^p_y}$ we have
\[
 \int_{-R}^R\|f(S_t(x,\cdot))\|_{L_y^p}\dd t
 \le\int_{-R}^R(1-B|t|)^{-1/p}F_p(x-t)\dd t<\infty
\]
for almost every $x$ by Young's inequality, which implies continuity
in the fiber norm for positive inner radii.

For general finite slopes we truncate $u$ to $u_n\in[-n,n]$, $n\ge1$,
preserving the vertical bound. On $|u|\le n$ the two maximal operators
agree. Elsewhere $M_R^{u_n}$ coincides pointwise with one of the
two constant-slope operators for $\pm n$, uniformly bounded by slicing.
Hence \eqref{ht:rw} holds with $C_q A$. The field $u_n(x,nY)/n$
is bounded by one with the same vertical bound. The change $y=nY$
preserves horizontal times and scales both sides of \eqref{ht:mixed}
by $n^{-1/p}$. Applying the bounded-slope result and restricting to
$|u|\le n$, we recover \eqref{ht:mixed} by monotone convergence,
also through the supremum.

For unit fields we partition directions into eight sectors and rotate
each central axis to the horizontal. On the enlarged sector of
half-angle $\pi/4$, $u=v_2/v_1$ satisfies $|u|\le1$ and has Lipschitz
constant at most $CL$, $L=\Lip(v)$. We extend $u$ with this bound
and truncate to $[-1,1]$. For $a=cR$ with $c$ sufficiently small
we use the same horizontal triples. Let $V,U$ be the parts of the
strip where $v$ lies within $\pi/8,\pi/4$ of the axis, respectively.
The fiber gap is at least $c_0/L$ for $L>0$. On $U$ a graph average
of horizontal radius $h\le3a$ equals the original average of radius
$h/v_1(z)\le3\sqrt2a$, so the given field supplies the local hypothesis.
On $V$ the change from arclength to horizontal time multiplies both
endpoints by $v_1\in[1/\sqrt2,1]$. Returning to fixed endpoints in the
short transform incurs an error at most $C M_R^v f$. The tail is
bounded by $2c^{-1} A_R^v|f|$ by Section~\ref{critrad}.
Summation proves \eqref{ht:unit}. Constant fields follow from the
one-dimensional theorem, completing the proof of Theorem~\ref{ht:main}.
For fixed outer radius, smooth approximation as in Section~\ref{ht:global}
proves $L^p$ convergence in both cases as the inner radius tends to zero.

\section{Transferring a logarithmic band estimate}\label{ht:endpoint}
We now fix both truncation radii. Let $U=V=\cD$, $|u|\le1$,
$0<a\le|I|$ and $B|I|\le1/10$. We use a bounded family of smooth annular
cutoffs containing the real square partition and the enlargements of
Section~\ref{ht:hard}. We assume that for some $m>1$, all such $P_w$
and all $0<r<a$ satisfy
\begin{equation}\label{ht:log}
 |\langle H^u_{r,a}P_w f,g\rangle|
 \le C_m J^{-m}\sqrt{|F||E|},\qquad J=1+|\log(|E|/|F|)|,
\end{equation}
for $|f|\le\ind_F$, $|g|\le\ind_E$ and $F,E\subset\cD$ of finite
positive measure.

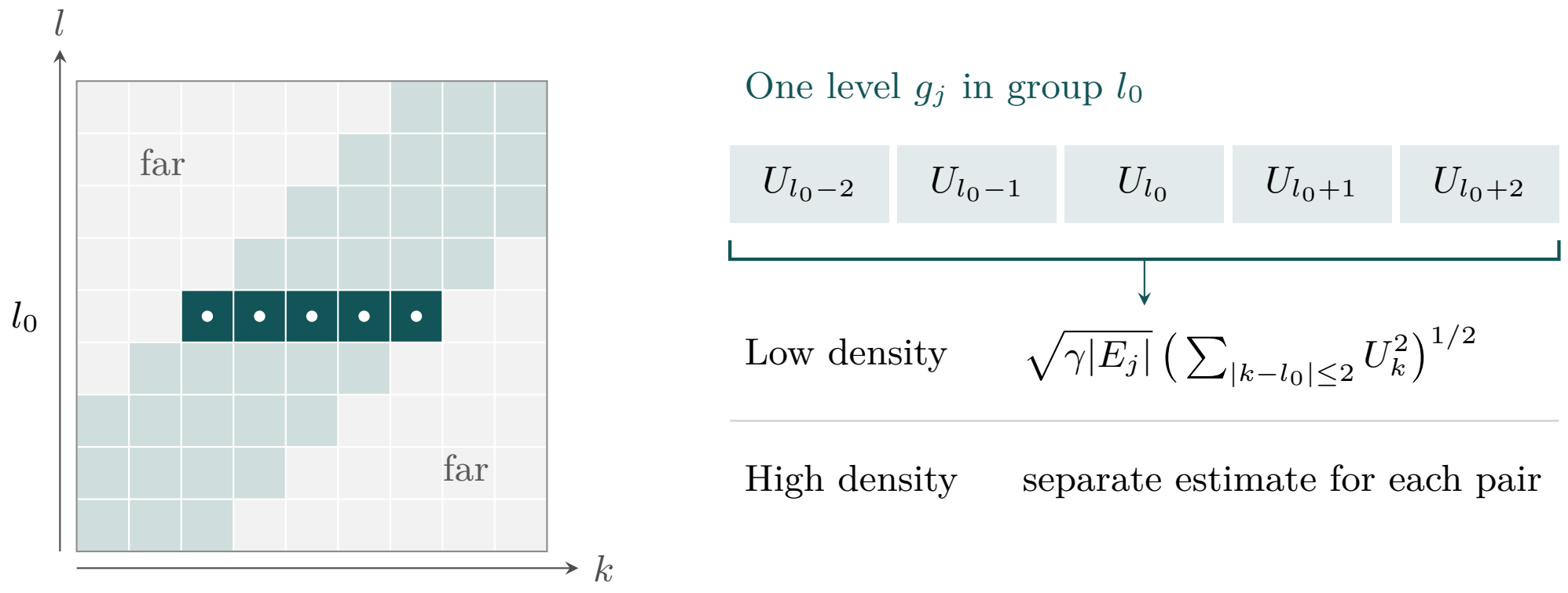
\begin{figure}[htbp]
\centering
\begin{tikzpicture}[font=\small,x=1cm,y=1cm,>=stealth]
\begin{scope}[x=.44cm,y=.44cm]
 \fill[black!5] (0,0) rectangle (9,9);
 \foreach \j in {0,...,8}{
  \pgfmathtruncatemacro{\lo}{max(0,\j-2)}
  \pgfmathtruncatemacro{\hi}{min(8,\j+2)}
  \fill[accent!20] (\lo,\j) rectangle (\hi+1,\j+1);
 }
 \fill[accent] (2,4) rectangle (7,5);
 \draw[step=1,white,thin] (0,0) grid (9,9);
 \draw[black!45] (0,0) rectangle (9,9);
 \draw[->,black!70] (0,-.32)--(9.6,-.32) node[right] {$k$};
 \draw[->,black!70] (-.32,0)--(-.32,9.6) node[above] {$l$};
 \node[left] at (-.42,4.5) {$l_0$};
 \foreach \i in {0,...,4}{\fill[white] (2.5+\i,4.5) circle (1.35pt);}
 \node[text=black!65] at (1.65,7.45) {far};
 \node[text=black!65] at (7.45,1.6) {far};
\end{scope}
\begin{scope}[shift={(5.5,0)}]
 \node[anchor=west,text=accent] at (0,3.89) {One level $g_j$ in group $l_0$};
 \foreach \t/\lab in {0/{l_0-2},1/{l_0-1},2/{l_0},3/{l_0+1},4/{l_0+2}}{
  \fill[accent!12] ({1.41*\t},2.77) rectangle ++(1.34,.65);
  \node at ({1.41*\t+.67},3.095) {$U_{\lab}$};
 }
 \draw[accent,thick] (0,2.62)--(0,2.46)--(6.98,2.46)--(6.98,2.62);
 \draw[accent,->] (3.49,2.46)--(3.49,2.07);
 \node[anchor=west] at (0,1.65) {Low density};
 \node[anchor=west] at (2.34,1.65) {$\sqrt{\gamma |E_j|}\,\big(\sum_{|k-l_0|\le 2}U_k^2\big)^{1/2}$};
 \draw[black!20] (0,1.1)--(6.98,1.1);
 \node[anchor=west] at (0,.59) {High density};
 \node[anchor=west] at (2.34,.59) {separate estimate for each pair};
\end{scope}
\end{tikzpicture}
\caption{The shaded band is $|k-l|\le n$ for $n=2$. With $j$ fixed in group $l_0$,
the five highlighted groups share the test $D_{E_j}\le\gamma$. At low
density their disjoint supports lead to the square sum in \eqref{ht:low}.
Far pairs use the full single-band estimate.}
\label{fig:diagonal}
\end{figure}

\begin{theorem}\label{ht:endpointth}
Under \eqref{ht:log}, for $2\le p<4m-2$ and every common fixed pair
$0<r<a$ we have, with $\mathcal H=\ind_\cD H^u_{r,a}\ind_\cD$,
\[
 \|(\mathcal H P_w f_w)_w\|_{L^p(\ell^2)}\le C\|(f_w)_w\|_{L^p(\ell^2)},
 \qquad \|\mathcal Hf\|_p\le C\|f\|_p.
\]
Here $C$ depends only on $p,m$, the cutoff family and $C_m$.
No subquadratic restricted weak estimate is assumed.
\end{theorem}
\begin{proof}
The difference between the physical band and \eqref{ht:model} with
$J_w=[r,a]$ is bounded on $L^s$, $1<s<\infty$, by the common integrable
kernel, vertical substitution and the short-scale bounds of
Section~\ref{ht:hard}. After normalization, testing at $s=3/2$ for $|F|\le|E|$
and $s=4$ otherwise gains a power of the smaller measure ratio.
Hence \eqref{ht:log} holds for the complete model. For either operator,
grouping amplitudes as in Section~\ref{ht:summation} produces the
summable matrix $O_m((1+|k-l|)^{-m})$. At $p=2$ the scalar bound
suffices by squaring and summing, followed by \eqref{ht:random}.

For $p>2$ we prove \eqref{ht:major} with $A=1$ and constants as in
the theorem for complete models $J_w(z)=[r,a]$. The deleted sets are
common to all $w$ and all fixed pairs of radii. The interval must
still be independent of $z$. By the scalar estimate we need only consider
small $\sigma=|G|/|H|$. We set $G'=G$, $\lambda=1$ and remove from $H$
the cover at $\tau=C_0\sigma\log(2/\sigma)$ as in Section~\ref{ht:summation}.
Applying Corollary~\ref{weak} after the vertical maximal function, we
obtain for every $h\in L^2$
\begin{equation}\label{ht:weakinput}
 \|\M h\|_{2,\infty}\lesssim\|M_yh\|_2\lesssim \|h\|_2.
\end{equation}
The limiting gain $(m-1)/(2m-1)$ exceeds $1/2-1/p$ precisely when
$p<4m-2$. We can therefore choose $\epsilon>0$ small enough that
\[
 c=\frac{m-1}{2m-1+\epsilon}>\frac12-\frac1p,\qquad
 n=\lceil\tau^{-1/(2m-1+\epsilon)}\rceil,\qquad \gamma=n^{1-2m}.
\]
Then $n\ge2$ and $\tau/\gamma\lesssim_{m,\epsilon}n^{-\epsilon}$.
For finite amplitude decompositions on $H',G$ let $U_k,V_l$ be as
in Section~\ref{ht:summation}. For $|k-l|>n$, \eqref{ht:log} for
the complete model and Young's inequality bound the contribution by
$C_m n^{1-m}\|f\|_2\|g\|_2$.

For the near-diagonal pairs $|k-l|\le n$ we work in one finite packet form.
At each level $|g_j|\le\ind_{E_j}$ in group $l$, the partition into
$D_{E_j}(s)\le\gamma$ and $D_{E_j}(s)>\gamma$ is common to all
contributing $i$. On the low-density part we can therefore combine
the levels of $f$ into
\[
 f^{[l]}=\sum_{|k-l|\le n}\sum_{i\in k}2^i f_i.
\]
For this grouping (Figure~\ref{fig:diagonal}), disjointness of the
$F_i$ and \eqref{ht:weakbound} imply
\begin{equation}\label{ht:low}
 |\Lambda_{\mathrm{low}}(f^{[l]},g_j)|
 \lesssim\sqrt\gamma\,|E_j|^{1/2}
       \Big(\sum_{|k-l|\le n} U_k^2\Big)^{1/2}.
\end{equation}
For high densities, \eqref{ht:weakinput} allows us to apply
Lemma~\ref{ht:master} to each pair with $F=F_i\subset H'$,
$E=E_j\subset G'=G$, $q=2$, $b=n$ and $\lambda=A=1$. The bound $d_G(Q)\le\tau$
on boxes meeting $H'$ is common to all $j$, although the tile density
uses $E_j$. Even for $Y<1$ the negative exponent causes no loss,
since $|k-l|\le n$ implies
$\mathcal K_n(Y)\le Y^{-1/(2n)}=(|E_j|/|F_i|)^{1/(2n)}\le2$.
Summing over $\delta=2^v\gamma$, $v\ge0$, we obtain
\begin{equation}\label{ht:high}
 |\Lambda_{\mathrm{high}}(f_i,g_j)|
 \lesssim_M n(\tau/\gamma)^M\sqrt{|F_i||E_j|}.
\end{equation}
In the sum of \eqref{ht:low} with weights $2^j$, Cauchy--Schwarz in
$l$ yields $O(\sqrt{\gamma n})\|f\|_2\|g\|_2$, since each $U_k^2$
occurs at most $2n+1$ times. For \eqref{ht:high} we sum with weights
$2^{i+j}$ and use Young's inequality on the $2n+1$ diagonals.
For each $j$ the two parts recombine by linearity,
\[
 \Lambda_{\mathrm{low}}(f^{[l]},g_j)
 +\sum_{|k-l|\le n}\sum_{i\in k}2^i\Lambda_{\mathrm{high}}(f_i,g_j)
 =\Lambda(f^{[l]},g_j).
\]
Only the recombined form needs to converge. The two estimates are
uniform in the finite collection, so they survive the lattice limit
and the average in the representation of \eqref{ht:model}. Summing
against the absolute values of the series coefficients and using
density, we obtain, for $\epsilon M\ge m+1$,
\begin{equation}\label{ht:balanced}
 \|\ind_G T_w\ind_{H'}\|_{2\to2}
 \lesssim_{m,\epsilon} n^{1-m}+\sqrt{\gamma n}+n^2(\tau/\gamma)^M
 \lesssim_{m,\epsilon} n^{1-m}\le\tau^c.
\end{equation}
The strict inequality for $c$ absorbs the logarithm in $\tau$, proving
the fixed-interval version of \eqref{ht:major} for exponents near $p$.
The recursion, interpolation and commutator argument of
Sections~\ref{ht:summation}--\ref{ht:hard} now apply, with Minkowski's
inequality in $L^p(\ell^2)$ for the common integrable kernel of the
fixed endpoint error.
\end{proof}

For the local Lipschitz graphs of the next section,
\cite[Theorem~1.4]{HT} supplies $m=3$ by subtracting two inner
truncations at its common outer radius. This covers
$2\le p<10$. We next examine higher logarithmic powers.

\section{Quantitative decay on one band}\label{ht:powers}
Throughout this section $\mathsf{OA}(i.j)$ refers to \cite{HT}.
We use the local constants of \cite[\S1.7]{HT}, with
$C_{\mathrm{Lip}}\ge2$, $b_0 C_{\mathrm{Lip}}\le1/100$ and $a_*<b_0/100$.
The scaled symbols are supported in a common compact annulus with
uniform bounds at each fixed derivative order. We write $\Lip(u)$
for the full Lipschitz seminorm and $B$ for an angular scale.
The time and bin scales of \cite{HT} (row I) suffice for every fixed
logarithmic power. Varying both scales (row II) and tracking the
constants leads to a quantitative rate.

\begin{theorem}\label{ht:alllogs}
If $|u|\le1$, $\Lip(u)\le C_{\mathrm{Lip}}$ and $|I|\le b_0$, then
for every fixed $m>1$ the estimate \eqref{ht:log} holds uniformly for
$0<r<a\le a_*$, $w\in2^\Z$ and the fixed smooth annular family.
In fact, $C_mJ^{-m}$ may be replaced by
$C\exp(-cJ^{1/3})$, where $J=1+|\log(|E|/|F|)|$ and $c>0$.
Both conclusions hold also for the complete model \eqref{ht:model}
with $U=\cD$ and $J_w=[r,a]$.
\end{theorem}

For $2\le p<372/5$, Theorem~\ref{ht:full} follows from
Corollary~\ref{ht:finite} and Section~\ref{ht:global}. For the full
range, Lemma~\ref{ht:return} reduces the problem to bounding the
three terms in \eqref{ht:three5}. The middle term requires
the angular analysis of Sections~\ref{sec:blocks5}--\ref{sec:center5}.

\subsection{Recovery from the finite vector estimate}
Let $L=\log\sqrt{|E|/|F|}$, so $J=1+2|L|$. For large positive $L$
we use either row below, rounding $b$ up and $\tau_0$ down to dyadic
numbers and setting $W=bw$.
\begin{equation}\label{ht:bins}
 \begin{array}{c|cc}
 &\log b\ \text{before rounding}&-\log\tau_0\ \text{before rounding}\\ \hline
 {\mathrm{I}}&L^{9/10}&L^{97/100}\\
 {\mathrm{II}}&L/1000&L/10
 \end{array}
\end{equation}
With $b$ in place of the bin parameter $m$ in \cite{HT}, the finite
forms of \cite[Definition 1.13]{HT} are
\[
 \Lambda_{\cS}(\vf,\vg)=\sum_{s\in\cS}|R_s|^{-1}\sum_j
 \langle f_j,\Phi_{s,j}\rangle\langle b_{s,j}(u)\Psi_{s,j},g_j\rangle.
\]
The boxes have lengths $w\le\ell_s\le\tau_0$, height $W$ and angular
precision $d_s=w/\ell_s$. The $O(b)$ components in $\mathcal H$ share
centers, labels and angular grid, with the demodulated envelopes,
spectra and selector margins of $\mathsf{OA}(1.30)$--$(1.32)$.
As in Section~\ref{ht:scalar} we discard identically zero terms and
take the wave aperture small enough for $\theta_s\in\Omega_s$.

\begin{lemma}\label{ht:return}
Let $A(L)$ be such that, for a fixed row of \eqref{ht:bins} and
all large $L$, every such form with $\|\vf\|_{\mathcal H}\le\ind_{F_0}$,
$\|\vg\|_{\mathcal H}\le\ind_{E_0}$ and $F_0,E_0\subset\cD$ satisfies
\begin{equation}\label{ht:target}
 |\Lambda_{\cS}(\vf,\vg)|\le A(L)N|F_0|,\qquad
 N=\sqrt{|E_0|/|F_0|},\qquad L/2\le\log N\le2L.
\end{equation}
Then at $L=\log\sqrt{|E|/|F|}$ the normalized physical and
complete model pairings are bounded by
$C(e^{-cL}+b\tau_0+(1+\log b)A(L))$.
In row I, $A(L)\lesssim_Q L^{-Q}$ with $Q>2$ implies
\eqref{ht:log} with $m=Q-9/10$.
\end{lemma}

\begin{proof}
We first treat the complete model on $[r,a]$. Since vertical
multipliers preserve horizontal support, we may enlarge $I$ so that
$3a_*\le|I|\le b_0$ without changing either pairing. The endpoint
and $\ell<w$ errors of Section~\ref{ht:hard} are uniformly bounded
on $L^s$, $1<s<\infty$. There are $O(1+L)$ dyadic lengths
$\ell>\tau_0$ in the model. Each term is bounded on $L^s$ by vertical
substitution, since only $t\in I-I$ contributes and
$\|k_\ell\|_1\lesssim1$. At $s=3/2$ the combined error divided by
$\sqrt{|F||E|}$ is $O((1+L)e^{-L/3})$.
It remains to estimate $\cA P_w$, where $\cA$ sums $A_\ell$ over the
possibly empty range $\max(w,r)\le\ell\le\min(a,\tau_0)$.

For the negative band we reflect $y$, replacing $u(x,y)$ by
$-u(x,-y)$. The real bin multipliers $Q_j$
of \cite[\S1.13]{HT} satisfy $\sum_j Q_j^2=1$ on the band.
Their symbols have bounded overlap and are uniformly smooth after
translation and rescaling from width $O(W^{-1})$ to unit width.
Let $F_j^0=Q_jP_w f$, $G_j^0=Q_jg$ and let $\widetilde Q_j$ be a
smooth enlargement equal to one on the spectrum of $Q_jP_w$.
The pairing becomes
\[
 \sum_j\langle\cA\widetilde Q_j F_j^0,G_j^0\rangle
       +\sum_j\langle[\cA,Q_j]F_j^0,g\rangle.
\]
The two evaluation points are common to all bins. We therefore sum
the commutators before taking norms. For fixed $x,t$ with
$|t|\le|I|$ let $h=P_wf(x-t,\cdot)$, $\varphi(y)=y-tu(x,y)$,
$d=C_{\mathrm{Lip}}|t|$ and $C_\varphi h=h\circ\varphi$.
With $K_j$ the kernel of $Q_j$, we set
\[
 \Delta_s(y)=\varphi(y)-s-\varphi(y-s),\qquad
 H_s=\sum_j K_j(s)\partial_y Q_jh.
\]
Integrating between $\varphi(y-s)$ and $\varphi(y)-s$, we obtain
\[
 \sum_j[C_\varphi,Q_j]Q_j h(y)
 =\int_\R\Delta_s(y)\int_0^1H_s(\varphi(y-s)+v\Delta_s(y))\dd v\dd s.
\]
We have $|\Delta_s|\le d|s|$. By convexity, each evaluation map
differs from $y\mapsto y-s$ by a function of Lipschitz constant
at most $d\le1/100$. Scaling and modulation imply
$|K_j(s)|\lesssim W^{-1}(1+|s|/W)^{-4}$. By Plancherel and finite
overlap on $|\eta|\lesssim 1/w$,
\[
 \|H_s\|_2\lesssim w^{-1}W^{-1}(1+|s|/W)^{-4}\|h\|_2.
\]
Substitution and Minkowski's inequality bound the sum in $L^2_y$ by
$Cd(W/w)\|h\|_2=Cdb\|h\|_2$. Taking the $L^2_x$ norm and using
$\sum_{\ell\le\tau_0}\int|t k_\ell(t)|\dd t\lesssim\tau_0$,
we obtain a normalized error of $O(b\tau_0)$ in either row. In row II
this avoids invoking $\mathsf{OA}(1.26)$ for arbitrary powers of $b$.

For $(h,M_0)=(F^0,|F|)$ or $(G^0,|E|)$, let $R_0=C\sqrt b\ge1$.
The vector kernel bound $C\sqrt b\,W^{-1}(1+|y|/W)^{-3}$ implies
$\|h\|_\infty\le R_0$ and $\|h\|_1\le R_0 M_0$, while finite overlap
ensures $\|h\|_2^2\lesssim M_0$.
For $A_i=\{2^{i-1}<\|h\|\le2^i\}$ of positive measure, let
$a_i=2^i\sqrt{|A_i|/M_0}$. Then $\sum a_i^2\lesssim1$, $2^i\le2R_0$
and $a_i^2\le 2R_0\,2^i$. By geometric summation for $2^i<R_0^{-1}$
and Cauchy--Schwarz for the remaining levels,
\[
 \sum_i a_i\lesssim\sqrt{1+\log b}.
\]
If $|A_i|/M_0<e^{-L/4}$, then $a_i\le2^ie^{-L/8}$.
If $|A_i|/M_0>e^{L/4}$, then $2^i\le2R_0e^{-L/4}$ and
$a_i^2\le 2R_0\,2^i$. Each tail sums to $O(R_0e^{-L/8})=O(e^{-cL})$.

The level restrictions need not be band limited, so we retain
$\widetilde Q_j$ when applying \cite[Proposition 1.14]{HT} at each
series index. Since $w\eta=w\eta_j+Y'/b$ in $\mathsf{OA}(1.34)$,
the fixed-order derivative bounds, support margins and summability
are uniform in both rows.
On the retained pairs $3L/4\le\log N\le5L/4$, so \eqref{ht:target}
applies with the original $L$. On the discarded pairs
\cite[Theorem 7.5(i)]{HT} introduces at most a factor
$(1+\log(2b))^C$. The fixed-length bounds and absolute summability
justify the lattice and amplitude limits. The normalized bound is
\begin{equation}\label{ht:recover}
 C\big(e^{-cL}+b\tau_0+(1+\log b)A(L)\big).
\end{equation}

For the remaining $L$ the scalar case of \cite[Proposition 1.14]{HT}
permits the same decomposition with one component, a fixed small
dyadic $\tau_0<a_*$ and the original annular cutoff.
For $L\le0$ let $\xi=|E|/|F|$. After normalization the errors at
$s=4$ are $O(\xi^{1/4})$ and the remaining term is $O(\xi^c)$ for
some $c>0$ by Theorem 7.5(iii) there. For bounded positive $L$,
$s=2$ and Theorem 7.5(i) suffice, with no further selection of trees.
\end{proof}

\begin{corollary}\label{ht:finite}
For $2\le p<372/5$ the proof of Theorem~\ref{ht:full} requires no
change of precision in the packet estimates of \cite{HT}.
\end{corollary}
\begin{proof}
In row I, \eqref{ht:target} holds with $Q=20$ by Theorem 7.5(ii)
of \cite{HT}. Hence $m=191/10$ by Lemma~\ref{ht:return}, and
Theorem~\ref{ht:endpointth} applies for $p<4(191/10)-2=372/5$.
Section~\ref{ht:global} requires no further gain.
\end{proof}

\begin{remark}
The individual bounds in the proof of \cite[Theorem~7.4]{HT}
allow $Q=30$ in row I. After normalization, both terms in
$\mathsf{OA}(7.10)$, the deletion in $\mathsf{OA}(7.11)$ and the
averaged boundary error after $\mathsf{OA}(7.12)$ are $O(L^{-30})$.
For the central term $\mathsf{OA}(7.4)$ applies at power $30$,
while the low densities contribute $O(L^{-40})$ by \cite[\S2.8]{HT}.
We obtain $m=291/10$ and $2\le p<572/5$, including $114$.
Neither fixed power covers the full range.
\end{remark}

\subsection{A decomposition of the adjoint on the whole strip}
To prove \eqref{ht:target} we decompose the adjoint independently of
$F_0$. Let $U_L=L^{1/3}$. For fixed $Q>2$ in row I, our choices are
\begin{equation}\label{ht:choose}
 \begin{array}{c|ccccc}
 & X & p_* & g_0 & K & c_{\mathrm{ph}}\\ \hline
 {\mathrm{I}}& L^{Q+10} &\sqrt L & L^{7/10}
        & \lceil(\log L)^2\rceil & 2^{-60}\\
 {\mathrm{II}}&\exp(2^{-45}U_L)&2^{14}U_L&U_L^2
        &\lceil2^{-22}U_L\rceil&1/64
 \end{array}
 \qquad
 \begin{gathered}
 G=2^{2\lceil g_0/(2\log 2)\rceil},\\ B=G^K,\quad D=X^{40}.
 \end{gathered}
\end{equation}
The relevant exponents are
\[
 \alpha=2+\frac{c_{\mathrm{ph}}}{\log(2D)},\qquad
 \mu=\frac{\alpha-1}{p_*},\qquad r_*=(1-\mu)^{-1},\qquad
 \delta_*=\frac{(\alpha-2)-(\alpha-1)/K}{p_*},\quad
 r_+=\frac{2}{1-\delta_*}.
\]
Throughout, $L$ is sufficiently large, depending on $Q$ in row I.
Then $X\ge L^{10}$, $X^{54/p_*}=O(1)$, $K\lesssim L^{1/3}$,
$4\le p_*\le\sqrt L$, $\mu\le1/12$ and $0<\delta_*<1$.
In row I positivity follows from $\alpha-2\gtrsim_Q1/\log L$.
In row II $\log(2D)\le 41\cdot2^{-45}U_L$, whence
\[
 (\alpha-2)-(\alpha-1)/K\ge(2^{39}/41-2^{23})/U_L\ge 2^{33}/U_L.
\]
Both choices satisfy
\[
 \log B=O(L),\qquad B^{100}/b=o(1),\qquad
 C_{\mathrm{Lip}}X^{23}b\tau_0\le B^{-100},\qquad
 p_*L^{14}(1+e^{3\mu L})\le G^{1/500}.
\]
In row I $\log B=o(L^{9/10})$ and $\mu L=O(\sqrt L)$, whereas
in row II $\log B=2^{-22}L+O(U_L^2)$ and $3\mu L\le6U_L^2/2^{14}$.
In adapting the packet estimates and angular construction of
\cite{HT}, we must account for the factor $X^{44}$ from integration
of the spatial weights.

\begin{proposition}\label{ht:split}
Let $\|\vg\|\le\ind_{E_0}$, where $E_0\subset\cD$ and
$0<|E_0|<\infty$. For the finite packet family above, the adjoint
applied to $\vg$ on $\cD$ is a sum $P_2+P_++P_{\mathrm{exc}}$ with
\begin{equation}\label{ht:splitbounds}
 \|P_2\|_2\lesssim X^{-1}\sqrt{|E_0|},\qquad
 \|P_+\|_{r_+}\lesssim L^C X^{54}|E_0|^{1/r_+},\qquad
 \|P_{\mathrm{exc}}\|_1\lesssim e^{-5L/2}|E_0|.
\end{equation}
The bounds do not depend on the number of tiles, levels or components.
\end{proposition}
For $\|\vf\|\le\ind_{F_0}$ the corresponding pairings divided by
$\sqrt{|E_0||F_0|}$ are bounded, up to constants, by
\begin{equation}\label{ht:three5}
 X^{-1},\qquad L^C X^{54}N^{-\delta_*},\qquad e^{-5L/2}N,
 \qquad N=\sqrt{|E_0|/|F_0|}.
\end{equation}
The $L^2$ term absorbs deletions and changes of weights.
The gain in the middle term comes from $|E_0|>|F_0|$.
Since $N\le e^{2L}$, the last term is at most $e^{-L/2}$.

\emph{Proof of Proposition~\ref{ht:split}.}
After removing the low densities we construct a set $Z_0$ on which
the remaining tops satisfy uniform bounds. On the common angular
grid of Section~\ref{sec:blocks5}, we estimate a single block in
Sections~\ref{sec:fourier5} and~\ref{sec:cells}, sum up to the root
in Section~\ref{sec:residual} and remove the angular weights in
Section~\ref{sec:center5}.

\emph{Density selection.}
In $\mathsf{OA}(2.1)$ we fix a sufficiently large decay exponent
$D_0>102$. The spatial width is $W=bw$ and the angular interval
at length $l$ has length $C_\Omega w/l$. For width-$W$ density at
most $\eta$ in the sense of $\mathsf{OA}(2.2)$ we claim
\[
 |\Lambda|\lesssim\sqrt{1+\log(2b)}\,\eta^{1/4}
             \|\vf\|_2\sqrt{|E_0|}.
\]
We adapt the proof preceding $\mathsf{OA}(2.28)$ to general $b$.
For each component we retain the phase of $g_j$ and apply the scalar
bound following $\mathsf{OA}(2.27)$ to $\{|g_j|>s\}\subset E_0$.
Splitting at $(2+b)^{-2}$ and applying Cauchy--Schwarz with weight
$s$, we bound $\int_0^1|\{|g_j|>s\}|^{1/2}\dd s$ by
$(2+b)^{-2}\sqrt{|E_0|}+C\sqrt{\log(2+b)}\,\|g_j\|_2$.
Cauchy--Schwarz in $j$ proves the claim, which also bounds the form
on any subcollection with $\eta$ an absolute constant.

After discarding tiles of density at most $X^{-8}$, we apply the
unsplit selection of \cite[Lemma 2.4]{HT} to the remaining tiles.
The fixed exponent in $\mathsf{OA}(2.19)$ limits the spatial dilation
to $O(1+X^{8/100})=o(X)$. Each top $T$ has precision $d_T=w/l_T$.
The associated sets $E_T$ are disjoint, with $|E_T|\ge X^{-10}|R_T|$,
so $S=\sum_T |R_T|\le X^{10}|E_0|$. Each tile assigned to $T$ has
center in $(X/10)R_T$, $\ell_s\le l_T$ and $|\theta_s-s_T|\lesssim d_s$.
Let $P_{\mathrm{low}}$ denote the discarded adjoint sum and $P=\sum_s\phi_s$
the retained sum, where
$\phi_s=(|R_s|^{-1}\langle g_j,b_{s,j}(u)\Psi_{s,j}\rangle\Phi_{s,j})_j$.
By duality,
\begin{equation}\label{ht:unmasked}
 \|P_{\mathrm{low}}\|_2\lesssim LX^{-2}\sqrt{|E_0|},\qquad
 \|P\|_2\lesssim L\sqrt{|E_0|}.
\end{equation}

\emph{A count from the weak maximal estimate.}
If no tiles remain, $P_2=P_{\mathrm{low}}$ and $P_+=P_{\mathrm{exc}}=0$ suffice.
Otherwise we replace $\mathsf{OA}(2.37)$ by a direct count.
By $\mathsf{OA}(2.30)$, $E_T\subset E_0\cap XR_T$ and
$|u(z)-s_T|\lesssim w/l_T$ on $E_T$. Since $w\le W$,
$E_T\subset E_{dR_T}$ for every $d\ge X$.
The weight $\omega=\sum_T (|R_T|/|E_T|)\ind_{E_T}$ satisfies
$\int\omega=S$ and $\|\omega\|_\infty\le X^{10}$ by disjointness.
For $f\in L^2$ supported in $\cD$, we apply \eqref{ht:box6} with
$U=\cD$, $P=R_T$, $D=d$, followed by \eqref{ht:weakinput}, the
layer cake formula and Cauchy--Schwarz, obtaining
\[
 \sum_T\int_{dR_T}|f|
 \lesssim d^2\int\omega\,\M f
 \lesssim d^2\|f\|_2\int_0^{X^{10}}|\{\omega>t\}|^{1/2}\dd t
 \le d^2 X^5\sqrt S\,\|f\|_2.
\]
By duality this bounds the counting function in $L^2(\cD)$.
Let $\dif_T$ be the $\ell^1$ norm of the normalized coordinates in
$\mathsf{OA}(2.35)$. For $k=1,22$ and fixed $D_2>4$ let
$h_T^{(k)}=2^{D_2}(1+\dif_T/X^k)^{-D_2}$ and $n^{(k)}=\sum_T h_T^{(k)}$.
Summing over $d=2^{j+1}X^k$, $j\ge0$, with coefficients
$O(2^{-jD_2})$, we obtain
\begin{equation}\label{ht:stripcount}
 \|n^{(k)}\|_{L^2(\cD)}\lesssim X^{5+2k}\sqrt S
          \le X^{10+2k}\sqrt{|E_0|}.
\end{equation}
Convergence requires only $D_2>2$. This bound on $\cD$ is
independent of the strong maximal theorem of Section~\ref{strongsec}.

\emph{Reference lines and the two moment thresholds.}
We verify uniformity in \cite[Proposition 3.5]{HT} for fixed large $D_2$.
In the window $|\theta_s-t|\lesssim B^4 d_s$ of $\mathsf{OA}(3.1)$
the demodulated envelope has shear $O(B^4/b)$, yet the carrier along
$t$ may have scaled derivative $\ell_s|\eta_j(t-\theta_s)|\asymp B^4$.
For the errors we use only the positive majorant in
$\mathsf{OA}(3.6)$. At each source point
$z'$ the active labels lie within $O(d_s)$ of $u(z')$ or $t$, with
bounded multiplicity at each scale. We differentiate the waves along
the reference line only when $|\theta_s-t|\lesssim d_s$. In the main
synthesis this follows from $b_{s,j}(t)\ne0$, and in
$\mathsf{OA}(3.19)$ from the assignment with $t=s_T$.

To verify $\mathsf{OA}(3.10)$ for a $t$-box $U$ of arbitrary length
and height $W$, we restrict to centers in $U$ and
$\ell_s\le\mathrm{length}(U)$. With the polynomial weight $P_U$
of \cite[Lemma 3.2]{HT} and dual coefficients $c_s$, let
\[
 H_\ell=P_U\sum_{\ell_s=\ell}
       (c_{s,j}b_{s,j}(t)\Psi_{s,j})_j.
\]
Bounded multiplicity of the main labels and summable lattice
envelopes imply $\sum_\ell\|H_\ell\|_2^2\lesssim\sum_s\|c_s\|^2|R_s|$.
Polynomial multiplication preserves the annuli of $\mathsf{OA}(3.7)$
on each line. The indicator in $\mathsf{OA}(3.3)$ selects an initial
interval of lengths, so interval $3$-variation dominates the sum.
Applying \cite[Lemma 3.3]{HT} on each line, integrating in $Y_t=y-tx$
and pairing with $P_U^{-1}\vg$ of $L^2$ norm at most $C|U|^{1/2}$,
we obtain the coefficient estimate by duality.

On each $t$-line we take norms with respect to $\dd x/l$ on an
interval of length $l$. For a fixed family satisfying
$\mathsf{OA}(3.1)$ with $\ell_s\le l$, let $\mathcal V_3$ denote
the interval variation of the masked or unmasked length sums.
For $q_0\ge2$ the proof of \cite[Proposition 3.5]{HT} yields
\[
 \|\mathcal E_t\|_{q_0}+\|\mathcal V_3\|_{q_0}
 \lesssim q_0(1+\log B),\qquad
 \|\mathcal S_t\|_{q_0}\lesssim\sqrt{q_0}.
\]
Convolution of the source bound $\mathsf{OA}(3.15)$ as in
$\mathsf{OA}(3.6)$ produces a positive majorant for the error variation
with mean and local BMO norm $O(1+\log B)$. In $\mathsf{OA}(3.17)$
the factor $W$ cancels upon division of the coefficient estimate
by $W$. John--Nirenberg applies to the square of $\mathcal S_t$
and to the main variation, whose short part obeys the same line
estimate with polynomial localization.
The mask below satisfies $\mathsf{OA}(3.8)$--$(3.9)$ for each such
family. Its Fourier width along slope $t$ is at most
\[
 CLX^{-20}(l_T^{-1}+|t-s_T|/W)
 \lesssim CLX^{-20}(1+B^4/b)/\ell_s
\]
since $|\theta_s-s_T|\lesssim d_s$ and $|\theta_s-t|\lesssim B^4d_s$.
The explicit sinc formula implies the same bound for the derivative.

For $\mathsf{OA}(3.18)$ we take $K_1=X$ and differentiate with
$W(\partial_y-i\eta_j)$ componentwise. We multiply both the sums
and their demodulated derivatives by
$P_T=(1+(X_T^2+Y_T^2)/X^2)^q$ in the coordinates of
$\mathsf{OA}(2.35)$, with $2q>8D_2+4$. Its coefficients in packet
coordinates are uniformly bounded since the centers lie in
$(X/10)R_T$, $\ell_s\le l_T$ and $|\theta_s-s_T|\ell_s/W\lesssim1/b$.
After demodulation the vertical frequencies lie in $[-C/W,C/W]$,
so we may reproduce each sum before taking norms and suprema.
For $|v|\le W$ the shifted reproducing kernels are bounded by
$CW^{-1}(1+|y|/W)^{-3}$ and $P_T(z+(0,v))\asymp P_T(z)$.
Minkowski's inequality therefore preserves the moment bounds.
At $q_0=\lceil L\rceil$ these are at most $CL^2$, allowing
$C_{\mathrm{top}}=C_{\mathrm{path}}=5$.

As in \cite[Corollary 3.6]{HT}, Markov's inequality summed over
translated boxes bounds the exceptional area per top by
$C K_1^2 |R_T|(C L^{-3})^{\lceil L\rceil}$, hence the total by
$Se^{-10L}$ since $\log X=o(L)$. For $\mathsf{OA}(3.19)$, the narrow
angular assignment ensures that the derivative of each wave along
$s_T$, multiplied by $P_T$, is bounded by $C/\ell_s$ times a
summable envelope. Bounded coefficients and lattice overlap imply
the pointwise bound $C/\ell_s$ per length. Summing over
$\ell_s\ge l_*$ and dividing by $P_T$ yields $O(1/l_*)$ with the
required weight. The path thresholds below apply to the fixed
families in $\mathsf{OA}(5.41)$--$(5.42)$.

\emph{Spatial masks and the exceptional set.}
In the normalized coordinates $X_T,Y_T$ of $\mathsf{OA}(2.35)$ we set
\[
 q_T=\big(\operatorname{sinc}(X_T/X^{20})
         \operatorname{sinc}(Y_T/X^{20})\big)^{2\lceil L\rceil},
 \quad K_0=X^{22},\quad h_T=h_T^{(22)},\quad n=n^{(22)},
 \quad P_q=\sum_s q_{T(s)}\phi_s,
\]
where $\operatorname{sinc}(t)=\sin(t)/t$ with value one at zero.
The scale $X^{20}$ replaces a fixed power of $L$ in $\mathsf{OA}(2.47)$.
The Fourier widths along $s_T$ and in the vertical direction are
at most $CLX^{-20}/l_T$ and $CLX^{-20}/W$, respectively.
We call $T$ significant where $\dif_T\le K_0$, so $h_T\ge1$ there.
Elsewhere at least one coordinate has modulus at least $\dif_T/2$,
whence $|q_T|\le (2X^{20}/\dif_T)^{2\lceil L\rceil}
\le e^{-L\log L}h_T$. Moreover, $0\le q_T\le1$ and
$\int_{\R^2}n\lesssim X^{44} S$ by integration of the weights.

Let $F_{\mathrm{conc}}$ be the strip with the exceptional set for the tops
and $\{n>e^{3L}\}$ removed. Where $\dif_T\le X^{10}$ we have
$1-q_T=O(LX^{-20})$, and elsewhere $(h_T^{(1)})^7\lesssim X^{-63D_2}$.
Applying $\mathsf{OA}(3.18)$ with the smaller weight $h_T^{(1)}$
before using \eqref{ht:stripcount}, we obtain
\begin{equation}\label{ht:mask}
 \begin{aligned}
 |\cD\setminus F_{\mathrm{conc}}|&\lesssim Se^{-10L}
                   +X^{108}e^{-6L}|E_0|,\\
 \|\ind_{F_{\mathrm{conc}}}(P-P_q)\|_2
 &\lesssim L^6X^{-20}\|n^{(1)}\|_{L^2(\cD)}
      \lesssim L^6X^{-8}\sqrt{|E_0|}.
 \end{aligned}
\end{equation}
Both exclusions are independent of the support of $\vf$.

\emph{Counting separated directions.}
For the uniform version of \cite[Proposition 3.8]{HT}, let $(x,y)$
be a point at which a list of tops is significant, with slopes
$\rho$-separated in an interval of length $B\rho$, $\rho>0$, and
$d_T\le\rho/B^2$. Let $R$ be a longest top and
$v=y-y_R-s_R(x-x_R)$ as in $\mathsf{OA}(3.31)$. For each $T\ne R$
let $\Delta_T=|s_T-s_R|$. A compact subset of $E_T$ of half its
measure projects onto a set of length at least $X^{-11}l_T/4$
in an interval containing $x$ of length at most $2X^{23}l_T$.
By significance, each point of the subset is within vertical distance
$X^{23}(W+l_T\Delta_T)$ of the line through $(x,y)$ of slope $s_R$.
Since $W=b l_Td_T$ and $C_{\mathrm{Lip}}X^{23}b\tau_0\le B^{-100}$,
$u$ on that line at the projected abscissae differs from $s_T$
by at most $C\Delta_T/B^2$. On either side of $s_R$ we subdivide
each dyadic distance annulus into $B^2$ equal intervals as in
$\mathsf{OA}(3.32)$. Fixed enlargements of these bins have bounded
overlap. The tops other than $R$ occupy distinct bins since each
relevant width is at most $\rho/B$.

On each reference line let $U=[x_R-K_0 l_R,x_R+K_0 l_R]$ and
$J=U+[-2X^{23}l_R,2X^{23}l_R]$. Let $f_i$ indicate the points in $J$
where $u$ lies in the $i$-th enlarged bin. Then $\sum f_i\lesssim1$.
For each occupied bin the projection ensures that $f_i$ has average
at least $X^{-35}$ on an interval containing $x$. Consequently the
list has size at most $1+N_R$, where
\[
 N_R=\sum_i\ind_{\{M f_i>X^{-35}/2\}}
\]
and $M$ denotes the uncentered maximal operator on the line.
For $h\ge0$ the inequality
$\int_{\{Mf>\lambda\}}h\lesssim\lambda^{-1}\int |f|Mh$
follows by covering compact subsets with triples of disjoint
intervals on which the average exceeds $\lambda$. For $h$ supported
in $U$ we sum over $i$ and use $\|M\|_{r'\to r'}\lesssim r$,
$r'=r/(r-1)$, to deduce
$\|N_R\|_{L^r(U)}\lesssim r X^{35}|J|^{1/r}$ for $r\ge2$.
With $r=\lfloor cL^2\rfloor$ and $c$ small, the set where
$N_R>L^2X^{35}$ has length $O(|J|e^{-c'L^2})$. Integration over
$|v|\le K_0W$ and summation over $R$ bound the exceptional area by
$CX^{45}S e^{-c'L^2}\le Se^{-10L}$. The maximal tests use rational
endpoints and cover all $\rho$ simultaneously. On the remaining
set $Z_0\subset F_{\mathrm{conc}}$ each list has size at most $D/100$ and
\begin{equation}\label{ht:excluded}
 |\cD\setminus Z_0|
 \lesssim Se^{-10L}+X^{108}e^{-6L}|E_0|,\qquad
 \sup_{Z_0}n\le e^{3L}.
\end{equation}
\subsection{Angular blocks and good paths}\label{sec:blocks5}
With the parameters of \eqref{ht:choose} we use the translated
angular grids and analytic amplitudes of $\mathsf{OA}(5.2)$--$(5.10)$.
We work at the vertices $\Re\zeta=\mu e_\sigma$ with
$\|\Im\zeta\|_2\le L^2$, using the same spatial sets for all parameters.

Let $d(0)\asymp B^2$ be dyadic and large enough for all initial
precisions. A single translation $\vartheta$, uniform modulo $d(0)$,
applies to all levels. At level $i$ the cells have length
$d(i)=d(0)G^{-i}$. A top is eligible if $d_T\le d(i)/B^2$.
The mass $n_v$ sums $h_T$ over eligible tops with slope in $v$.

For shift $0\le\sigma<K$, the block endpoints are level zero and
levels $1+\sigma+jK$ for $j\ge0$. A cell $v$ at level $i+1$
ends a block for the shift $\sigma=i\bmod K$. Let $P(v)$ be its
immediate parent and $J(v)$ its ancestor at the preceding endpoint.
Only neighbors within $J(v)$ enter the enlarged mass
\[
 m_v=n_{P(v)}+
 \sum_{\substack{v'\ \mathrm{at\ level}\ i+1,\ v'\subset J(v),\
                  v'\not\subset P(v)\\
                  \operatorname{dist}(v,v')<G^{-1/4}d(i)}} n_{v'},
 \qquad n_v\le n_{P(v)}\le m_v\le n_{J(v)}.
\]
For example, when $K=3$ and $\sigma=1$ the endpoints are
$0,2,5,8,\ldots$, with final transitions indexed by $i=1,4,7,\ldots$.
We omit empty nodes from logarithms and negative powers. At level $h$,
$A_v$ sums over packets $s$ whose top slope lies in $v$ and for which
$k_s=\max\{i:d_s\le d(i)/B^2\}\ge h$. Each such summand is
\[
 q_{T(s)}\phi_s\, n_{v_{k_s}}^{-\mu/K}
 \prod_{i=h}^{k_s-1}(n_{v_{i+1}}/m_{v_{i+1}})^{\zeta_{i\bmod K}},
\]
where $v_i$ contains the top slope of $s$ at level $i$.
Since $d_{T(s)}\le d_s$, the last eligible level
$k_T=\max\{i:d_T\le d(i)/B^2\}$ of $T=T(s)$ satisfies $k_T\ge k_s$.
For each shift we include the first block endpoint beyond all $k_T$.

\emph{Good paths.}
For each translation $\vartheta$, the proof of \cite[Lemma 5.6]{HT}
provides a set $Z_\vartheta$ common to all shifts and parameters
such that
\begin{equation}\label{ht:translation}
 Z_\vartheta\subset Z_0,\qquad
 |Z_0\setminus Z_\vartheta|\le Se^{-9L},\qquad
 \sum_{R\ {\mathrm{bad\ at}}\ z}h_R(z)\le e^{-L}\quad(z\in Z_\vartheta).
\end{equation}
For each $R$ we use the fixed family of $\mathsf{OA}(5.41)$ and
one union of residual families per shift as in $\mathsf{OA}(5.42)$.
These families are independent of the stopping rule and evaluation
point. A path is bad if the positive error sum or main square
function of the first family, or any masked $3$-variation of the
unions, exceeds $L^5$. By the line estimates above with the mask
width at $t=s_R$, their norms of order $\lceil L\rceil$ are at most
$CL^2$. On each interval of length $l_R$ along $s_R$, $h_R$ is
comparable to its mean. Hence the integral of the total weight
of bad paths is at most
$C(K+2)(CL^{-3})^{\lceil L\rceil}X^{44}S\le e^{-10L}S$.
Markov's inequality proves \eqref{ht:translation}.

\subsection{A finite Fourier estimate}\label{sec:fourier5}
To prevent losses from accumulating over marked cells, we extend
the norm-one estimate of \cite[Proposition 4.1]{HT} to
$c_{\mathrm{ph}}=1/64$ in row II.

\begin{lemma}\label{lem:Fourier5}
Let $d\le D$ and let $\lambda_1<\cdots<\lambda_d$ have gaps at
least $a>0$. If $\nu$ is a probability measure on the line with
Fourier support in $(-a/4,a/4)$ in angular frequency, then
\begin{equation}\label{ht:one}
 \Big\|\sum_{i=1}^d b_i e^{i\lambda_i t}\Big\|_{L^{p_*}(\nu)}
 \le\|b\|_{\ell^{r_*}}.
\end{equation}
For Hilbert-valued coefficients the frequencies may vary by
coordinate provided the same separation holds in every coordinate.
\end{lemma}
\begin{proof}
In the scalar case we normalize $x_i=|b_i|^{4/3}$ so that
$\sum x_i=1$. Only terms with
$|\lambda_i+\lambda_j-\lambda_k-\lambda_l|<a/4$ contribute to
the fourth moment. For fixed $i,k$ the gap condition permits at
most one $l$ for each $j$ and conversely, defining a partial
matching $j\sim l$. Let $H_{ik}=\sum_{j\sim l}\sqrt{x_jx_l}$ and
$s_i=\sum_{h<i}x_h+x_i/2$. By the arithmetic--geometric mean
inequality and symmetry under $(i,k)\leftrightarrow(j,l)$,
\[
 \int\Big|\sum b_i e^{i\lambda_i t}\Big|^4\dd\nu
 \le\sum_{\mathrm{retained}}(x_ix_jx_kx_l)^{3/4}
 \le\sum_{i,k}x_ix_kH_{ik}.
\]
For a match, $|(\lambda_j-\lambda_k)-(\lambda_l-\lambda_i)|<a/4$,
so $j-k$ and $l-i$ have the same sign, including zero. Applying
Cauchy--Schwarz on either side of $j=k$, $l=i$, with half the
middle edge on each side, we obtain
\[
 H_{ik}\le\sqrt{s_i s_k}+\sqrt{(1-s_i)(1-s_k)}
 \le \sqrt{1-(s_i-s_k)^2}\le 1-\tfrac12(s_i-s_k)^2.
\]
For the second inequality, the difference between $1-(s_i-s_k)^2$
and the square of the first bound is
$(\sqrt{s_i(1-s_i)}-\sqrt{s_k(1-s_k)})^2$.
The $s_i$ are midpoints of consecutive intervals of lengths $x_i$
partitioning $[0,1]$. Subtracting the mean variance within the
intervals from $1/12$, we find
$\sum_{i,k}x_i x_k(s_i-s_k)^2=2(1-\sum_i x_i^3)/12$.
The fourth moment is therefore at most $1-(1-\sum_i x_i^3)/12$.

Let $\theta=\alpha-2$ and $r_4=4/(3-\theta)\le11/8$.
If $\max x_i\le9/10$, the deficit is at least $19/1200>1/64$.
This absorbs the factor $D^\theta\le e^{1/64}$ incurred by replacing
$\ell^{4/3}$ by $\ell^{r_4}$ in the fourth power.
Otherwise we divide the sum by its largest term, including the
character, to obtain $1+U$. The remaining coefficients have
$\ell^{r_4}$ norm $t\le9^{-3/4}<1/5$. Then $\E_\nu U=0$,
$\E_\nu|U|^2\le t^2$ and $\E_\nu|U|^4\le e^{1/64}t^4$ by the
preceding $\ell^{4/3}$ estimate. By expansion and Cauchy--Schwarz,
\[
 \E_\nu|1+U|^4
 \le1+(6+4e^{1/128}t+e^{1/64}t^2)t^2
 \le1+7t^2\le(1+t^{r_4})^{4/r_4},
\]
since $7\cdot5^{-5/8}<32/11$. Interpolation with $\ell^1\to L^\infty$
at weight $4/p_*$ on the fourth moment proves the scalar estimate.
For Hilbert-valued data Minkowski's inequality applies twice, first
from $L^{p_*}(\ell^2)$ to $\ell^2(L^{p_*})$ and then, after the
scalar estimate, from $\ell^2(\ell^{r_*})$ to $\ell^{r_*}(\ell^2)$.
\end{proof}

\subsection{Mass loss and prediction on a cell}\label{sec:cells}
For a fixed shift $\sigma$ and top $R$, angular blocks follow $s_R$
and a spatial mesh along $s_R$ determines the averaging intervals.
For $j\ge0$ let
\[
 i_0=0,\quad i_{j+1}=1+\sigma+jK,\quad
 \rho_j=d(i_j),\qquad H_j=\frac{w}{\rho_{j+1}\sqrt G}.
\]
As the angular cells at levels $i_j$ shrink, the horizontal dyadic
intervals of length $H_j$ grow. With $H_{-1}=w/(\rho_0\sqrt G)$
we have $H_{j-1}\rho_j/w=G^{-1/2}$.

Let $J$ be a cell at level $i_j$ with nonempty children $c$ at
$i_{j+1}$. At the latter level the packet sum splits as
\[
 A_J=\sum_c\lambda_c A_c+B_J,\qquad
 |\lambda_c|=(n_c/m_c)^\mu.
\]
Here $B_J$ comprises the packets in $A_J$ with $k_s<i_{j+1}$.
In the product $\lambda_c$ over block transitions, only the last
exponent has positive real part.

\emph{Normalization.}
The bounds below for amplitudes and residuals are polynomial in
$L$, so normalization by $L^{14}$ allows us to stop at mass $2$.
We define
\begin{equation}\label{ht:energy5}
 \begin{aligned}
 V(n,A)&=n+n^{\alpha-p_*}\|A/L^{14}\|^{p_*}
 =n\big(1+\|n^{\mu-1}A/L^{14}\|^{p_*}\big),\\
 V_J&=V(n_J,A_J),\qquad D_J=n_J+\sum_c(V_c-n_c),\qquad
 \beta_J=V_J/D_J.
 \end{aligned}
\end{equation}
We predict the ratio $\beta_J^0$ obtained by omitting $B_J$ from
the numerator and estimate the residual after averaging.

While $R$ is eligible, let $J_j$ be its angular cell and $n_j=n_{J_j}$.
We stop at the first mass at most two, retaining the child mass
unless eligibility ends, in which case $n_{j+1}=0$. The step is
active where $n_j>2$. For the mesh test we follow $R$ through its
last eligible level, defining even at inactive points
\[
 h_j^*=n_j-n_{j+1},\qquad u_j=h_j^*/n_j.
\]
The last relative drop is at most one. Bounding the preceding drops
by $\log(n_j/n_{j+1})$ and telescoping, we obtain on $Z_0$
\begin{equation}\label{ht:drops}
 \sum_{j\ {\mathrm{active}}}u_j\le1+\log^+(n_0/2)\lesssim L.
\end{equation}
We mark a mesh interval $I'$ of length $H_j$ if $\sup_{I'}h_j^*\ge1$.
The test uses only the absolute drop. Significant tops have weight
at least one and survive every unmarked step. On a marked interval
meeting $Z_\vartheta$ we seek a function $\Gamma_j$ of mean at
most one, constant on $H_{j-1}$ subintervals, that majorizes
$\beta_{J_j}^0$ up to a logarithmic error proportional to $u_j$.

\emph{Motion within a mesh interval.} Let
\[
 K_*=L^{14}(1+e^{3\mu L}),\qquad \gamma=1/8,\qquad
 \varepsilon=G^{-\gamma},\qquad p_*K_*\le G^{1/500}.
\]
In the motion estimates of \cite[\S5]{HT} the predicted packets
have lengths at least $B^2w/\rho_{j+1}$. The transverse displacement
$O(Bw/\sqrt G)\ll W$ lies within the range of $\mathsf{OA}(3.18)$.
As in $\mathsf{OA}(5.21)$, we estimate variation from the root for
each shift, including blocks beginning before the chosen suffix.

For the small-mass estimate $\mathsf{OA}(5.35)$, let $c$ be a child
at level $h=i_{j+1}$ of a nonempty block along $R$. For the tops
contributing to $A_c$ we compare a point of $F_{\mathrm{conc}}$ with
a second point in the same mesh interval along $s_R$, using primes
at the latter. By \cite[Lemma 5.3]{HT}, positive masses and nonzero
complementary sums from level $i_j$ onwards, including descendants,
vary by factors in $[e^{-\eta},e^\eta]$, $\eta=C G^{-1/2}$.
The immediate transition radius ensures $|s_T-s_R|\lesssim\rho_j$
and $d_T\le\rho_j/B^2$ even for extra neighbors of other shifts, so
$H_j(l_T^{-1}+|s_T-s_R|/W)\lesssim G^{-1/2}(B^{-1}+B/b)$.
The relative bound passes to sums, including $n_J-n_c$ and
$m_c-n_c$ when positive. For $r=A/(A+B_{\mathrm{c}})$ let $A_1,B_1$
denote the corresponding sums at the second point. If $B_{\mathrm{c}}>0$,
\[
 \frac{r'}r=\Big(r+(1-r)\frac{B_1 A}{B_{\mathrm{c}}A_1}\Big)^{-1},
 \qquad |\log r'-\log r|\lesssim\eta(1-r)\le\eta(-\log r).
\]
If $B_{\mathrm{c}}$ vanishes, $r=r'=1$ and the logarithmic bound still
holds. The error retains the factor $1-r$ even for small drops.

We now index individual angular levels. Along a contributing top $T$
let $a_{\mathrm{e}}=\mu/K$, $n_i=n_{v_i(T)}$,
$P_i=\log(n_i/n_{i+1})$, $R_i=\log(m_{v_{i+1}}/n_{i+1})$ and
$\xi_i=\zeta_{i\bmod K}$. The endpoint coefficient starting at $h$
has logarithm $\lambda_k=-a_{\mathrm{e}}\log n_k-\sum_{i=h}^{k-1}\xi_iR_i$.
At the initial point,
\[
 B_0=\sum_{i=h}^{k_T-1}(a_{\mathrm{e}}P_i+|\xi_i|R_i)
 \lesssim K(1+\|\zeta\|_2)\log(n_0/h_T)
\]
by $\mathsf{OA}(5.21)$. In each residue class modulo $K$ the
preceding block endpoint mass bounds $m_{v_{i+1}}$, with the root
as first endpoint. The logarithmic bounds telescope from the root
in each class and remain valid for any suffix by positivity.
Only the initial value of $n_0$ enters. For $e^{-P_i}$ and
$e^{-R_i}$ the ratio estimate implies $|P_i'-P_i|\lesssim\eta P_i$
and $|R_i'-R_i|\lesssim\eta R_i$, while
$|\lambda_h'-\lambda_h|\le a_{\mathrm{e}}\eta$. Since the increment
$\lambda_{i+1}-\lambda_i$ is $a_{\mathrm{e}}P_i-\xi_iR_i$, we have
$\|\lambda'-\lambda\|_{\mathrm{BV}}\lesssim\eta(a_{\mathrm{e}}+B_0)$, where
BV denotes the supremum plus total variation. Along
$\lambda^s=(1-s)\lambda+s\lambda'$ the bounds $n_k\ge h_T$,
$n_k'\ge e^{-\eta}h_T$ and $\operatorname{Re}\xi_i\ge0$ imply
$|e^{\lambda_k^s}|\lesssim h_T^{-a_{\mathrm{e}}}$. Integration along each complex
line segment bounds the variation by $O(h_T^{-a_{\mathrm{e}}}B_0)$.
The BV product rule applied to
$\int_0^1(\lambda'-\lambda)e^{\lambda^s}\dd s$ yields
\[
 \|e^{\lambda'}-e^\lambda\|_{\mathrm{BV}}
 \lesssim\eta h_T^{-a_{\mathrm{e}}}(1+B_0)^2
 \lesssim G^{-1/2}L^{20/3}h_T^{-4}.
\]
Here $n_0\le e^{3L}$, $h_T\le2^{D_2}$ and
$B_0\lesssim L^{10/3}(1+\log^+(1/h_T))$, since $K\lesssim L^{1/3}$.
The factor $h_T^{4-a_{\mathrm{e}}}$ absorbs both logarithms near zero.
No smallness of $\eta B_0$ is required.

More generally, let $A_{v,T}$ denote the contribution of $T$ to
$A_v$. On $F_{\mathrm{conc}}$, for $0\le\Re\zeta_i\le\mu$, Abel
summation and $\mathsf{OA}(3.18)$ imply
\[
 \|A_{v,T}\|\le L^8(1+\|\zeta\|_2)|q_T|h_T^4.
\]
The estimate from the root bounds the BV norm of the unmasked
coefficients by $C L^{4/3}(1+\|\zeta\|_2)h_T^{-4}$, while the
interval sums are bounded by $L^5h_T^8$. For $\|\zeta\|_2\le2L^2$
we obtain $\|A_v\|\le L^{11}n_v$ on $F_{\mathrm{conc}}$ for every node,
even on bad paths. For insignificant tops alone the bound improves
to $L^{11}e^{-L\log L}n_v$.

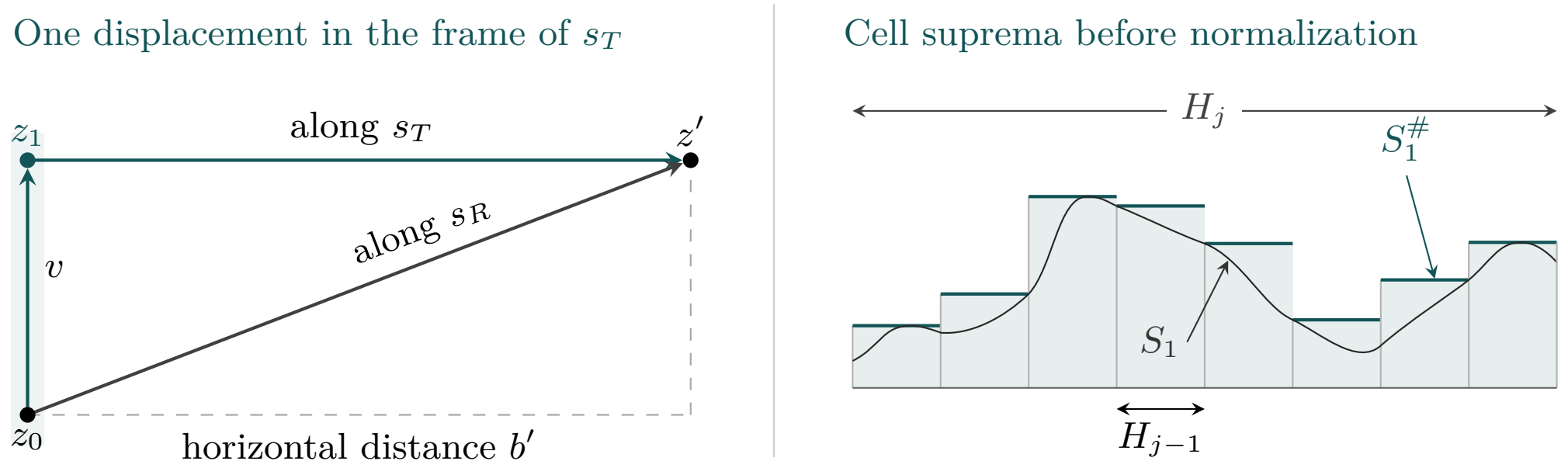
\begin{figure}[htbp]
\centering
\begin{tikzpicture}[font=\small,>=stealth]
 \node[anchor=west,text=accent] at (-.25,3.55) {One displacement in the frame of $s_T$};
 \fill[accent!7] (-.14,.06) rectangle (.14,2.72);
 \draw[black!35,dashed] (0,.32)--(5.65,.32);
 \draw[black!35,dashed] (5.65,.32)--(5.65,2.49);
 \draw[->,accent,thick,shorten >=2pt] (0,.32)--(0,2.49);
 \draw[->,accent,thick,shorten >=2pt] (0,2.49)--(5.65,2.49);
 \draw[->,black!75,thick,shorten >=2pt] (0,.32)--(5.65,2.49);
 \node[above,rotate=21] at (3.45,1.65) {along $s_R$};
 \node[above] at (2.85,2.5) {along $s_T$};
 \node[anchor=west] at (.02,1.56) {$v$};
 \fill (0,.32) circle (1.9pt) node[below] {$z_0$};
 \fill[accent] (0,2.49) circle(1.9pt) node[above] {$z_1$};
 \fill (5.65,2.49) circle (1.9pt) node[above] {$z'$};
 \node[below] at (2.825,.32) {horizontal distance $b'$};
 \draw[black!20] (6.36,-.04)--(6.36,3.82);
 \begin{scope}[shift={(7.03,0)}]
 \node[anchor=west,text=accent] at (-.2,3.55) {Cell suprema before normalization};
 \draw[<->,black!75] (0,2.91)--(6,2.91) node[midway,fill=white] {$H_j$};
 \foreach \x/\h in {0/1.08,1/1.35,2/2.18,3/2.1,4/1.78,5/1.13,6/1.47,7/1.79}{
  \fill[accent!10] ({.75*\x},.55) rectangle ({.75*\x+.75},\h);
  \draw[black!30] ({.75*\x},.55)--({.75*\x},\h);
  \draw[accent,thick] ({.75*\x},\h)--({.75*\x+.75},\h);
 }
 \draw[black!85] (0,.78)
 .. controls (.24,.90) and (.25,1.08)..(.50,1.08)
 .. controls (.58,1.08) and (.70,1.04)..(.75,1.02)
 .. controls (1,1.00) and (1.28,1.14)..(1.50,1.35)
 .. controls (1.71,1.58) and (1.75,2.18)..(2,2.18)
 .. controls (2.12,2.18) and (2.18,2.13)..(2.25,2.10)
 .. controls (2.5,2.0) and (2.77,1.86)..(3,1.78)
 .. controls (3.32,1.65) and (3.5,1.24)..(3.75,1.13)
 .. controls (3.98,1.02) and (4.3,.73)..(4.5,.91)
 .. controls (4.74,1.12) and (5.10,1.35)..(5.25,1.47)
 .. controls (5.44,1.63) and (5.5,1.79)..(5.70,1.79)
 .. controls (5.81,1.79) and (5.92,1.71)..(6,1.62);
 \draw[black!30] (6,.55)--(6,1.79);
 \draw[black!60] (0,.55)--(6,.55);
 \draw[<->] (2.25,.37)--(3,.37);
 \node[below] at (2.625,.38) {$H_{j-1}$};
 \draw[->,accent] (4.72,2.36) node[above] {$S_1^\#$}--(4.96,1.48);
 \draw[->,black!80] (2.85,.94) node[left,inner sep=1.5pt] {$S_1$}--(3.20,1.635);
 \end{scope}
\end{tikzpicture}
\caption{In the frame of slope $s_T$, a displacement along $s_R$ has coordinates
$(b',v)$ with $v=(s_R-s_T)b'$. The vertical move uses the estimate at
$z_0$. On the right, the eight cells illustrate how the fine-cell suprema
of $S_1$ form $S_1^\#$. Dividing by its mean on $I'$ produces $\Gamma_j$.}
\label{fig:motion5}
\end{figure}

Let $b'$ be the horizontal displacement along $s_R$ and let
$D_c(b')$ have diagonal entries $e^{i(s_R-t_c)\eta_\xi b'}$,
with $t_c$ the midpoint of $c$ and $\eta_\xi$ the carrier in
component $\xi$. For any level interval $I'$, the unweighted sum
$\sum_{s:T(s)=T,\ k_s\in I',\ k_s\ge h}\phi_s$ ranges over a
length interval since $k_s$ is monotone in $\ell_s$. We decompose
the displacement as in Figure~\ref{fig:motion5}. For the vertical
shift $(s_R-s_T)b'$ from the initial point, $\mathsf{OA}(3.18)$
bounds the demodulated change by $CL^5h_T^8 B/(b\sqrt G)$.
For the subsequent shift along $s_T$, the uniform bound
$\mathsf{OA}(3.19)$ limits the change to $CL^5h_T^8/(B^2\sqrt G)$
since $\ell_s\ge B^2w/\rho_{j+1}$ and the spatial weights remain
comparable. Replacing $s_T$ by $t_c$ in the phase introduces an
error of at most $CL^5h_T^8/\sqrt G$, while $q_T$ changes by
$O(LX^{-20}/\sqrt G)$. Each masked interval sum therefore differs
from its prediction by at most $CL^6 h_T^8/\sqrt G$. We apply Abel
summation to these differences with the displaced coefficients
and to the original sums with the coefficient differences.
Using the respective BV bounds $CL^{10/3}h_T^{-4}$ and
$CG^{-1/2}L^{20/3}h_T^{-4}$ and summing in $T$, we obtain
\begin{equation}\label{ht:motion}
 \|A'_c-D_c(b')A_c\|\lesssim G^{-1/2}L^{12} n_c.
\end{equation}
Only the initial point must lie in $F_{\mathrm{conc}}$.

For the prediction of \cite[Proposition 5.9 and Lemma 5.10]{HT},
let $I'$ be a marked mesh interval along $s_R$ with
$\inf_{I'}n_j>2$ and $I'\cap Z_\vartheta\ne\varnothing$.
For $z_0\in I'\cap Z_\vartheta$ we also use $I'$ for horizontal
displacements from $z_0$. With $J=J_j$, we define at $z_0$
\[
 \upsilon=u_j(z_0),\qquad l_c=n_c/n_J,\qquad
 X_c=n_c^{\mu-1}(A_c/L^{14}).
\]
If the path top remains eligible, let $a$ be its child and
$\widetilde X_a=X_a$. For each other child, we shorten $A_c/L^{14}$
radially to length $(\|A_c/L^{14}\|-2\varepsilon n_c)_+$ and
multiply by $n_c^{\mu-1}$ to obtain $\widetilde X_c$.
If eligibility ends, we shorten all the vectors.
Since $L^{-3}e^{-L\log L}<\varepsilon$, each nonzero
$\widetilde X_c$ except possibly the path vector has a significant
representative of precision at most $\rho_{j+1}/B^2$.
The parent has width at most $B\rho_{j+1}$, so by the count on
$Z_0$ a $\Delta$-separated selection, $\Delta=G^{3/4}\rho_{j+1}$,
has size at most $D/100+1$.

\begin{figure}[htbp]
\centering
\begin{tikzpicture}[font=\small,x=1cm,y=1cm,>=stealth]
 \node[anchor=west,text=accent] at (-.22,3.52) {Four children of one block};
 \draw[black!65] (0,2.59) rectangle (6.25,2.96);
 \draw[black!70,thick] (3.125,2.25)--(3.125,3.15);
 \foreach \u/\v/\i in {.390625/.5859375/1,2.9296875/3.125/2,3.125/3.3203125/3,5.6640625/5.859375/4}{
  \filldraw[fill=accent!20,draw=accent] (\u,2.59) rectangle (\v,2.96);
  \node at ({(\u+\v)/2+0.26*sign((\u+\v)/2-3.125)},2.14) {$c_{\i}$};
 }
 \draw[<->,black!65] (0,1.72)--(3.125,1.72);
 \draw[<->,black!65] (3.125,1.72)--(6.25,1.72);
 \node at (1.5625,1.4) {parent of $c_1,c_2$};
 \node at (4.688,1.4) {parent of $c_3,c_4$};
 \node at (3.125,.76) {$n_{c_i}=n_*,\quad (m_{c_i}/n_*)_{i=1}^4=(2,3,3,2)$};
 \node at (3.125,.19) {Only $c_2,c_3$ are within $\Delta$ across the boundary.};
 \draw[black!22] (6.7,0)--(6.7,3.72);
 \begin{scope}[shift={(8.0,0)}]
 \node[anchor=west,text=accent] at (-.88,3.52) {Consecutive intervals modulo one};
 \foreach \yy/\i in {2.8/1,2.15/2,1.5/3,.85/4}{
  \draw[black!18] (0,\yy)--(5.4,\yy);
  \node[left] at (-.08,\yy) {$c_\i$};
 }
 \foreach \u/\v/\yy/\col in {0/2.7/2.8/accent,2.7/4.5/2.15/black!63,4.5/5.4/1.5/black!63,0/.9/1.5/black!63,.9/3.6/.85/accent}{
  \draw[\col,line width=2.2pt] (\u,\yy)--(\v,\yy);
  \fill[\col] (\u,\yy) circle(1.75pt);
  \draw[\col,fill=white] (\v,\yy) circle(1.75pt);
 }
 \draw[black!50,->] (0,.39)--(5.66,.39);
 \draw[accent,dashed,thick] (1.35,.37)--(1.35,3.13);
 \foreach \xx/\s in {0/0,.9/{\frac16},1.35/{\frac14},2.7/{\frac12},3.6/{\frac23},4.5/{\frac56},5.4/1}
   \draw (\xx,.45)--(\xx,.33) node[below,font=\small,inner sep=1.2pt] {$\s$};
 \fill[accent] (1.35,2.8) circle(2.6pt) (1.35,.85) circle(2.6pt);
 \end{scope}
\end{tikzpicture}
\caption{In this selection example each child has mass $n_*$ and each immediate
parent has mass $2n_*$. Angular widths are schematic. The extra neighbor
reduces $\pi_c=n_c/m_c$ to $1/3$ for $c_2,c_3$. The interval for $c_3$
wraps around zero. The point $1/4$ selects $c_1,c_4$. No point selects
both $c_2,c_3$.}
\label{fig:circle5}
\end{figure}
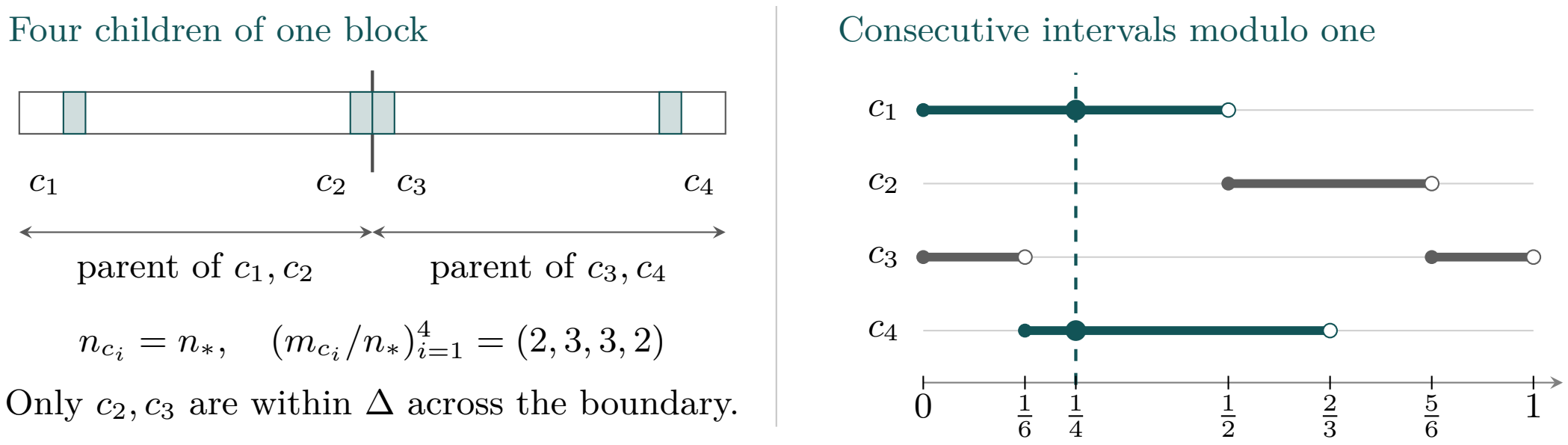

In angular order, we assign the children with $\widetilde X_c\ne0$
consecutive half-open intervals of lengths $\pi_c=n_c/m_c$ on the
line, retaining those whose projections modulo one contain a common
uniformly distributed point. Two children at interval distance
$<\Delta$ form a clique with all intervening children. For each member,
$m_c$ dominates the total clique mass by $\mathsf{OA}(5.7)$, including
neighbors outside its immediate parent (Figure~\ref{fig:circle5}).
Writing $N_{\mathcal C}=\sum_{c\in\mathcal C}n_c$ for the mass of
this clique, we have $\sum_{c\in\mathcal C}\pi_c\le
\sum_{c\in\mathcal C}n_c/N_{\mathcal C}=1$.
Its intervals are consecutive, so projection preserves disjointness
even in the equality case by the half-open convention. Thus the
selected children are separated and each $c$ is selected with
probability $\pi_c$.

For
\[
 F(b')=\sum_c l_c^{1-\mu}\lambda_c D_c(b')\widetilde X_c,\qquad
 \widetilde\beta=\frac{1+\|F(b')\|^{p_*}}
                       {1+\sum_c l_c\|\widetilde X_c\|^{p_*}},
\]
we recover $F$ by averaging the retained terms divided by $\pi_c$.
Let $\nu_{I'}$ be the convolution of the uniform law on the concentric
$(1+G^{-1/16})$ enlargement of the displacement interval with the
Schwartz density $s^{-1}\kappa(\cdot/s)$ of scale $s=H_jG^{-1/8}$
and Fourier radius $1/(4s)=G^{-1/8}\Delta/(4w)$. We take
$\kappa=|\psi|^2/\|\psi\|_2^2$ for a fixed nonzero Schwartz function
$\psi$ with $\supp\widehat\psi\subset(-1/8,1/8)$. In every selected
family the frequency separation in each coordinate is
$\gtrsim\Delta/w$ since $|\eta_\xi|\asymp1/w$. By Minkowski,
\eqref{ht:one} and Jensen, $\|F\|_{L^{p_*}(\nu_{I'})}$ is bounded by
\[
 \left(\sum_{c:\widetilde X_c\ne0} l_c\pi_c^{1-r_*}|\lambda_c|^{r_*}
                       \|\widetilde X_c\|^{r_*}\right)^{1/r_*}
 \le\left(\sum_c l_c\|\widetilde X_c\|^{p_*}\right)^{1/p_*},
\]
since $\pi_c^{1-r_*}|\lambda_c|^{r_*}=1$, $\sum_c l_c\le1$
and $r_*(1-\mu)=1$. In particular, $\int\widetilde\beta\dd\nu_{I'}\le1$.

\emph{Preserving the relative drop.}
To normalize the predicted numerator by its mean after taking
suprema on finer cells, we first separate the path contribution
as in $\mathsf{OA}(5.72)$. Primes denote actual values at
displacement $b'\in I'$. We write
\[
 X'_c=(n'_c)^{\mu-1}(A'_c/L^{14}),\qquad
 F_{\mathrm{act}}=\sum_c(l'_c)^{1-\mu}\lambda'_c X'_c,\qquad
 l'_c=n'_c/n'_J.
\]
As $p_*\mu=\alpha-1$, the definition of $V$ implies
$\beta_J^0=(1+\|F_{\mathrm{act}}\|^{p_*})/(1+\sum_c l'_c\|X'_c\|^{p_*})$.
When $a$ exists, let
\[
 Y=l_a^{1/p_*}X_a,\quad Y'=(l'_a)^{1/p_*}D_a(b')^{-1}X'_a,\quad
 C_a=l_a^{1-\alpha/p_*}(n_a/m_a)^\mu.
\]
Removing $D_a(b')$ from both sums and the scalar phases of
$\lambda_a,\lambda'_a$ from $F,F_{\mathrm{act}}$, respectively, leaves
$C_aY+Z_1$ and $C'_aY'+Z'_1$, where $C'_a$ uses the displaced
masses and $Z_1,Z'_1$ sum the remaining terms.
Without a path child, $\upsilon=1$ and we take
$Y=Y'=0$, $C_a=C'_a=1$, $Z_1=F$, $Z'_1=F_{\mathrm{act}}$.
Sums over $c\ne a$ then include every child.

The ratios $l'_c/l_c$ equal $1+O(G^{-1/2})$, and
$\lambda'_c/\lambda_c=1+O(L^3G^{-1/2})$ by the ratio estimate
over at most $K$ transitions. When $a$ exists,
$1-\upsilon=l_a\le n_a/m_a\le1$ since $m_a\le n_J$, whence
$0\le1-C_a\lesssim\upsilon$ and
$|C'_a-C_a|\lesssim G^{-1/2}\upsilon$ by the same estimate.
By \eqref{ht:motion} and $\|A_c/L^{14}\|\le L^{-3}n_c$,
\[
 \|(l'_c/l_c)^{1/p_*}X'_c-D_c(b')X_c\|
 \lesssim G^{-1/2}L^{-2}n_c^\mu.
\]
Since $2\varepsilon$ dominates $CG^{-1/2}L^{-2}$, we have
$(l'_c/l_c)^{1/p_*}\|X'_c\|\ge\|\widetilde X_c\|$ for $c\ne a$, so
\[
 R'_1:=\sum_{c\ne a}l'_c\|X'_c\|^{p_*}
 \ \ge\ R_1:=\sum_{c\ne a}l_c\|\widetilde X_c\|^{p_*}.
\]
As $l_c^{1-\mu}n_c^\mu=l_c n_J^\mu$ and $n_J\le e^{3L}$, each
term in $Z_1$ has norm at most $K_*l_c$ and changes by at most
$C\varepsilon K_*l_c$, including the change of scalar phase.
From $\sum_{c\ne a}l_c\le\upsilon$ we deduce
\[
 \|Y\|\le K_*,\quad \|Z_1\|\le K_*\upsilon,\quad
 \|Y'-Y\|\lesssim\varepsilon K_*,\quad
 \|Z'_1-Z_1\|\lesssim\varepsilon K_*\upsilon.
\]
The unprimed bounds hold on the whole prediction line.

Let $\mathcal K=p_*K_*^2\le G^{1/250}$ and
\[
 x=\|Y\|^2,\quad d=\|C_aY+Z_1\|^2-x,\quad
 f(t)=\log(1+t^{p_*/2}),\quad T=f(x+d)-f(x).
\]
The primed data define $x',d',T'$ analogously.
From $d=(C_a^2-1)x+2C_a\Re\langle Y,Z_1\rangle+\|Z_1\|^2$ we obtain
\[
 |d|\lesssim K_*^2\upsilon,\qquad
 |d'-d|\lesssim\varepsilon K_*^2\upsilon,\qquad
 |x'-x|\lesssim\varepsilon K_*^2.
\]
Since $p_*\ge4$, we have $|f'|\le p_*$ and $|f''|\lesssim p_*^2$
on $[0,\infty)$. Comparing $T=d\int_0^1 f'(x+sd)\dd s$ with its
primed counterpart yields
\[
 |T|\lesssim \mathcal K\upsilon,\qquad |T'-T|\lesssim\varepsilon \mathcal K^2\upsilon,
 \qquad h_+=(f(x')-f(x))_+\lesssim\varepsilon \mathcal K.
\]

Let $S_1=e^T$, $q=R_1e^{-f(x)}$ and $q'=R'_1e^{-f(x')}$.
By the bound on $\widetilde\beta$ and $R_1'\ge R_1$,
\[
 \beta_J^0=\frac{e^{T'}}{1+q'},\qquad
 \int S_1\dd\nu_{I'}\le 1+q,\qquad q'\ge e^{-h_+}q.
\]
With $A=C\mathcal K\upsilon$ we have $|T|\le A$ on the line.
Let $S_1^\#$ equal the supremum of $S_1$ on each $H_{j-1}$ subcell
as in Figure~\ref{fig:motion5}, and let $M=\av_{I'} S_1^\#$.
After removal of the path phase, all frequencies of $Z_1$ are
$O(\rho_j/w)$, a bound valid also without a path child.
Termwise differentiation shows that
$\|\partial_{b'}Z_1\|\lesssim K_*\upsilon\rho_j/w$ and hence
$|\partial_{b'}T|\lesssim A\rho_j/w$ since $Y$ is fixed. As
$H_{j-1}\rho_j/w=G^{-1/2}$ even for $j=0$, we have
$S_1\ge e^{-\delta_1}S_1^\#$ on $I'$ with $\delta_1=CA G^{-1/2}$.

We treat the change of denominator and the kernel tails together.
Let $\sigma_{I'}$ denote uniform probability on $I'$. The Schwartz
tail estimate beyond $G^{1/16}/2$ in scaled coordinates implies
$\nu_{I'}\ge(1-\tau)\sigma_{I'}$, $0\le\tau\lesssim G^{-1/16}$.
Since $S_1\ge e^{-A}$ on the whole line,
\[
 1+q'\ge (1-e^{-h_+})+e^{-h_+}\int S_1\dd\nu_{I'}
 \ge (1-e^{-h_+})+e^{-h_+}(1-\tau)e^{-\delta_1}M+e^{-h_+}\tau e^{-A}.
\]
The last expression is a convex combination of $1,e^{-\delta_1}M$
and $e^{-A}$. By concavity of the logarithm and $\log M\le A$,
\[
 \log(1+q')\ge e^{-h_+}(1-\tau)(\log M-\delta_1)-e^{-h_+}\tau A
 \ge \log M-\delta_1-(h_++2\tau)A.
\]
The factor $A$ multiplying $h_+$ preserves the relative drop.
Let $\Gamma_j=S_1^\#/M$. Since $u_j\ge\upsilon/2$ on $I'$ by
mass comparison, for large $L$
\[
 \beta_J^0\le e^{G^{-1/128}u_j}\Gamma_j,\qquad \av_{I'}\Gamma_j=1.
\]
Indeed, $\varepsilon\mathcal K^2+\mathcal K G^{-1/16}=o(G^{-1/128})$.

On marked cells meeting $Z_\vartheta$ with $\inf_{I'} n_j\le2$
we take $\Gamma_j=1$. Comparing $n_j$ and its positive drop
across the cell yields $n_j\le3$, $h_j^*\ge e^{-CG^{-1/2}}\ge1/2$
and $u_j\ge1/6$. On $F_{\mathrm{conc}}$ the amplitude bound implies
$\|\sum_c\lambda_c A_c\|\le L^{11}n_j$, hence
\[
 \log\beta_{J_j}^0\le L^{-3p_*}n_j^{\alpha-1}
                 \le 54L^{-3p_*}u_j.
\]
The lower bound on $h_j^*$ holds on every marked cell.
We set $\Gamma_j=1$ on unmarked cells and cells missing $Z_\vartheta$.
By \eqref{ht:drops}, the total logarithmic error in the marked
predictions beyond $\sum\log\Gamma_j$ is
$O(L(G^{-1/128}+L^{-3p_*}))=o(1)$.

\subsection{Summing residuals and recovering a root}\label{sec:residual}
To bound the logarithmic error uniformly on good paths in
$Z_\vartheta$, we treat marked steps individually and group
consecutive unmarked steps, whose number the mass cannot control.

\emph{Marked steps.} Let $A_j=A_{J_j}$.
By \eqref{ht:energy5}, $\log V(n,\cdot)$ has Lipschitz constant
$p_*L^{-14}n^{-a'}$, $a'=1-\mu$, so
\[
 \log\beta_{J_j}-\log\beta_{J_j}^0
 \le p_* L^{-14} n_j^{-a'}\|B_{J_j}\|.
\]
In $\mathsf{OA}(6.5)$ the blocks have disjoint lists of lengths
of size $O(1+\log B)$ each. The transition coefficients have modulus
at most one, and $|q_T|h_T^{-\mu/K}\lesssim1$ by the mask tail
and $|q_T|\le1$. The angular restriction in $\mathsf{OA}(3.1)$
holds since $|\theta_s-s_R|\le Cd_s+\rho_j\lesssim B^3d_s$.
For $\ell_s\le l_R$ we use the error sum and main square function
on a good path, applying Cauchy--Schwarz within each block.
Eligibility of $R$ at the block endpoint forces
$d_R\le\rho_{j+1}/B^2<d_s$, so lengths exceeding $l_R$ occur
only in the final block. Applying $\mathsf{OA}(3.4)$ with each
such length as its own reference, we obtain on a good path
\[
 \left(\sum_j\|B_{J_j}\|^2\right)^{1/2}
 \lesssim L^5(1+\sqrt{1+\log B})+1+\log B\lesssim L^{11/2}.
\]

\emph{Unmarked steps.}
Let $[e,f)$ be a maximal run of unmarked active indices.
Since $h_j^*<1$ throughout, $n_f>1$ and every significant top
remains in the path child, its weight being at least one.
By the bound for insignificant tops, the departing part of $A_j$
has norm at most $Ce^{-L}h_j^*$. Subtracting $\lambda_j A_{j+1}$
from the surviving terms leaves the packets with
$i_j\le k_s<i_{j+1}$ whose tops lie in the path child.
These are precisely the terms of $\mathsf{OA}(5.42)$ for this
block with their coefficients restored.
Let $A_i^*=(\prod_{i\le j<f}\lambda_j)A_f$ with the path coefficients,
$V_i=V_{J_i}$, $V_i^*=V(n_i,A_i^*)$ and $W_i=\log(V_i/V_i^*)$.
Since $|\lambda_i|\le1$ and $\alpha-p_*<0$,
$V_i^*\le h_i^*+V_{i+1}^*$, while $D_{J_i}\ge h_i^*+V_{i+1}$.
For $\theta_i=V_{i+1}^*/(h_i^*+V_{i+1}^*)$ we have
$\theta_i\ge n_{i+1}/n_i=1-u_i$. By concavity,
$\log(1-\theta_i+\theta_i e^{W_{i+1}})\ge\theta_i W_{i+1}$, so
\[
 \log\beta_{J_i}\le W_i-\theta_i W_{i+1},\quad 1-u_i\le\theta_i\le1,
 \qquad
 \sum_{e\le i<f}\log\beta_{J_i}
 \le |W_e|+\sum_{e\le i<f}u_i|W_{i+1}|
\]
since $W_f=0$. As above,
$|W_i|\le p_*L^{-14} n_i^{-a'}\|A_i-A_i^*\|$.

Two variations enter the estimate for each suffix. From its
initial index the surviving tops follow $R$ through their stopping
levels, so the scalar in $\mathsf{OA}(6.15)$ is common to all
terms at each level. As in \cite[Lemma 6.2]{HT}, its modulus is
at most one and its total variation is bounded by
\[
 \big(\mu/K+K(\mu+L^2)\big)
       \log n_{\mathrm{root}}\lesssim L^4
\]
by $\mathsf{OA}(5.21)$ applied from the root. Let $\Lambda_{e,f}$
be the largest norm of an interval sum of $q_{T(s)}\phi_s$ over
$i_e\le k_s<i_f$ in the fixed family $\mathsf{OA}(5.42)$.
Monotonicity of $k_s$ in length makes the maximizing intervals
for distinct runs disjoint. A single Hilbert-valued $3$-variation
estimate from \cite[Lemma 5.6]{HT} and Abel summation yield, respectively,
\[
 \Big(\sum_{[e,f)}\Lambda_{e,f}^3\Big)^{1/3}\le L^5,\qquad
 \|A_i-A_i^*\|\lesssim L^4\Lambda_{e,f}+e^{-L}(n_i-n_f).
\]
For the $\Lambda_{e,f}$ term we sum the weights in the bound for $W_i$.
By concavity, $1-t^{a'}\ge a'(1-t)$ on $[0,1]$, so with $t=n_{i+1}/n_i$,
\[
 n_e^{-a'}+\sum_{e\le i<f}u_i n_{i+1}^{-a'}
 \le n_e^{-a'}+\frac{n_f^{-a'}-n_e^{-a'}}{a'}
 \le n_f^{-a'}/a'.
\]
For the tail, $n_i^{-a'}(n_i-n_f)\le n_i^\mu\le e^{3\mu L}$.
At $e$ we retain the extra factor
$1-n_f/n_e=1-\prod_{j=e}^{f-1}(1-u_j)\le\sum_{j=e}^{f-1}u_j$.
The logarithmic contribution of the run is therefore at most
\[
 Cp_*L^{-14}\Big(L^4\Lambda_{e,f}n_f^{-a'}
       + e^{-L+3\mu L}\sum_{j=e}^{f-1}u_j\Big)
\]
regardless of its length.

\begin{figure}[htbp]
\centering
\begin{tikzpicture}[font=\small,>=stealth,x=1.96cm,y=1cm]
 \foreach \a/\b in {1/3,4/6}{
  \fill[accent!8] (\a,.98) rectangle (\b,2.07);
  \draw[accent,thick] (\a,.91)--(\a,.75)--(\b,.75)--(\b,.91);
 }
 \node[anchor=east] at (-.21,1.44) {$n_j$};
 \node[anchor=east] at (-.21,2.47) {$j$};
 \foreach \k/\x in {0/6,1/4.5,2/4.2,3/4,4/2.6,5/2.3,6/1.9}{
   \node[text=black!70] at (\k,2.47) {$\k$};
   \node[fill=white,inner sep=1.8pt] at (\k,1.44) {$\x$};
 }
 \foreach \a/\b in {0/1,3/4}{
    \draw[->,very thick] (\a+.17,1.44)--(\b-.2,1.44);
    \node at (\a+.5,1.91) {marked};
 }
 \foreach \a/\b in {1/2,2/3,4/5,5/6}{
    \draw[->,accent,thick,dashed] (\a+.2,1.44)--(\b-.2,1.44);
 }
 \node[text=accent] at (2,1.91) {unmarked run $[1,3)$};
 \node[text=accent] at (5,1.91) {unmarked run $[4,6)$};
 \node[text=accent] at (2,.37) {$m=n_3=4$};
 \node[text=accent] at (5,.37) {$m=n_6=1.9$};
 \draw[black!65] (6,1.44) circle[radius=.35cm];
 \node[right] at (6.21,1.44) {stop};
\end{tikzpicture}
\caption{An example of the two lists. The marks use $\sup_{I'} h_j^*\ge1$, and the
masses are evaluated at one point. Solid arrows contribute starting masses
$(6,4)$ and dashed runs contribute final masses $(4,1.9)$. The repeated
$4$ explains why spacing is used within each list.}
\label{fig:mass6}
\end{figure}
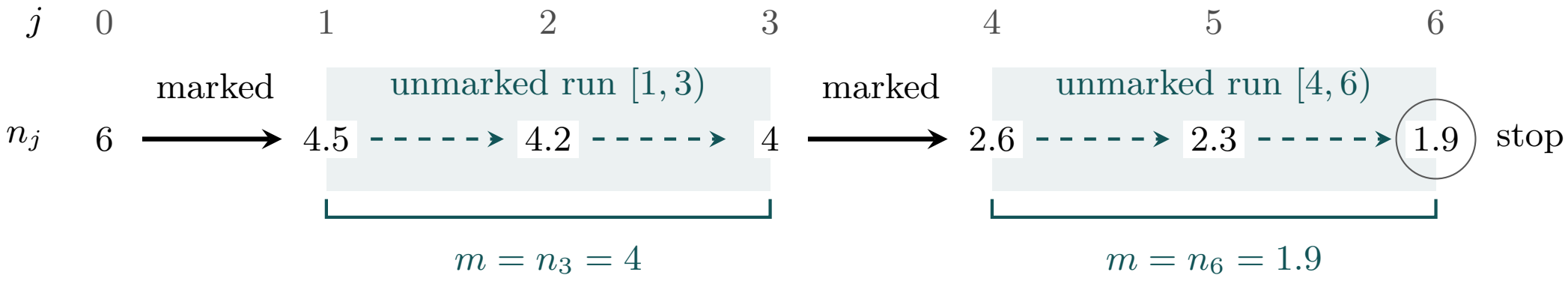

\emph{Summation.}
We form two lists of pairs $(m,E)$ as in Figure~\ref{fig:mass6}.
For each marked step and each maximal unmarked run we record, respectively,
\[
 (n_j,\|B_{J_j}\|),\qquad (n_f,L^4\Lambda_{e,f}).
\]

All masses exceed one. In each list an intervening marked step
separates consecutive masses by at least $1/2$. Hence
$\sum m^{-3a'/2}\lesssim1$ since $a'\ge11/12$. By the residual
estimates and $\ell^2\subset\ell^3$, $\|(E)\|_{\ell^3}\lesssim L^9$.
H\"older's inequality bounds the logarithmic error beyond the predictions by
\[
 Cp_*L^{-14}\left(\sum m^{-a'}E
       +e^{-L+3\mu L}\sum_{j\ {\mathrm{active}}}u_j\right)=o(1).
\]
For large $L$ the active product on good paths is thus at most
twice the product of the $\Gamma_j$. It follows that
\begin{equation}\label{ht:goodpath}
 \int_{Z_\vartheta\cap\{R\ {\mathrm{good}}\}}
 h_R\prod_{J\ {\mathrm{active\ on}}\ R}\beta_J
 \le 4\int h_R.
\end{equation}
At inactive points $\Gamma_j=1$ by the infimum condition, so
the majorant extends to the whole line using every block in the
fixed list. As in $\mathsf{OA}(6.22)$--$(6.24)$, the meshes are
nested with a common origin, including the initial finer mesh
$H_{-1}=w/(\rho_0\sqrt G)$. Eligibility at the start of each block
ensures $H_j/l_R\le1/(B\sqrt G)$ even in the terminal block.
We therefore replace $h_R$ by its average on the largest mesh
within a factor of $\exp(D_2/(K_0 B\sqrt G))$. Averaging from the
smallest mesh upwards replaces each $\Gamma_j$ by a mean at most
one since later factors are constant on each $H_j$ cell.
The auxiliary functions may be chosen line by line. Tonelli's
theorem then applies to the original measurable product.

\emph{From paths to a root.}
At a point of $Z_\vartheta$, each active node satisfies
$D_J=n_J-\sum_c n_c+\sum_c V_c$, hence $D_J\ge n_J>2$
and $D_J\ge V_c$ for every child.
From an active root $v$ we expand $V_J=\beta_JD_J$ until a mass
stop or loss of eligibility. The difference $n_J-\sum_c n_c$
accounts for exiting tops, so each top $R$ contributes once and
\[
 V_v=\sum_{R\ {\mathrm{in}}\ v}h_R e_R
       \prod_{J\ {\mathrm{active\ on}}\ R}\beta_J,\qquad
 e_R=\begin{cases}
  1&\text{on loss of eligibility},\\
  V_c/n_c&\text{at a mass stop in }c.
 \end{cases}
\]
As $Z_\vartheta\subset F_{\mathrm{conc}}$, the amplitude bound holds
even on bad paths. At a mass stop it implies
$e_R\le1+L^{-3p_*}2^{\alpha-1}\le2$.
For any path with last active node $J_s$,
\[
 \prod_{j=0}^s\beta_{J_j}
 =\frac{V_v}{D_{J_s}}\prod_{j=0}^{s-1}\frac{V_{J_{j+1}}}{D_{J_j}}
 \le V_v/2.
\]
By \eqref{ht:translation} the bad paths contribute at most
$e^{-L}V_v$. We absorb this term and apply \eqref{ht:goodpath}
to the good paths. For a stopped root the same amplitude bound
on $F_{\mathrm{conc}}$ implies $V_v\le2n_v$ directly. Since
$\sum_R\int h_R\lesssim X^{44} S$, we obtain
$\int_{Z_\vartheta}V_v\lesssim X^{44}S$. Taking the $p_*$-th root
in \eqref{ht:energy5} restores a single factor $L^{14}$, whence
\begin{equation}\label{ht:vertices5}
 \|n_v^{\alpha/p_*-1}A_v(\zeta)\|_{L^{p_*}(Z_\vartheta)}
 \lesssim L^{14}X^{44/p_*} S^{1/p_*}\lesssim L^{14}S^{1/p_*}
\end{equation}
for every root and all the indicated vertices.

\subsection{The central sum and recovery of the adjoint}\label{sec:center5}
\noindent\emph{Completion of the proof of Proposition~\ref{ht:split}.}
For a nonempty root $v$ we interpolate on a bounded domain. Let
\[
 F_v(\zeta)=n_v^{\alpha/p_*-1} A_v(\zeta),\qquad
 H(\zeta)=\exp\Big(\sum_\sigma\zeta_\sigma^2\Big)F_v(\zeta)
\]
on $\Re\zeta_\sigma\ge0$, $\sum_\sigma\zeta_\sigma=\mu$,
$y=\|\Im\zeta\|_2\le L^2$, with norms in $L^{p_*}(Z_\vartheta)$.
The damping factor has modulus at most $e^{\mu^2-y^2}$.
When only one real part is positive, \eqref{ht:vertices5} implies
$\|H\|_{p_*}\lesssim L^{14} S^{1/p_*}$. On $y=L^2$ we use
$\|A_v\|\le L^{11}n_v$, $n_v\le e^{3L}$ and $\int n_v\lesssim X^{44}S$
to obtain
\[
 \|H\|_{p_*}\lesssim L^{11} e^{\mu^2-L^4+3\mu L}(X^{44}S)^{1/p_*}.
\]
If $y<L^2$ and coordinates $i,j$ have positive real parts,
we vary $\zeta$ along $\zeta+z(e_i-e_j)$. The constraints
$-\Re\zeta_i\le\Re z\le\Re\zeta_j$ and
$\|\Im\zeta+(\Im z)(e_i-e_j)\|_2\le L^2$ define a closed rectangle
with $0$ in its interior. The imaginary norm reaches $L^2$ on
horizontal edges and one more real part vanishes on vertical
edges. Pairing with any dual unit vector allows us to apply the
scalar maximum principle. Analyticity and continuity follow from
finiteness of the sums and the $L^{p_*}$ majorant
$C L^{11}n_v^{\alpha/p_*}$. Induction on the number of positive
real parts preserves the constant. At $\zeta^{\mathrm{c}}=(\mu/K,\ldots,\mu/K)$ we obtain
$\|F_v(\zeta^{\mathrm{c}})\|_{p_*}\lesssim L^{14}S^{1/p_*}$.

Let $\xi_*=1-\alpha/p_*+\mu/K>0$, so that
$1/r_+=1/p_*+\xi_*/2$. For $\mathcal W_\vartheta
=\sum_{v\ {\mathrm{root}}}n_v^{\mu/K}A_v(\zeta^{\mathrm{c}})$, H\"older's
inequality, \eqref{ht:stripcount} and the bounded number of roots imply
\begin{equation}\label{ht:phase}
 \|\ind_{Z_\vartheta}\mathcal W_\vartheta\|_{r_+}
 \lesssim L^{14}X^{54\xi_*+10/p_*}|E_0|^{1/r_+}
 \le L^{14}X^{54}|E_0|^{1/r_+}.
\end{equation}

By $\mathsf{OA}(5.19)$ this sum differs from $P_q$ only through
the boundary mass ratios. As in the proof of Lemma 7.3 of \cite{HT},
we claim that
$\E_\vartheta\|P_q-\mathcal W_\vartheta\|\le L^{C}\epsilon n$
on $Z_0$, where $\epsilon=4G^{-1/4}$, uniformly in depth. For a top $T$
let $M_i(t)=\sum h_U$ over $|s_U-s_T|\le t d(i)$ and
$d_U\le d(i)/B^2$, and let $a_i=\log(M_i(\epsilon)/h_T)$ for
$i<k_T$ and zero thereafter. Apart from a null set of endpoint
coincidences, $\mathsf{OA}(7.6)$ bounds the boundary loss by
$\log(M_i(\epsilon)/M_i(t))$ when the normalized distance to the
nearer boundary is $0<t<\epsilon$. The loss vanishes for
$t>\epsilon$. With $r=\lceil\log_G(\epsilon/t)\rceil$, both radius
and precision threshold contract, so for $i<k_T$ the logarithm
is at most $a_i-a_{i+r}$, even if $i+r\ge k_T$. Each distance has
density two on $[0,1/2]$. Telescoping bounds the expected sum by
\[
 2\log(n/h_T)\int_0^\epsilon\lceil\log_G(\epsilon/t)\rceil\dd t
 =\frac{2\epsilon}{1-G^{-1}}\log(n/h_T).
\]
This requires no independence across levels.
By cancellation, the central multiplier of $q_{T(s)}\phi_s$ is
$\kappa_s=\prod_{i<k_s}(n_{v_i}/m_{v_{i+1}})^{\mu/K}$.
Hence $1-\kappa_s$ is monotone in packet length at each top and
bounded by $\mu/K$ times the sum of boundary losses for $i<k_T$.
The claim follows by Abel summation, since the suffix sums in
$\mathsf{OA}(3.18)$ carry the factor $h_T^8$ and
$\sum_T h_T^8\log(n/h_T)\lesssim n(1+\log^+ n)\lesssim Ln$.

Restricting all sums to $\cD$, we define
\begin{align*}
 P_{\mathrm{exc}}&=\E_\vartheta\ind_{\cD\setminus Z_\vartheta} P,\qquad
 P_+=\E_\vartheta\ind_{Z_\vartheta}\mathcal W_\vartheta,\\
 P_2&=P_{\mathrm{low}}+\E_\vartheta\ind_{Z_\vartheta}
                  \big((P-P_q)+(P_q-\mathcal W_\vartheta)\big).
\end{align*}
For finite data the angular assignments change at only finitely
many translations. Since $P_{\mathrm{exc}}$ involves only the unmasked
$P$, \eqref{ht:unmasked}, \eqref{ht:excluded} and \eqref{ht:translation}
bound its $L^1$ norm by
$CL(X^5e^{-9L/2}+X^{54}e^{-3L})|E_0|\lesssim e^{-5L/2}|E_0|$.
The $P_+$ estimate follows from \eqref{ht:phase}. For $P_2$ we
bound the expected absolute boundary error on the larger fixed
set $Z_0$. By \eqref{ht:stripcount} its $L^2$ norm is at most
$CL^C G^{-1/4}X^{54}\sqrt{|E_0|}$. Together with \eqref{ht:mask}
and \eqref{ht:unmasked} this proves \eqref{ht:splitbounds}, since
$\log X=o(\log G)$.\hfill$\square$

\begin{proof}[Proof of Theorem~\ref{ht:alllogs}]
Since $L/2\le\log N\le2L$, only the middle term in
\eqref{ht:three5} remains to be bounded by $O(X^{-1})$.
In row I, $\delta_*L/2\gtrsim_Q\sqrt L/\log L$, while in row II,
$\delta_*L/2\ge2^{18}U_L$. Row I therefore permits
$A(L)\lesssim_Q L^{-Q}$ for each fixed $Q>2$, and we apply
Lemma~\ref{ht:return} with $Q=\max(3,m+9/10)$.
In row II the same lemma yields the asserted exponential decay
in $J^{1/3}$, since $b\tau_0\lesssim e^{-(1/10-1/1000)L}$
and $1+\log b=O(L)$. Its proof also covers bounded and negative $L$.
\end{proof}

\begin{remark}
For row II one can instead use \cite[Proposition 4.1]{HT}
with $c_{\mathrm{ph}}=2^{-60}$ and $X=\exp(2^{-99}U_L)$.
Then $c_{\mathrm{ph}}/\log(2D)\ge2^{39}/(41U_L)$ as before and $X$
still dominates every fixed power of $L$. Only the constant in
the exponential rate decreases.
\end{remark}

\section{The full upper range and the radius}\label{ht:global}
\begin{proof}[Proof of Theorem~\ref{ht:full}]
Section~\ref{exsharp} proves sharpness. A dilation reduces the upper
bound to $R=H=1$.

\emph{Short times for normalized graphs.}
For $|u|\le1$ and $\Lip(u)\le2$, we choose $0<a_1<a_*$ with
$3a_1\le b_0$ and $6a_1\le1/100$. Then \eqref{ht:weakinput} on strips
of width $3a_1$ requires only the local weak estimate. For $0<r<a\le a_1$,
Theorems~\ref{ht:alllogs} and~\ref{ht:endpointth} apply on each such
strip with $m>(p+2)/4$. For $p<372/5$, Corollary~\ref{ht:finite}
already permits $m=191/10$.

We partition $\R$ into intervals $I$ of length $a_1$. On $I\times\R$
the transform depends only on $f$ restricted to $3I\times\R$.
Since the triples have bounded overlap, summing the $p$-th powers proves
the global short-time estimate. The charts in Section~\ref{charts} and
the long-time estimate in Section~\ref{critrad} recover the full radius
for unit fields. Section~\ref{compression} extends the bound to all
slopes satisfying \eqref{lip}.

\emph{Norm convergence.}
For $f\in C_c^\infty(B(0,D))$, let $z=(x,y)$ and
$\theta=w(z)/|w(z)|$. Pairing opposite parameters, we obtain
\[
 H^w_{r,a}f(z)=\int_{r|w(z)|}^{a|w(z)|}
 \frac{f(z-s\theta)-f(z+s\theta)}s\dd s.
\]
The quotient is $O_f((1+s)^{-1})$ by the mean value theorem and
boundedness. Within the integration range it vanishes unless $\big||z|-s\big|\le D$ and
$|x|\le D+a$, since $|w_1|\le1$. The allowed $s$ form a set of
length at most $2D$. Thus $C_{f,D}\ind_{\{|x|\le D+a\}}/(1+|y|)$
dominates the absolute integral and belongs to $L^p$ for $p>1$.
Dominated convergence proves the assertion for smooth functions.
The uniform bound \eqref{ht:strong} extends it by density.
\end{proof}

\begin{remark}
At $p=2$ the odd kernel admits a shorter argument. For unit fields
we normalize to $R=1$ and apply \cite[Theorem~1.1]{HT} to Schwartz
functions. Subtracting two truncations with the common outer radius
of that theorem handles short times, and \eqref{flow} handles longer
times. For each positive inner cutoff, \eqref{flow} also identifies the
extension by density with the integral. Section~\ref{compression}
then treats graphs. Neither this argument nor its extension to
hyperplanes in Section~\ref{higher} requires the logarithmic estimates
or the positive maximal theorem.
\end{remark}

\begin{remark}
The constants in the band argument need not remain bounded as $p\to\infty$.
A selector depending on $y$ would enter the narrow-bin commutator
in Section~\ref{ht:powers} and the random-sign commutator of Section~\ref{ht:hard}.
For graphs a lower cutoff depending only on $x$ commutes with
vertical projections. Theorem~\ref{ht:main} permits it under
\eqref{ht:rw} for some $1<q<2$.
We do not deduce an unrestricted pointwise maximal truncation
estimate or almost everywhere convergence for arbitrary $L^p$ data.
\end{remark}

\section{Subspace averages and singular integrals on hyperplanes}\label{higher}
\subsection{Reduction to lines}
We return to the radius $H$ and plane dimension $m$ of the introduction.
Let $n=m+d$ with $m,d\ge1$ and $1<p<\infty$. A local bound for
$(n,m)$ means $\|M_H^Wf\|_p\le C\|f\|_p$ whenever $HL_W\le c$,
where $c,C>0$ depend only on $n,m,p$. We use $\sigma_x$, $\mu$ and
the two line operators in any codimension. In graph coordinates
the integrals of nonnegative Borel functions are Borel. Increasing
rational radii recover the ball integrals. Applying the maximal bound
to indicators of null sets then ensures independence of representatives.

\begin{proposition}\label{reduction}
A local $L^p$ bound for $(n,m)$ is equivalent to one for $(d+1,1)$.
\end{proposition}
\begin{proof}
We first transfer a line estimate to $L^p(\mu)$ for either
$D=\MM_H$ or $D=\HH_{r,a}$, with $0<r<a\le H$ fixed in the latter case.
The signed transfer assumes a separate fixed-truncation estimate
for Lipschitz unit directions on the slices. We may start that
argument with smooth compactly supported data.
On each of finitely many charts covering $G(n,m)$ we write
$W(x)=\operatorname{graph}B(x)$ over a fixed $m$-plane $E$, with
$\|B(x)\|\le1$. For unit $u\in E$ and $w\in E^\perp$, let
$U=(u,B(x)u)$ and $V=(-B(y)^*w,w)$. As $U\in W(x)$,
$V\perp W(y)$ and both lengths are at most $\sqrt2$,
\[
 |\langle (B(x)-B(y))u,w\rangle|
 =|\langle(P_{W(x)}-P_{W(y)})U,V\rangle|\le 2L_W|x-y|.
\]
For $\theta\in S(E)$ let $v_\theta(x)=(\theta,B(x)\theta)/\lambda$,
where $\lambda=|(\theta,B(x)\theta)|$. To compute the angular density
we average $G(z/|z|)$ over the unit ball of $W(x)$. In the coordinates
$z=t(\theta,B(x)\theta)$ the radial integral is
$\int_0^{1/\lambda}t^{m-1}\dd t=\lambda^{-m}/m$. Hence
\begin{equation}\label{angular}
 \int G\,\dd\sigma_x=\int_{S(E)}G(v_\theta(x))J_x\lambda^{-m}
 \dd\sigma_E(\theta),\qquad
 J_x=\sqrt{\det(I+B(x)^*B(x))}\le 2^{m/2},
\end{equation}
where $\sigma_E$ is probability surface measure.

\begin{figure}[htbp]
\centering
\begin{tikzpicture}[font=\small,x=1cm,y=1cm,>=stealth,every node/.style={inner sep=1.8pt}]
\begin{scope}[x=1cm,y=1cm]
\def\sliceedge{(-1.788854,-1.3) rectangle (1.788854,1.3)}
\def\graphedge{(-2.8675,-.479)--(1.6325,1.771)--(2.8675,.479)--(-1.6325,-1.771)--cycle}
\fill[black!6] \sliceedge;
\fill[accent!12] \graphedge;
\begin{scope}
 \clip \sliceedge;
 \fill[accent!21] \graphedge;
\end{scope}
\draw[accent!85] \graphedge;
\draw[black!75,densely dashed] \sliceedge;
\draw[accent,line width=1.2pt] (-1.788854,-.894427)--(1.788854,.894427);
\foreach \s in {-1,1} \fill[accent] ({1.788854*\s},{.894427*\s}) circle (1.3pt);
\fill (0,0) circle (1.5pt) node[below right=1pt] {$x$};
\node at (-.98,.95) {$x+V_\theta$};
\node[accent,rotate=26.565] at (-1.00,-.12) {$x+W(x)$};
\end{scope}
\begin{scope}[shift={(7.36,0)}]
\draw[->,black!65] (-2.25,0)--(2.37,0) node[right] {$\theta$};
\draw[->,black!65] (0,-1.36)--(0,1.47) node[above] {$E^\perp$};
\draw[black!55,densely dashed] (-1.788854,-.894427)--(-1.788854,0)
 (1.788854,.894427)--(1.788854,0);
\draw[accent,line width=1.2pt] (-1.788854,-.894427)--(1.788854,.894427);
\fill (0,0) circle (1.6pt) node[below right=1pt] {$x$};
\foreach \s in {-1,1}
 \draw[accent,line width=.8pt] ({1.788854*\s-.045},{.894427*\s+.09})--
  ({1.788854*\s+.045},{.894427*\s-.09});
\node[below] at (1.788854,-.03) {$r/\lambda$};
\node[above] at (-1.788854,.03) {$-r/\lambda$};
\node[accent,above right] at (1.788854,.894427) {$x+r v_\theta$};
\node[accent,below left] at (-1.788854,-.894427) {$x-r v_\theta$};
\end{scope}
\end{tikzpicture}
\caption{For $m=2$ in $\R^3$, the intersection of $x+W(x)$ with $x+V_\theta$ is
$x+\R v_\theta$. The segment $[x-rv_\theta,x+rv_\theta]$ appears in an
oblique projection (left) and in orthonormal slice coordinates (right).
Here $B(x)\theta=1/2$ and $r=2$, hence $r/\lambda=4/\sqrt5$.}
\label{fig:slice}
\end{figure}
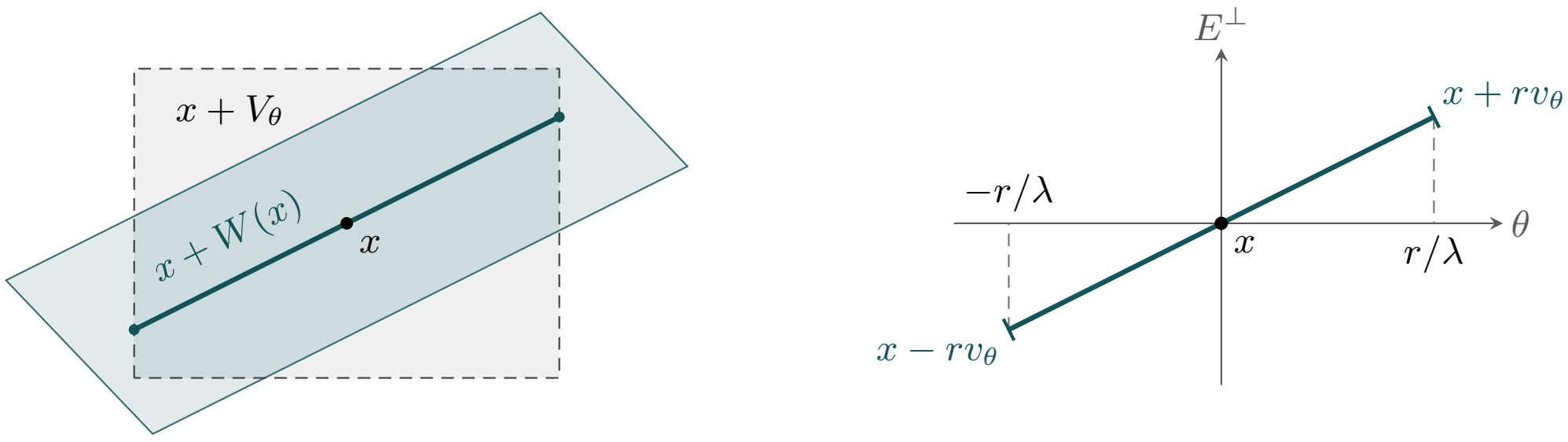

For fixed $\theta$ we extend $B(\cdot)\theta$ coordinatewise by McShane's theorem.
Normalization of $(\theta,b)$ is nonexpansive in $b$, so the extended
$v_\theta$ takes values in $V_\theta=\R\theta\oplus E^\perp$
(Figure~\ref{fig:slice}) with Lipschitz constant at most
$2\sqrt d\,L_W$. This also bounds the seminorm of its line projections.
If $2\sqrt d\,HL_W$ is admissible for the line estimate in $\R^{d+1}$,
we can apply it on almost every affine slice parallel to $V_\theta$.
For the set $X$ of centers in the chart, it follows from \eqref{angular} and Fubini that
\[
 \int_X\!\int |Df(x,\omega)|^p\dd\sigma_x(\omega)\dd x
 \le 2^{m/2}\int_{S(E)}\!\int_X
 |Df(x,v_\theta(x))|^p\dd x\dd\sigma_E(\theta)
 \lesssim\|f\|_p^p.
\]
Only the original directions enter the integrals, so the extensions
need no joint measurability in $\theta$. Summing over the charts proves
the transfer. For $D=\MM_H$, polar coordinates yield
\begin{equation}\label{polar}
 A_r^W|f|(x)=\int\frac{m}{2r^m}\int_{-r}^r
 |t|^{m-1}|f(x-t\omega)|\dd t\dd\sigma_x(\omega)
 \le m\int\MM_H f(x,\omega)\dd\sigma_x(\omega)\qquad(r\le H).
\end{equation}
Jensen's inequality proves the forward implication from lines to planes.

Conversely, for $m>1$ and a line field $\ell$ on $\R^{d+1}$, we set
\begin{equation}\label{product}
 W(y,w)=\ell(y)\oplus\R^{m-1},\qquad
 F(y,w)=|f(y)|\ind_{\{|w|<2H\}},\qquad L_W=L_\ell.
\end{equation}
For $|w|<H$ and $0<r\le H/2$, the cylinder
$(-r,r)\times B^{m-1}(0,r)$ lies inside the $2r$-ball in $W(y,w)$.
Comparison of the two volumes shows that
$M_{H/2}^\ell f(y)\le (2^{m-1}\omega_m/\omega_{m-1})M_H^W F(y,w)$.
Taking norms and cancelling $H^{(m-1)/p}$ proves the line estimate
with local radius constant $c/2$. The case $m=1$ is immediate.
\end{proof}

\subsection{The critical radius for hyperplanes}
Let $n\ge3$ and $m=n-1$.

\begin{proposition}\label{jointth}
For $2\le p<\infty$ and $HL_W\le1$,
\begin{equation}\label{joint}
 \|\MM_H f\|_{L^p(\mu)}
 +\sup_{0<r<a\le H}\|\HH_{r,a}f\|_{L^p(\mu)}
 \le C_{n,p}\|f\|_{L^p(\R^n)}.
\end{equation}
For each fixed $0<a\le H$, the truncations $\HH_{r,a}f$ converge in
$L^p(\mu)$ as $r\downarrow0$.
\end{proposition}
The passage from the local radius to $H$ and the concentration at a
single time both follow from the same estimate on balls. For $t>0$
write $\mathcal S_t g(x)=\int g(x+t\omega)\dd\sigma_x(\omega)$.

\begin{proposition}\label{finitebelt}
Let $W$ be a Lipschitz hyperplane field on $\R^n$, $n\ge3$.
For $t>0$ with $\tau=tL_W\le1$, $y\in\R^n$ and $0<\delta\le t$,
\begin{equation}\label{finiteball}
 \int_{\R^n}\mathcal S_t\ind_{B(y,\delta)}(x)\dd x
 \lesssim_n \frac{\delta^n}{1-\tau+(\delta/t)^{2/3}}.
\end{equation}
A single field with $L_W=1$ attains this order for $y=0$,
$1/2\le t\le1$ and $0<\delta<1/4$, even with the weak $L^1$
quasinorm on the left.
\end{proposition}

\begin{proof}[Proof of the upper bound in Proposition~\ref{finitebelt}]
Let $\rho=\delta/t$, $B=B(y,\delta)$ and $Q(\zeta)=I-P_{W(y-t\zeta)}$.
On $S^{n-1}$ let $E_\varepsilon=\{\omega:|Q(\omega)\omega|\le\varepsilon\}$
and write $\sigma$ for probability surface measure. Thus $E_\varepsilon$
records where the radial direction lies nearly in the prescribed plane.
We first prove the comparison
\begin{equation}\label{capcompare}
 \sigma(E_{\rho/16})\lesssim_n
 \frac{\rho}{\delta^n}\|\mathcal S_t\ind_B\|_{1,\infty}
 \le \frac{\rho}{\delta^n}\|\mathcal S_t\ind_B\|_1
 \lesssim_n \sigma(E_{3\rho}).
\end{equation}
For the upper bound, write $x=y-r\omega$. A contributing $\eta\in W(x)\cap S^{n-1}$
satisfies $|r-t|<\delta$, $|\eta-\omega|<2\rho$, hence
$|Q(\omega)\omega|\le|\omega-\eta|+L_W|r-t|<3\rho$.
The possible directions lie in a cap of radius $4\rho$ about any one
of them, of relative area $O_n(\rho^{n-2})$.

Conversely, if $\omega\in E_{\rho/16}$ and $|r-t|<\delta/16$, then
$|(I-P_{W(x)})\omega|\le\rho/8$. The normalized projection of $\omega$
onto $W(x)$ lies within $\rho/4$ of $\omega$. Every direction $\eta$
in the cap of chordal radius $\rho/4$ about this projection satisfies
$|x+t\eta-y|\le |t-r|+t|\eta-\omega|<\delta$.
Thus $\mathcal S_t\ind_B\gtrsim_n\rho^{n-2}$ on these centers. Polar
integration over the two shells proves \eqref{capcompare}, since
$t^{n-1}\delta\rho^{n-2}=\delta^n/\rho$.

For $\rho>1/12$ the bound $\sigma(E_{3\rho})\le1$ suffices. Otherwise
\eqref{capcompare} reduces the upper bound to
\begin{equation}\label{beltbound}
 \sigma(E_\varepsilon)\lesssim_n
 \frac{\varepsilon}{1-\tau+\varepsilon^{2/3}},\qquad 0<\varepsilon\le1/4.
\end{equation}
We need a consistent choice of unit normal on the closed unit ball.
For any unit $N_*$ in the range of $Q(0)$, let
\[
 A(\zeta)=Q(\zeta)Q(\zeta/2)N_*,\qquad N(\zeta)=A(\zeta)/|A(\zeta)|.
\]
Since $\Lip(Q)\le\tau\le1$, successive projections differ by at most
$1/2$ in operator norm. Each retains at least $\sqrt3/2$ of the length,
so $|A|\ge3/4$ and $N$ is Lipschitz. Along any chord, differentiation
of $N=QN$ yields $\dot N=\dot Q N$ almost everywhere, since
$Q\dot N=0$ by $|N|=1$. Integrating the speed along the chord, we find
\begin{equation}\label{chord}
 d_S(N(\zeta),N(\zeta'))\le\tau|\zeta-\zeta'|.
\end{equation}
Here $d_S$ denotes spherical distance. With $e=\omega\cdot N(\omega)$
and $\alpha=\arcsin e$, we have $E_\varepsilon=\{|e|\le\varepsilon\}$.

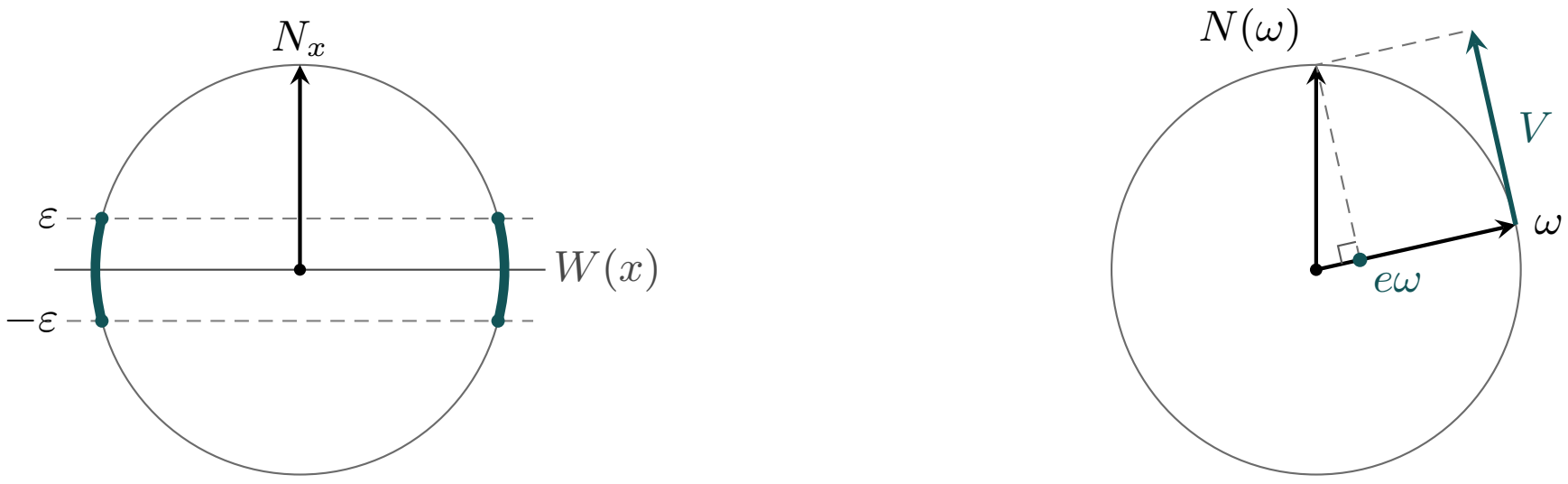
\begin{figure}[htbp]
\centering
\begin{tikzpicture}[font=\small,>=stealth,every node/.style={inner sep=1.5pt}]
\begin{scope}[x=1.5cm,y=1.5cm]
\draw[black!58] (0,0) circle[radius=1];
\draw[black!50,densely dashed] (-1.14,.25)--(1.14,.25)
 (-1.14,-.25)--(1.14,-.25);
\draw[black!72] (-1.2,0)--(1.2,0) node[right] {$W(x)$};
\draw[->,thick] (0,0)--(0,1) node[above] {$N_x$};
\foreach \ang in {0,180}
 \draw[accent,line width=2pt] ({\ang-14.47751}:1)
 arc[start angle={\ang-14.47751},end angle={\ang+14.47751},radius=1];
\foreach \a in {-14.47751,14.47751,165.52249,194.47751}
 \fill[accent] (\a:1) circle(1.4pt);
\node[left] at (-1.14,.25) {$\varepsilon$};
\node[left] at (-1.14,-.25) {$-\varepsilon$};
\fill (0,0) circle (1.25pt);
\end{scope}
\begin{scope}[shift={(7.45,0)},x=1.5cm,y=1.5cm]
\draw[black!58] (0,0) circle[radius=1];
\draw[->,thick] (0,0)--(0,1) node[above left=1pt] {$N(\omega)$};
\draw[->,thick] (0,0)--(0.975610,0.219512) node[right=2pt] {$\omega$};
\draw[black!55,densely dashed] (0.214158,0.048186)--(0,1)--(0.761452,1.171327);
\draw[accent,line width=1.05pt,->] (0.975610,0.219512)--(0.761452,1.171327)
 node[midway,right=3pt] {$V$};
\draw[black!65] (0.126353,0.028430)--(0.106597,0.116234)--(0.194402,0.135990);
\fill (0,0) circle (1.3pt);
\fill[accent] (0.214158,0.048186) circle (1.5pt) node[below right=1pt] {$e\omega$};
\end{scope}
\end{tikzpicture}
\caption{For a fixed normal the bold arcs form a meridian section of the belt with
$\varepsilon=1/4$ (left). On the right, $N(\omega)$ is normal to
$W(y-t\omega)$ and its projection onto $\R\omega$ is $e\omega$. The arrow
based at $\omega$ represents $V=N(\omega)-e\omega$, with
$T(\omega)=V/|V|$.}
\label{fig:belt}
\end{figure}

We move each $\omega\in E_\varepsilon$ along the great circle whose
initial tangent is the normalized projection of $N(\omega)$ onto
$\omega^\perp$ (Figure~\ref{fig:belt}). Thus
\[
 T(\omega)=\frac{N(\omega)-e\omega}{\sqrt{1-e^2}},\qquad
 F_s(\omega)=\cos s\,\omega+\sin s\,T(\omega).
\]
By \eqref{chord}, $T$ has an absolute Lipschitz bound on this belt.
Thus $F_s$ is uniformly bi-Lipschitz there for $0\le s\le s_0$,
where $s_0>0$ is an absolute constant sufficiently small that
$\cos s_0-\Lip(T)\sin s_0\ge1/2$ and $s_0\le1/4$.

To bound the time spent at a point $v$, let
$F_{s_1}(\omega_1)=F_{s_2}(\omega_2)=v$, with $s_1,s_2\in[0,s_0]$.
We write
$U_i=\partial_sF_s(\omega_i)|_{s=s_i}$ and $b_i=\alpha(\omega_i)+s_i$.
Then $U_i$ is unit and perpendicular to $v$, and
\[
 \omega_i=\cos s_i\,v-\sin s_i\,U_i,\qquad
 N_i=N(\omega_i)=\sin b_i\,v+\cos b_i\,U_i.
\]
Let $h=|s_1-s_2|$, $D=|U_1-U_2|^2$, $d=d_S(N_1,N_2)$ and
$\Delta=|b_1-b_2|$. Since $d_S(v,N_i)=\pi/2-b_i$, we have $\Delta\le d$.
Taking inner products and using \eqref{chord}, we obtain
\begin{align*}
 \Delta^2+\cos b_1\cos b_2\,D
 &=\Delta^2+2\int_\Delta^d\sin r\dd r\le d^2\\
 &\le \tau^2|\omega_1-\omega_2|^2
 =\tau^2\big(4\sin^2(h/2)+\sin s_1\sin s_2\,D\big).
\end{align*}
Since $|b_i|\le\arcsin(1/4)+1/4<\pi/4$ and $s_i\le1/4$,
we have $\cos b_1\cos b_2\ge\tau^2\sin s_1\sin s_2$. Removing the
terms involving $D$ therefore leaves $\Delta\le2\tau\sin(h/2)$.
Since $h\le\Delta+|\alpha(\omega_1)-\alpha(\omega_2)|$, it follows that
\[
 (1-\tau)h+\tau\big(h-2\sin(h/2)\big)
 = h-2\tau\sin(h/2)\le2\arcsin\varepsilon.
\]
Here $0\le h\le s_0\le1/4$, so
$h-2\sin(h/2)=\int_0^h(1-\cos(r/2))\dd r\asymp h^3$.
If $\tau\ge1/2$ the second term controls $h^3$, and if
$\tau<1/2$ the first does so since $h^3\le h/16$.
Thus $h\lesssim\varepsilon^{1/3}$ and $(1-\tau)h\lesssim\varepsilon$.
For fixed $v$, the times $s\in[0,s_0]$ with $v\in F_s(E_\varepsilon)$
have diameter at most $C\varepsilon/(1-\tau+\varepsilon^{2/3})$.
The set of such pairs $(s,v)$ is compact. Integrating in $v$ and using
$\int_0^{s_0}\sigma(F_s(E_\varepsilon))\dd s\gtrsim_n
s_0\sigma(E_\varepsilon)$ proves \eqref{beltbound}.
Taking $\varepsilon=3\rho$ when $\rho\le1/12$ completes
the proof of \eqref{finiteball}.
\end{proof}

\begin{proof}[Proof of Proposition~\ref{jointth}]
For $d=1$ the slice calculation in the proof of
Proposition~\ref{reduction} applies Corollary~\ref{unit} and
Theorem~\ref{ht:full} separately up to $b=H/2$. The truncation radii
remain fixed arclengths on every slice.
For nonnegative Borel $g$ and $0<t<H$ we claim
\begin{equation}\label{lat}
 \int_{\R^n} \mathcal S_t g\le \frac{C_n}{1-tL_W}\int_{\R^n}g.
\end{equation}
For $\nu_t(A)=\int \mathcal S_t\ind_A\dd x$, we enclose a cube $Q$ of
diameter at most $t$ in a ball of radius equal to its diameter. Then
$\nu_t(Q)\lesssim_n |Q|/(1-tL_W)$ by \eqref{finiteball}.
Every open set is the disjoint union of the maximal half-open dyadic
cubes it contains of diameter at most $t$. Summation and outer
regularity of Lebesgue measure extend the bound to Borel sets.
Approximation by simple functions proves \eqref{lat}.

By symmetry, applying \eqref{lat} to $|f|^p$ yields
\begin{equation}\label{shift}
 \|f(x-t\omega)\|_{L^p(\mu)}
 \le C_n^{1/p}(1-|t|L_W)^{-1/p}\|f\|_p,\qquad |t|<H.
\end{equation}
By Minkowski's inequality and $\int_0^1(1-s)^{-1/p}\dd s=p'$,
\begin{equation}\label{longtimes}
 \left\|\int_{-H}^H|f(x-t\omega)|\dd t\right\|_{L^p(\mu)}
 \le 2C_n^{1/p}Hp'\|f\|_p.
\end{equation}
Applied also to null sets, this ensures line integrability and independence of representatives
for all radii simultaneously, even at $HL_W=1$. For fixed $r>0$ it
also justifies density in the short truncation estimate. The integral on the left
divided by $b$ dominates every average of radius at least $b$ and
the part of each truncation with $|t|\ge b$, proving \eqref{joint}.
For $f\in C_c^\infty$ the omitted symmetric integral is at most
$2r\|\nabla f\|_\infty$ in absolute value and supported over a fixed
compact set of centers for $r\le1$. Norm convergence follows by density.
\end{proof}

\subsection{Angular integration and sharpness}
\begin{proof}[Proof of Theorem~\ref{hyper} and Corollary~\ref{odd}]
For $2\le p<\infty$, Jensen's inequality in \eqref{polar} and \eqref{joint} imply
\[
 \|M_H^W f\|_p\le m\|\MM_H f\|_{L^p(\mu)}\lesssim_{n,p}\|f\|_p.
\]
The $L^\infty$ bound follows from normalization.
The approximation in Section~\ref{diff} applies on $B(0,R)$ after
truncating $f$ to $B(0,R+H)$.

Pairing opposite directions in polar coordinates and using oddness, we obtain
\begin{equation}\label{rotation}
 T_{r,a}f(x)=\frac{m\omega_m}{2}\int
 \Omega(x,\omega)\HH_{r,a}f(x,\omega)\dd\sigma_x(\omega).
\end{equation}
Absolute integrability follows from \eqref{longtimes}, $|t|^{-1}\le1/r$
and H\"older's inequality in $\omega$. The angular pairing, including
its prefactor, has norm at most $m\omega_m K/2$ from $L^p(\mu)$ to
$L^p(\R^n)$. It therefore preserves both the uniform estimate in
\eqref{joint} and convergence in norm.

For $H>1$ we use the product field \eqref{product} with
$\ell(y)=\R v(y)$ from Section~\ref{exsharp}. Then $L_W=1$ because
$\Lip(v)=1$ and $\|\partial_b(vv^\top)(0,0)\|=1$. With the smooth
sequence from that section take $F_j(y,w)=f_j(y)\chi(w)$, where
$\chi\in C_c^\infty(\R^{m-1})$ equals one on $B(0,2H)$. The $L^2$
norms are bounded. For $y=(a,b)$ with $a>1$, $|y|<H$ and $|w|<H$,
write $z=(tv(y),\eta)$ and use $F_j((y,w)-z)$ for both operators.
Then $\chi(w-\eta)=1$, and only $t>0$ contributes because
$v(y)=y/|y|$ and $\supp f_j\subset B(0,1)$. For $\Omega(x,\omega)=\omega_1$
the kernel of $T_{1/2,H}$ is $t v_1(y)/(t^2+|\eta|^2)^{(m+1)/2}$.
On a small cylinder $|t-|y||<\delta_y$, $|\eta|<\delta_y$ about
$(|y|,0)$ inside the annulus, both kernels are bounded below by
positive constants. Since $|y-tv(y)|=\big||y|-t\big|$, monotone
convergence and the divergent integral in Section~\ref{exsharp}
force divergence on this set of positive measure, ruling out weak
type $(2,2)$ even for smooth functions.
For $L_*>0$ and $H>1/L_*$ we start at radius $L_*H$ and dilate the
arguments of $W,F_j$ by $L_*$. The resulting field has seminorm $L_*$
and the two truncation radii are $1/(2L_*)$ and $H$.
\end{proof}

By \eqref{rotation} and Cauchy--Schwarz the normalized example also
rules out weak type $(2,2)$ for the angular $L^2(\sigma_x)$ norm of
$\HH_{1/2,H}f$ on smooth functions, hence for that of $\MM_H f$ since
$|\HH_{1/2,H}f|\le4H\MM_H f$.

\subsection{Sharpness at a fixed time}
\begin{proof}[Proof of the lower bound in Proposition~\ref{finitebelt}]
The cubic term in the arc and chord comparison has a counterpart
in the following example. At $t=1$ the first-order term in the
normal component vanishes on the equator.
Let $(z,b)\in\R^{n-1}\times\R$ be the metric projection of $x$ onto
the closed unit ball, and put $W(x)=(-bz,1)^\perp$. On this ball
the derivative of $bz$ has norm $\sqrt{b^2+|z|^2}\le1$. Projection
and normalization of $(-bz,1)$ are nonexpansive, and
$\|\partial_bP_W(z,0)\|=|z|$ for $|z|<1$. Hence $L_W=1$.

For $y=0$ and $1/2\le t\le1$, let $\rho=\delta/t$ and $u=\omega_n$.
With the notation of \eqref{capcompare}, the metric projection fixes
$x=-t\omega$, so
\[
 |Q(\omega)\omega|=
 \frac{|u|(1-t^2+t^2u^2)}{\sqrt{1+t^4u^2(1-u^2)}}
 \le |u|\big(2(1-t)+u^2\big).
\]
For $D=1-t+\rho^{2/3}$ the strip $|u|\le\rho/(64D)$ lies in
$E_{\rho/16}$, since $|u|\le\rho^{1/3}/64$. Its relative area is
$\gtrsim_n \rho/D$. By \eqref{capcompare},
\[
 \|\mathcal S_t\ind_{B(0,\delta)}\|_{1,\infty}\gtrsim_n \delta^n/D.
\]
This matches \eqref{finiteball}.
\end{proof}

For a smooth test $0\le g_\delta\le1$ equal to one on $B(0,\delta)$
and supported in $B(0,2\delta)$ the same weak lower bound holds.
For $U_tf(x,\omega)=f(x-t\omega)$, symmetry implies
$\mu\{|U_tg_\delta|>1/2\}\ge\int \mathcal S_t\ind_{B(0,\delta)}$, so
\[
 \frac{\|U_tg_\delta\|_{L^{p,\infty}(\mu)}}{\|g_\delta\|_p}
 \gtrsim_{n,p} (1-t+\delta^{2/3})^{-1/p},\qquad 1\le p<\infty.
\]
Letting $\delta\downarrow0$ proves optimal growth in
\eqref{lat} and \eqref{shift} even for weak targets. At $t=1$ the
corresponding weak estimates fail on smooth functions. This single time
does not affect \eqref{longtimes}.

\section*{Declaration of AI use}
OpenAI's ChatGPT assisted in developing and checking the mathematical
arguments, including the first-scale and ordered estimates, the packet
estimates, the analysis of logarithmic gains and the hyperplane
extensions. It also assisted in testing proof dependencies, revising the estimates and preparing
the exposition. The author takes full responsibility for the mathematical
content and the final manuscript.

\end{document}